\documentclass[11pt]{article}

\usepackage{amsmath,amssymb,mathtools}
\usepackage[letterpaper,margin=1in,head=.1in]{geometry}
\usepackage[svgnames,dvipsnames]{xcolor}
\usepackage{parskip}
\makeatletter
\renewcommand\paragraph{\@startsection{paragraph}{4}{\z@}%
  {\parskip}{-1em}{\normalfont\normalsize\bfseries}}
\makeatother

\usepackage{subcaption}
\usepackage{amsthm}
\usepackage[framemethod=TikZ]{mdframed}
\mdfdefinestyle{ridge-theorem-frame}{%
  roundcorner=5pt,linewidth=1pt,linecolor=CornflowerBlue,
  backgroundcolor=CornflowerBlue!10,skipabove=12pt,skipbelow=2pt,
  innerbottommargin=8pt,nobreak=true}
\newtheoremstyle{ridge-theorem}{0pt}{0pt}{\normalfont}{}%
  {\bfseries\color{CornflowerBlue!40!black}}{.}{.5em}{}

\usepackage{bm}
\usepackage{booktabs}
\usepackage{placeins}
\usepackage{flafter}

\usepackage{pgfplots}
\usepgfplotslibrary{groupplots}
\pgfplotsset{compat=1.18}
\usepackage{microtype}
\usepackage[round,authoryear]{natbib}
\usepackage{xurl}
\usepackage{titletoc}
\usepackage[bookmarksopen=true,pdfencoding=auto,psdextra,colorlinks,
  linkcolor=RoyalBlue,citecolor=ForestGreen,urlcolor=RubineRed!90!black]{hyperref}
\usepackage{bookmark}
\usepackage{graphicx}
\usepackage{float}

\theoremstyle{ridge-theorem}
\newtheorem{theorem}{Theorem}[section]
\surroundwithmdframed[style=ridge-theorem-frame]{theorem}
\theoremstyle{definition}
\newtheorem{lemma}[theorem]{Lemma}
\newtheorem{proposition}[theorem]{Proposition}
\newtheorem{corollary}[theorem]{Corollary}
\newtheorem{assumption}{Assumption}

\newtheorem{remark}[theorem]{Remark}
\theoremstyle{plain}
\newtheorem{conjecture}[theorem]{Conjecture}

\newcommand{\R}{\mathbb R}

\newcommand{\E}{\mathbb E}
\newcommand{\Var}{\operatorname{Var}}
\newcommand{\tr}{\operatorname{tr}}
\newcommand{\op}{\mathrm{op}}

\newcommand{\norm}[1]{\left\lVert#1\right\rVert}
\newcommand{\ip}[2]{\left\langle#1,#2\right\rangle}

\allowdisplaybreaks

\pgfplotsset{storyline tuning/.style={},storyline domain/.style={}}
\newcommand{\StorylinePanels}[9]{%
\begin{tikzpicture}
\begin{groupplot}[
 group style={group size=3 by 1,horizontal sep=1.45cm},
 scale only axis,width=0.23\textwidth,height=0.21\textwidth,
 xmode=log,ymode=log,xmin=2,xmax=#9,
 log ticks with fixed point,
 grid=major,grid style={gray!15},
 tick label style={font=\scriptsize},
 label style={font=\footnotesize},title style={font=\small},
 xlabel={$n$},
 every axis plot/.append style={line width=0.9pt,mark=none},
 storyline domain,
]
\nextgroupplot[title={(a) Risk at selected tuning},
 ylabel={$\widehat R_n/(\sigma^2d)$},
 legend style={at={(1.88,-0.32)},anchor=north,legend columns=4,
 font=\scriptsize,draw=none,/tikz/every even column/.append style={column sep=0.20cm}}]
\addplot[blue!75!black] table[x=n,y=risk,col sep=comma]{figures/data/story-#1-curve.csv};
\addlegendentry{#4}
\addplot[orange!85!black,dashed] table[x=n,y=risk,col sep=comma]{figures/data/story-#2-curve.csv};
\addlegendentry{#5}
\addplot[teal!70!black,dashdotted] table[x=n,y=risk,col sep=comma]{figures/data/story-#3-curve.csv};
\addlegendentry{#6}
\addplot[black!55,densely dotted,x filter/.code={},
 domain=\pgfkeysvalueof{/pgfplots/xmin}:#9,samples=40] {1/x};
\addlegendentry{Asymptotic law}
\nextgroupplot[title={(b) Adjacent improvement},xmax=160,
 ylabel style={at={(axis description cs:-0.31,0.5)},anchor=center},
 ylabel={$\widehat\Delta_n/(\sigma^2d)$}]
\addplot[blue!75!black] table[x=n,y=gap,col sep=comma]{figures/data/story-#1-gap.csv};
\addplot[orange!85!black,dashed] table[x=n,y=gap,col sep=comma]{figures/data/story-#2-gap.csv};
\addplot[teal!70!black,dashdotted] table[x=n,y=gap,col sep=comma]{figures/data/story-#3-gap.csv};
\addplot[black!55,densely dotted,x filter/.code={},
 domain=\pgfkeysvalueof{/pgfplots/xmin}:160,samples=40] {1/(x*x)};
\addplot[blue!75!black,dotted,line width=0.35pt]
 table[x=n,y=lower,col sep=comma]{figures/data/story-#1-gap.csv};
\addplot[orange!85!black,dotted,line width=0.35pt]
 table[x=n,y=lower,col sep=comma]{figures/data/story-#2-gap.csv};
\addplot[teal!70!black,dotted,line width=0.35pt]
 table[x=n,y=lower,col sep=comma]{figures/data/story-#3-gap.csv};
\nextgroupplot[storyline tuning,title={(c) Selected tuning},ylabel={#8}]
\addplot[blue!75!black] table[x=n,y=#7,col sep=comma]{figures/data/story-#1-curve.csv};
\addplot[orange!85!black,dashed] table[x=n,y=#7,col sep=comma]{figures/data/story-#2-curve.csv};
\addplot[teal!70!black,dashdotted] table[x=n,y=#7,col sep=comma]{figures/data/story-#3-curve.csv};
\addplot[black!55,densely dotted,x filter/.code={},
 domain=\pgfkeysvalueof{/pgfplots/xmin}:#9,samples=2] {1};
\end{groupplot}
\end{tikzpicture}%
}

\newcommand{\manuscripttitle}{Eventual Samplewise Monotonicity of Optimal Ridge Regression}
\title{\manuscripttitle}

\author{Leonardo Dusini\\
  {\footnotesize\href{mailto:leonardo.dusini@utexas.edu}{\nolinkurl{leonardo.dusini@utexas.edu}}}
  \and
  Pratik Patil\\
  {\footnotesize\href{mailto:pratikpatil@utexas.edu}{\nolinkurl{pratikpatil@utexas.edu}}}}
\hypersetup{pdfauthor={Leonardo Dusini and Pratik Patil}}
\date{}

\begin{document}

\maketitle

\begin{abstract}
We study samplewise monotonicity for optimally tuned ridge regression, that is, whether the optimal expected prediction risk is nonincreasing in the training sample size.
For isotropic Gaussian covariates, samplewise monotonicity holds at every sample size; for more general designs, the limiting optimal risk is known to be nondecreasing in the aspect ratio $\gamma=\lim d/n$ when the dimension $d$ and sample size $n$ grow proportionally.
In this paper, we prove eventual monotonicity in each fixed linear model with Gaussian covariates of positive definite covariance $\Sigma$, regression vector $\beta\ne 0$, and noise variance $\sigma^2>0$.
The decrease in optimal risk from $n$ to $n+1$ observations is $\sigma^2 d/n^2+o(n^{-2})$, and we give an explicit threshold $N$ in terms of the model parameters such that the decrease is strict for every $n\ge N$.
The proof uses a uniform second-order risk expansion and identifies the limiting optimal penalty (for the ridge formulation that sums rather than averages squared residuals) as $\sigma^2\tr(\Sigma^{-1})/(\beta^\top\Sigma^{-1}\beta)$.
We obtain the same leading risk decrease for a class of generalized ridge penalties whose matrices may depend on the training covariates.
Since feature dropout induces a diagonal penalty in this class, we obtain an eventual version of the analogous dropout conjecture: the expected prediction risk of optimally tuned dropout strictly decreases for all sufficiently large $n$.
We also extend the monotonicity result for ordinary ridge to data-dependent tuning by generalized cross-validation and to a class of non-Gaussian designs satisfying moment and small-ball conditions.
While it remains open whether the optimal ridge risk is nonincreasing at every sample size for general Gaussian designs (Conjecture~1 of Nakkiran et~al. (2021)), we disprove their Conjecture~2, a matrix condition they proposed as a route to proving Conjecture~1.

\smallskip

\noindent Lean~4 proofs of all theoretical results are at \href{https://pratikpatil.io/lean/ridge-monotonicity/}{\nolinkurl{pratikpatil.io/lean/ridge-monotonicity/}}.
\end{abstract}

\section{Introduction}

Is the expected prediction risk of a learning rule necessarily nonincreasing as the training sample grows?
Even in linear regression with a single covariate, least squares can have higher expected risk with two training observations than with one \citep[Example~III]{viering2019open}.
With a fixed number of features, the least squares solution of smallest Euclidean norm (min-norm least squares) can also exhibit samplewise double descent: the risk rises as the sample size approaches the number of features before falling again (\citealp{nakkiran2019more}; \citealp[Theorem~1]{belkin2020two}).
One line of work modifies learning rules to target monotonicity explicitly \citep{mhammedi2021risk,bousquet2022monotone,patil2022mitigating}.
We ask instead whether monotonicity can arise from tuning a learning rule solely to minimize expected prediction risk.

Ridge regression is a natural setting for this question because regularization can reduce the variance of least squares near the double descent peak.
For isotropic Gaussian covariates, \citet{nakkiran2021optimal} showed that minimizing expected prediction risk over the ridge penalty at each sample size yields a nonincreasing risk curve.
Their Conjecture~1 states that for Gaussian covariates with arbitrary covariance, the optimal risk with $n+1$ training observations is no greater than with $n$, for every $n\ge 1$.
In their study of empirical risk minimization, \citet{viering2019open} ask whether expected risk can be nonincreasing beyond some sample size even when it is not monotone at every sample size.
In this paper, we prove an eventual version of the ridge conjecture. In each fixed linear model with Gaussian covariates, positive definite covariance, nonzero signal, and positive noise variance, the optimal ridge risk strictly decreases for all sufficiently large $n$.
This compares exact risks at consecutive sample sizes within each model, rather than limiting risks at different aspect ratios \citep[Theorem~6]{patil2023generalized}.

We compare consecutive sample sizes under the same linear model $y_i=x_i^\top\beta+\varepsilon_i$, with independent covariates $x_i\sim N(0,\Sigma)$.
The dimension $d$, covariance $\Sigma$, signal $\beta$, and noise variance $\sigma^2$ stay fixed as $n$ varies; Assumption~\ref{ass:regression-model} specifies the conditional noise moments.
For $0<\lambda<\infty$, the ridge estimator $\widehat\beta_{n,\lambda}$ minimizes $\sum_{i=1}^n(y_i-x_i^\top b)^2+\lambda\norm{b}_2^2$ over $b\in\R^d$; we use min-norm least squares at $\lambda=0$ and the zero estimator at $\lambda=\infty$.
At an independent test covariate $x_0\sim N(0,\Sigma)$, we measure squared error relative to the regression mean $x_0^\top\beta$.
Predicting the test response instead adds $\sigma^2$ to the expected squared error at every penalty and sample size, so the ordering across sample sizes is unchanged.
The oracle excess prediction risk at sample size $n$ is
\begin{equation}
 R_n^\star=\inf_{0\leq\lambda\leq\infty}
 \E\!\bigl[\{x_0^\top(\widehat\beta_{n,\lambda}-\beta)\}^2\bigr],
 \label{eq:intro-oracle-risk}
\end{equation}
where the expectation averages over the training sample and the test covariate.
The oracle penalty may depend on $n$ but not on the realized training sample.

\begin{figure}[t]
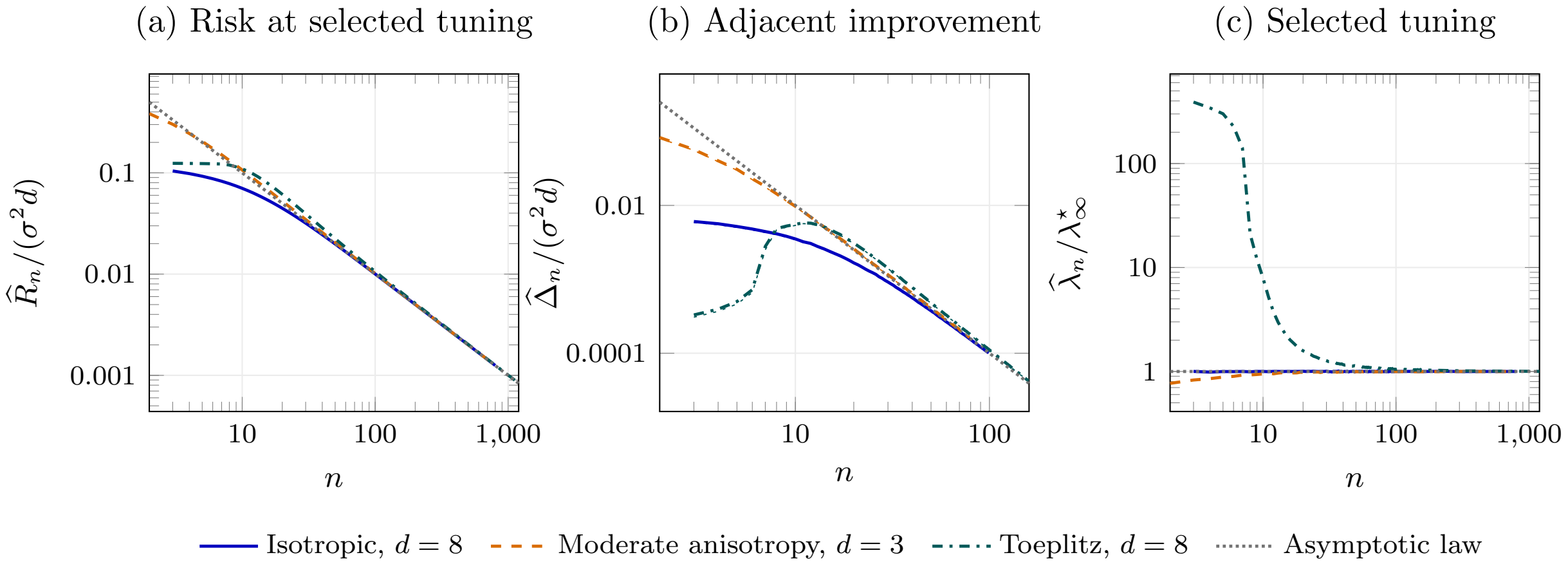

\centering
\StorylinePanels{ordinary-isotropic}{ordinary-moderate}{ordinary-toeplitz}
 {Isotropic, $d=8$}{Moderate anisotropy, $d=3$}{Toeplitz, $d=8$}
 {penalty}{$\widehat\lambda_n/\lambda_\infty^\star$}{1200}
\caption{\textbf{Three laws for optimally regularized ordinary ridge.}
At each sample size $n$, we select a penalty $\widehat\lambda_n$ using 5,000 simulated designs.
On 50,000 independent evaluation paths, $\widehat R_n$ estimates the risk at $\widehat\lambda_n$, and the paired difference $\widehat\Delta_n$ estimates the decrease from $n$ to $n+1$ at the two separately selected penalties. Both estimates integrate out response noise.
Panels (a) and (b) show these estimates divided by $\sigma^2d$; panel (c) shows $\widehat\lambda_n/\lambda_\infty^\star$.
The black curves give the respective benchmarks $1/n$, $1/n^2$, and $1$ from \eqref{eq:intro-universal-gap}.
Thin dotted lines in (b) give nominal one-sided 95\% lower bounds from a normal approximation with a Bonferroni adjustment within each model. These bounds concern the gain at the selected penalties, not the oracle gain $R_n^\star-R_{n+1}^\star$. Only evaluated
adjacent pairs are plotted, so (b) has a shorter horizontal range.
These comparisons do not establish monotonicity at every sample size. The protocol is in
Section~\ref{sec:numerics}.}
\label{fig:ordinary-ridge}
\end{figure}

For isotropic Gaussian covariates ($\Sigma=I_d$), the same penalty $\lambda=\sigma^2d/\norm{\beta}_2^2$ is optimal at every sample size.
At this penalty, the oracle excess risk is the expected sum of $\sigma^2/(t+\lambda)$ over the eigenvalues $t$ of $\sum_{i=1}^n x_i x_i^\top$ \citep[Lemma~2 and proof of Theorem~1]{nakkiran2021optimal}.
Adding one observation adds a positive semidefinite matrix to this sum, so none of its ordered eigenvalues can decrease.
Each risk term can therefore only decrease or stay fixed, giving $R_{n+1}^\star\le R_n^\star$.
For general covariance, the optimal penalties at $n$ and $n+1$ can differ, and the risk also depends on the sample eigendirections.
Ordering the eigenvalues alone no longer orders the oracle risks.

\citet[Lemma~6]{nakkiran2021optimal} proposed a way to compare the oracle risks without identifying either optimal penalty.
Their Conjecture~2 requires two matrix inequalities to hold at every positive penalty when $d\ge n$.
The idea is that if one more observation does not increase risk at the penalty optimal for $n$ observations, then optimizing again at $n+1$ gives $R_{n+1}^\star\le R_n^\star$.
Their proof uses the proposed inequalities to make this comparison.
We show that the first inequality fails: in a model with seven covariates, the expected squared prediction bias at a fixed penalty increases from one observation to two (Section~\ref{subsec:ridge-matrix-condition}).
At one observation, the squared bias alone exceeds the risk of the zero estimator, so this penalty is not optimal.
The example therefore disproves Conjecture~2 but does not show that $R_2^\star>R_1^\star$.

For the oracle risks themselves, Theorem~\ref{thm:ordinary-tail} gives a strict ordering once the sample size is sufficiently large: in each fixed model above, $R_{n+1}^\star<R_n^\star$ for all sufficiently large $n$.
Writing $\lambda_n^\star$ for any penalty attaining $R_n^\star$, we obtain
\begin{equation}
 R_n^\star=\frac{\sigma^2d}{n}+O(n^{-2}),\quad
 R_n^\star-R_{n+1}^\star=\frac{\sigma^2d}{n^2}+o(n^{-2}),\quad
 \lambda_n^\star\to
 \lambda_\infty^\star:=
 \frac{\sigma^2\tr(\Sigma^{-1})}{\beta^\top\Sigma^{-1}\beta}.
 \label{eq:intro-universal-gap}
\end{equation}
To leading order, both the oracle risk and the gain from one more observation depend only on $d$ and $\sigma^2$.
The limiting penalty, however, can distinguish signals with the same length.
For two such signals along different eigendirections of the same covariance matrix, the direction of greater variance calls for a larger limiting penalty, even though the leading gain is the same.

Figure~\ref{fig:ordinary-ridge} illustrates \eqref{eq:intro-universal-gap} for three covariance models.
In the Toeplitz model, the estimated risk at the separately selected penalties is lower with four observations than with three (panel~b), even though the penalty selected at three observations is about $390$ times the limiting oracle penalty (panel~c).
The dotted lower bounds in panel~(b) quantify Monte Carlo uncertainty in the estimated risk differences at the selected penalties.
They do not bound how far either risk lies above the oracle minimum at that sample size, so the comparison does not establish that $R_4^\star<R_3^\star$.

For the exact oracle risks, the difficulty is that the gain from one more observation is smaller than either risk.
The leading term $\sigma^2d/n$ decreases by $\sigma^2d/[n(n+1)]$, the same order as the error allowed by the first formula in \eqref{eq:intro-universal-gap}.
To determine the sign, we show that all oracle penalties eventually lie in a fixed bounded interval and expand the risk uniformly on that interval.
The coefficient of $n^{-2}$ is the same quadratic function of the penalty at every sample size.
Its minimizer is $\lambda_\infty^\star$, and its minimum gives a common second-order coefficient for the two oracle risks, even though their optimal penalties may differ.
The second-order terms therefore differ by only $O(n^{-3})$, and the remaining error is $o(n^{-2})$.
For all sufficiently large $n$, neither can offset the positive decrease in the leading term.

To make ``sufficiently large'' explicit, Theorem~\ref{thm:ordinary-certificate} gives a sample size $N$, computed from the population parameters $d,\Sigma,\beta,\sigma^2$, such that $R_{n+1}^\star<R_n^\star$ for every $n\ge N$.
This is a sufficient bound: the proof controls the approximation error from $N$ onward, but the risk may already decrease at every step from a smaller sample size.
Thus any violation of Conjecture~1 in this model must occur at some $n<N$.
If $\lambda_\infty^\star/\lambda_{\min}(\Sigma)\le M$ throughout a family of models, Corollary~\ref{cor:ordinary-dimension-uniform} gives the same guarantee for every $n\ge Cd$, with $C$ depending only on $M$.

\citet{yang2024dropout} ask the same monotonicity question for feature dropout, with the drop probability chosen to minimize expected prediction risk at each sample size.
Averaging the squared loss over the dropout masks gives a generalized ridge penalty that weights each squared coefficient by the sample second moment of its feature.
Varying the drop probability spans the full range of strengths of this diagonal penalty, so optimizing dropout is equivalent to optimizing the corresponding generalized ridge fit at the sample sizes relevant to the theorem.
The weights change when an observation is added, but for Gaussian covariates they converge to their population second moments in the sense required by Theorem~\ref{thm:gaussian-stable-penalty}.
Corollary~\ref{cor:dropout} therefore gives the same leading decrease as for ordinary ridge: one more observation strictly lowers the expected prediction risk of optimally tuned dropout for all sufficiently large $n$, by $\sigma^2d/n^2+o(n^{-2})$.
Unlike for ordinary ridge, we do not obtain an explicit threshold for dropout.

The remainder of the paper is organized as follows.
Section~\ref{sec:setup} states the ridge monotonicity conjecture and disproves a proposed sufficient condition.
Section~\ref{sec:ordinary-ridge} gives a sufficient sample size for the oracle risk of ordinary ridge to decrease strictly; Section~\ref{sec:generalized-ridge} extends eventual monotonicity to generalized ridge and optimally tuned feature dropout.
Section~\ref{sec:numerics} compares the predicted gain from one more observation with gains estimated in simulations, and Section~\ref{sec:related-work} reviews related work.
Section~\ref{sec:discussion} considers tuning by generalized cross-validation in the Gaussian model and, separately, oracle tuning under non-Gaussian covariates.
Section~\ref{subsec:discussion-boundaries} returns to Conjecture~1 and explains where a counterexample could still occur: below the sufficient sample size for the model in question.
The appendices give the proofs, and the \href{https://pratikpatil.io/lean/ridge-monotonicity/}{companion proof index} links each theoretical result to its formal statement and machine-checked proof in Lean~4.
\section{The ridge monotonicity conjecture}
\label{sec:setup}

In this section, we distinguish the monotonicity conjecture for optimally
tuned ridge regression from a stronger condition proposed to prove it.
Section~\ref{subsec:ridge-conjecture} defines the oracle risk and states
the conjecture: the expected prediction risk is nonincreasing when the
ridge penalty is optimized separately at each sample size.
Section~\ref{subsec:ridge-matrix-condition} considers the stronger
condition, which compares consecutive sample sizes at the same penalty,
and shows that one of its two matrix inequalities can fail.

\subsection{Model and oracle risk}
\label{subsec:ridge-conjecture}

Given $n$ observations $(x_i,y_i)\in\R^d\times\R$, let $X$ be the
design matrix with rows $x_i^\top$ and $y$ the response vector with
entries $y_i$.

\begin{assumption}[Linear model with random design]
\label{ass:regression-model}
The covariates are independent and identically distributed with mean zero
and covariance $\Sigma\succ0$. The response vector is $y=X\beta+\varepsilon$,
where the signal $\beta\in\R^d$ is fixed and the noise vector has conditional moments
\[
 \E(\varepsilon\mid X)=0,
 \qquad
 \E(\varepsilon\varepsilon^\top\mid X)=\sigma^2I_n,
 \qquad \sigma^2>0.
\]
\end{assumption}

As $n$ varies, the dimension, covariate distribution, signal, and noise
variance remain fixed. The conjecture concerns Gaussian covariates, but
Assumption~\ref{ass:regression-model} does not require the covariates to
be Gaussian. Nor need the noise be Gaussian or independent of the design.
For a deterministic ridge penalty, the estimator is linear in $y$
conditional on $X$, so its squared prediction risk depends on the noise
only through the two conditional moments above.

Let $x_0$ be an independent test covariate with the same distribution as
the training covariates. For an estimator $\widehat\beta$ fitted to the
training sample, we measure prediction error relative to the regression
function $x_0^\top\beta$. Its expected excess prediction risk is
\begin{equation}
 R(\widehat\beta)
 :=\E\!\bigl[\{x_0^\top(\widehat\beta-\beta)\}^2\bigr]
 =\E\!\bigl[(\widehat\beta-\beta)^\top
          \Sigma(\widehat\beta-\beta)\bigr].
 \label{eq:excess-risk}
\end{equation}
Integrating out the independent test covariate gives the second expression. Predicting
an independent test response adds the same noise variance $\sigma^2$ at
both sample sizes, so it does not change their risk ordering.

For $0<\lambda<\infty$, ordinary ridge minimizes the unnormalized loss
$\norm{y-Xb}^2+\lambda\norm b^2$ over $b\in\R^d$, giving
\begin{equation}
 \widehat\beta_{n,\lambda}
 =(X^\top X+\lambda I_d)^{-1}X^\top y.
 \label{eq:ordinary-ridge-estimator}
\end{equation}
With squared loss divided by $n$, the corresponding penalty is $\lambda/n$.
At $\lambda=0$, we use min-norm least squares;
at $\lambda=\infty$, we use the zero estimator.
For each fixed penalty $\lambda$, we average the squared prediction
error over the training sample and the independent test covariate to
obtain $R_n(\lambda)$. The oracle risk is the infimum of these expected
risks over $\lambda$:
\begin{equation}
 R_n(\lambda)=R(\widehat\beta_{n,\lambda}),\qquad
 R_n^\star=\inf_{\lambda\in[0,\infty]}R_n(\lambda).
 \label{eq:ordinary-oracle-definitions}
\end{equation}
The penalty may depend on the population model and on $n$, but not on
the realized training sample. By contrast, generalized cross-validation
chooses the penalty from the training data (Section~\ref{subsec:discussion-gcv}).
When the infimum is attained, we write $\lambda_n^\star$ for any
minimizing penalty, so that $R_n^\star=R_n(\lambda_n^\star)$.

The oracle risk $R_n^\star$ is finite for every $n\geq1$: the zero
estimator has risk $R_n(\infty)=\beta^\top\Sigma\beta$, even when the
least squares risk is infinite. For Gaussian covariates, $n>d+5$ is
sufficient for $R_n(\lambda)$ to be finite and continuous on
$[0,\infty]$, so its infimum is attained. This bound ensures that the
inverse moments used in our proofs are finite. The monotonicity conjecture
compares the oracle risk values themselves and therefore requires no such
restriction on $n$.

When $x_i\sim N(0,I_d)$ and $\beta\ne0$, the penalty
$\sigma^2d/\norm\beta^2$ is optimal at every sample size.
\citet[Lemma~2 and Theorem~1]{nakkiran2021optimal} use this common penalty
to prove that the oracle risk is nonincreasing. For general covariance,
the minimizing penalties at $n$ and $n+1$ may differ. The following
is Conjecture~1 of \citeauthor{nakkiran2021optimal}, stated for positive
definite covariance.

\begin{conjecture}[Monotonicity of the oracle risk for general covariance]
\label{conj:ridge-monotonicity}
Under Assumption~\ref{ass:regression-model} with Gaussian covariates,
$\Sigma\succ0$, and fixed $\beta\neq0$,
\[
 R_{n+1}^\star\leq R_n^\star\qquad\text{for every integer }n\geq1.
\]
\end{conjecture}

If $\beta=0$, the zero estimator gives $R_n^\star=0$ for every $n$.

\subsection{A counterexample to the matrix conjecture}
\label{subsec:ridge-matrix-condition}

\citet[Lemma~6]{nakkiran2021optimal} propose a way to compare the oracle
risks without finding both optimal penalties. If $\lambda_n^\star$ is
optimal at $n$, it suffices to show that
$R_{n+1}(\lambda_n^\star)\le R_n(\lambda_n^\star)$: optimizing at
$n+1$ can only lower the risk further or leave it unchanged. Their
matrix conjecture (Conjecture~2) proposes two inequalities for making
this comparison.

To see why matrices enter, write $X=Z\Sigma^{1/2}$, where $Z$ has
independent standard Gaussian entries. In the coordinates
$a=\Sigma^{1/2}b$, the fitted values are $Za$ and the ridge penalty
becomes $\lambda a^\top\Sigma^{-1}a$. The design is now isotropic,
but the penalty weights different directions differently. In its stated
range $d\ge n$, the matrix conjecture requires both inequalities to hold at every
positive penalty. The first requires that, for every signal, adding an
observation does not increase the squared conditional prediction bias
averaged over the design. The second inequality is used when the variance
contribution increases; together with optimality of the penalty at $n$,
it controls the change in total risk.

Appendix~\ref{app:section2} gives an explicit example in seven dimensions
in which the bias term increases from one observation to two at
$\lambda=1/32$. This disproves
the first inequality and hence the matrix conjecture. At one observation,
the squared bias alone exceeds the risk of the zero estimator, so the exhibited
penalty is not optimal. The example therefore does not show that
$R_2^\star>R_1^\star$. We therefore return to the oracle risks themselves
and ask whether they decrease at every sufficiently large sample size.
\section{Eventual monotonicity of the oracle risk for ordinary ridge}
\label{sec:ordinary-ridge}

In this section, we show that, in each fixed linear model with Gaussian covariates and a nonzero signal, the oracle risk for ordinary ridge regression strictly decreases with each additional observation once the sample size is sufficiently large.
Section~\ref{subsec:ordinary-oracle} identifies the limiting oracle penalty and quantifies the decrease in risk from one additional observation.
Section~\ref{subsec:ordinary-onset} gives a sufficient sample size in terms of the model parameters and shows when a bound proportional to the dimension holds uniformly over a family of models.

\subsection{Optimal regularization and prediction risk}
\label{subsec:ordinary-oracle}

Unlike in the isotropic case (Section~\ref{subsec:ridge-conjecture}), the optimal penalties at consecutive sample sizes need not coincide.
We show that, within each fixed model, every sequence of optimal penalties converges to the same limit, and we use a second-order risk expansion to determine the gain from one additional observation.

\begin{theorem}[Oracle tuning and eventual monotonicity]
\label{thm:ordinary-tail}
Suppose Assumption~\ref{ass:regression-model} holds with $x_i\sim N(0,\Sigma)$ and $\beta\neq0$.
Hold $d,\Sigma,\beta,\sigma^2$ fixed as $n$ varies.
For each $n>d+5$, let $\lambda_n^\star$ be any minimizer of $R_n(\lambda)$.
\begin{enumerate}
\renewcommand{\labelenumi}{(\roman{enumi})}
\item \emph{Oracle tuning.} Every such sequence satisfies
\begin{equation}
 \lambda_n^\star\to
 \lambda_\infty^\star:=
 \frac{\sigma^2\tr(\Sigma^{-1})}{\beta^\top\Sigma^{-1}\beta}.
 \label{eq:ordinary-penalty-limit}
\end{equation}
\item \emph{Optimized risk.} The oracle excess prediction risk satisfies
\begin{equation}
 R_n^\star=\frac{\sigma^2d}{n}
 +\frac{\sigma^2}{n^2}\bigl[d(d+1)-\lambda_\infty^\star\tr(\Sigma^{-1})\bigr]
 +o(n^{-2}).
 \label{eq:ordinary-risk-expansion}
\end{equation}
\item \emph{Adjacent improvement.} The exact oracle risks satisfy
\begin{equation}
 R_n^\star-R_{n+1}^\star=\frac{\sigma^2d}{n^2}+o(n^{-2}).
 \label{eq:ordinary-adjacent-gap}
\end{equation}
In particular, $R_{n+1}^\star<R_n^\star$ for every sufficiently large $n$.
\end{enumerate}
\end{theorem}

The limit in \eqref{eq:ordinary-penalty-limit} also arises when prediction error is evaluated at the observed covariates \citep{mu2018on}; \citet[Proposition~2]{mu2021on} give it in the same penalty normalization.
Here the oracle minimizes expected error at an independent test covariate, after averaging over training samples. Parts~(ii) and~(iii) describe the risk and the gain from one observation for this oracle.

Consider two signals of equal length along eigendirections of the same covariance matrix, with the noise variance held fixed.
For a direction with eigenvalue $s$, we have $\beta^\top\Sigma^{-1}\beta=\norm\beta^2/s$.
The direction of greater variance therefore gives a larger limiting penalty in \eqref{eq:ordinary-penalty-limit} and a smaller coefficient of $n^{-2}$ in the oracle risk expansion \eqref{eq:ordinary-risk-expansion}.
The leading risk $\sigma^2d/n$ and the leading gain $\sigma^2d/n^2$, however, are the same for both signals.

For three covariance models, Figure~\ref{fig:ordinary-ridge} compares the estimated risk, estimated gain from one observation, and selected penalty with the benchmarks in Theorem~\ref{thm:ordinary-tail}.

To see why the limiting penalty depends on the signal direction while the leading gain does not, consider the risk at a bounded penalty.
The leading term, $\sigma^2d/n$, does not distinguish among bounded penalties.
There is a second difficulty: this term changes by only order $n^{-2}$ when one observation is added, so a first-order approximation need not determine the sign of the change in the oracle risk.
To obtain the next term, we expand the squared bias and variance conditional on the design and then average over the Gaussian design.
For every fixed $0\leq L<\infty$, this gives
\begin{equation}
 \sup_{0\leq\lambda\leq L}
 \biggl|R_n(\lambda)-\frac{\sigma^2d}{n}
 -\frac{\sigma^2d(d+1)-2\sigma^2\lambda\tr(\Sigma^{-1})+\lambda^2\beta^\top\Sigma^{-1}\beta}{n^2}\biggr|
 =O(n^{-3}).
 \label{eq:ordinary-compact-expansion}
\end{equation}
The coefficient of $n^{-2}$ is a quadratic in $\lambda$: its positive quadratic term comes from squared bias and its negative linear term from variance reduction.
The quadratic is uniquely minimized at $\lambda_\infty^\star$, but \eqref{eq:ordinary-compact-expansion} does not rule out a better penalty outside the interval on which we expanded the risk.

To rule out large penalties, we compare their risks with the risk of least squares.
For sufficiently large $n$ and $\lambda\leq n\lambda_{\min}(\Sigma)$, the squared bias is at least a positive constant times $\lambda^2/n^2$, whereas the variance saved relative to least squares is at most a constant times $\lambda/n^2$.
The constants depend only on the model, so the bias exceeds the variance saved once $\lambda$ exceeds a fixed constant in this range.
Above the cutoff $n\lambda_{\min}(\Sigma)$, the squared bias is bounded away from zero, while the least squares risk tends to zero.
Thus every oracle penalty stays in a fixed bounded interval. Comparing with the risk at $\lambda_\infty^\star$ narrows this interval to $[0,2\lambda_\infty^\star]$ for all sufficiently large $n$ (Lemma~\ref{lem:eventual-localization}).

On this interval, choosing $\lambda$ instead of $\lambda_\infty^\star$ raises the coefficient of $n^{-2}$ by $(\beta^\top\Sigma^{-1}\beta)(\lambda-\lambda_\infty^\star)^2$.
A penalty that stays a fixed distance from $\lambda_\infty^\star$ therefore incurs a risk cost of order $n^{-2}$, which the uniform $O(n^{-3})$ error in \eqref{eq:ordinary-compact-expansion} cannot offset.
Every sequence of minimizing penalties must therefore converge to $\lambda_\infty^\star$.
Although the minimizing penalties may differ at $n$ and $n+1$, the optimized risks have the same second-order coefficient in \eqref{eq:ordinary-risk-expansion}: the minimum of this quadratic.

The final step in Appendix~\ref{subapp:oracle-tail-proofs} is to subtract the optimized risk at $n+1$ from that at $n$.
The leading terms give $\sigma^2d/[n(n+1)]$. The common second-order coefficient multiplies $n^{-2}-(n+1)^{-2}$, so its contribution is only $O(n^{-3})$.
The remaining error is $o(n^{-2})$, so the positive leading difference determines the sign: $R_{n+1}^\star<R_n^\star$ for all sufficiently large $n$.

\subsection{A sufficient sample size for monotonicity}
\label{subsec:ordinary-onset}

Theorem~\ref{thm:ordinary-tail} shows that the oracle risk eventually decreases. We now give a sample size, expressed in terms of the model parameters, beyond which every additional observation strictly lowers that risk.
Our bound depends on the effective rank of the precision matrix and on the limiting oracle penalty measured in units of the smallest design variance:
\[
 r_{\mathrm{eff}}(\Sigma^{-1})
 =\frac{\tr(\Sigma^{-1})}{\norm{\Sigma^{-1}}_{\op}},
 \qquad
 \lambda_{\mathrm{rel}}=\frac{\lambda_\infty^\star}{\lambda_{\min}(\Sigma)}.
\]
Both are determined by the population parameters in \eqref{eq:ordinary-penalty-limit}; neither requires finding an optimal penalty at a finite sample size.

\begin{theorem}[An explicit sample size bound for monotonicity]
\label{thm:ordinary-certificate}
Under the model assumptions of Theorem~\ref{thm:ordinary-tail}, set
\[
 N=
 \Bigl\lceil\max\bigl\{200d\max(1,\lambda_{\mathrm{rel}}),\;
 4d+5+\bigl(72r_{\mathrm{eff}}(\Sigma^{-1})+12\bigr)\lambda_{\mathrm{rel}}^2\bigr\}\Bigr\rceil .
\]
The oracle excess prediction risks satisfy
\begin{equation}
 R_n^\star-R_{n+1}^\star
 \geq\frac{\sigma^2d}{4(n-d-1)(n-d)}>0,
 \qquad n\geq N.
 \label{eq:ordinary-certified-gap}
\end{equation}
\end{theorem}

Since the least squares risk is $R_n(0)=\sigma^2d/(n-d-1)$ for $n>d+1$, the lower bound in \eqref{eq:ordinary-certified-gap} is one quarter of its decrease from $n$ to $n+1$.
The first term in the sample size bound controls where the oracle penalty can lie; the second makes the error in the risk expansion smaller than the gain from one observation.

The formula for $N$ requires no search. Let $N_{\rm cert}$ be the smallest integer $m>d+5$ that passes the scalar checks in Appendix~\ref{subapp:certificate}.
Passing the checks at $m$ proves \eqref{eq:ordinary-certified-gap} for every $n\geq m$. Since $N$ passes, $N_{\rm cert}\leq N$.
Both thresholds use population parameters; substituting estimates does not by itself preserve the guarantee.

Appendix~\ref{ex:worked-certificate} verifies that both thresholds equal $2778$ in a model with three covariates.
For the ill-conditioned model with the signal in the direction of smallest variance, the formula gives $1223$, while the numerical search returns $174$ (Table~\ref{tab:onsets}).
Neither threshold need be the first sample size from which the oracle risk strictly decreases.
Failure of a check at a smaller $n$ does not imply a risk increase; it means only that the check does not establish \eqref{eq:ordinary-certified-gap}.

Theorem~\ref{thm:ordinary-certificate} gives a sufficient sample size for a specified model.
When can the same multiple of the dimension suffice throughout a family of models?
Since the effective rank of the precision matrix is at most $d$, it is enough that the relative penalty $\lambda_{\mathrm{rel}}$ be bounded throughout the family.

\begin{corollary}[A sufficient sample size proportional to dimension]
\label{cor:ordinary-dimension-uniform}
Consider a family of models satisfying the assumptions of Theorem~\ref{thm:ordinary-certificate}.
If $\lambda_{\mathrm{rel}}\leq M<\infty$ throughout the family, then the risk bound \eqref{eq:ordinary-certified-gap} holds for every model in the family and every integer $n\geq d\lceil 200\max(1,M^2)\rceil$.
\end{corollary}

The multiplier depends only on $M$, so it is the same for every model in the family even when their dimensions differ.
Within each model, the comparison holds $d,\Sigma,\beta,\sigma^2$ fixed and optimizes the ridge penalty separately at $n$ and $n+1$.
This gives a sufficient range of aspect ratios $d/n$, not a sharp boundary.
Appendix~\ref{app:dimension-uniform} gives the proof and extends the same bound to fixed positive definite penalty matrices.

Ordinary ridge assigns the same penalty weight to every coefficient direction.
Section~\ref{sec:generalized-ridge} considers unequal weights, first fixed in advance and then determined by the training covariates, as in feature dropout.
\section{Generalized ridge regression and feature dropout}
\label{sec:generalized-ridge}
\label{sec:deterministic-core}
\label{sec:stable-penalties}

In this section, we extend eventual monotonicity of the oracle risk from
ordinary ridge regression to a class of generalized ridge estimators that
includes optimally tuned feature dropout. As in Section~\ref{sec:ordinary-ridge},
we consider a fixed linear model with Gaussian covariates and a nonzero signal.
Section~\ref{subsec:ridge-fixed-matrix} shows that a fixed positive definite
penalty matrix can change the limiting optimal penalty strength without
changing the leading decrease in risk from one additional observation,
$\sigma^2d/n^2$.
Section~\ref{subsec:ridge-dropout-identity} shows that averaging the dropout
loss over the masks gives a diagonal penalty matrix determined by the
training covariates.
Section~\ref{subsec:ridge-design-tuning} proves the same leading decrease for
penalty matrices that converge to a fixed matrix under a moment condition
and verifies that the dropout matrix satisfies this condition.

\subsection{Fixed penalty matrices}
\label{subsec:ridge-fixed-matrix}

Generalized ridge replaces the squared Euclidean norm in the objective
of Section~\ref{sec:setup} by $b^\top G b$, where $G\succ0$ is fixed.
Thus $G$ sets the relative penalties on different directions and
$\lambda$ sets their overall scale. For $0<\lambda<\infty$, the estimator is
\begin{equation}
 \widehat\beta_{n,\lambda}(G)
 =(X^\top X+\lambda G)^{-1}X^\top y.
 \label{eq:generalized-ridge}
\end{equation}
Write $R_n(\lambda;G)$ for its excess prediction risk averaged over
training samples at a fixed scalar penalty $\lambda$. The oracle risk
$R_n^\star(G)$ is the infimum of this expected risk over
$\lambda\in[0,\infty]$. At $\lambda=0$, we take
the least squares solution minimizing $b^\top G b$, as obtained by
letting $\lambda\downarrow0$. When $n\ge d$, the least squares
solution is unique almost surely. At $\lambda=\infty$, we take the zero estimator.

With $u=G^{1/2}b$, the penalty becomes $\lambda\norm u^2$ and the
design matrix becomes $XG^{-1/2}$. Since
$x^\top b=(G^{-1/2}x)^\top u$ for every test covariate $x$, the
prediction risk at each $\lambda$ is unchanged. The transformed model
has covariance $G^{-1/2}\Sigma G^{-1/2}$ and signal $G^{1/2}\beta$,
so Theorem~\ref{thm:ordinary-tail} gives the limiting oracle penalty
\begin{equation}
 \lambda_\infty^\star(G)
 :=\frac{\sigma^2\tr(\Sigma^{-1}G)}{\beta^\top G\Sigma^{-1}G\beta}.
 \label{eq:fixed-matrix-penalty-limit}
\end{equation}
As in \eqref{eq:ordinary-compact-expansion}, the trace comes from
variance reduction and the denominator from squared bias. Multiplying
$G$ by a positive constant divides the optimal penalty by the same
constant, without changing the fitted estimators or their risks.

\begin{figure}[tbp]
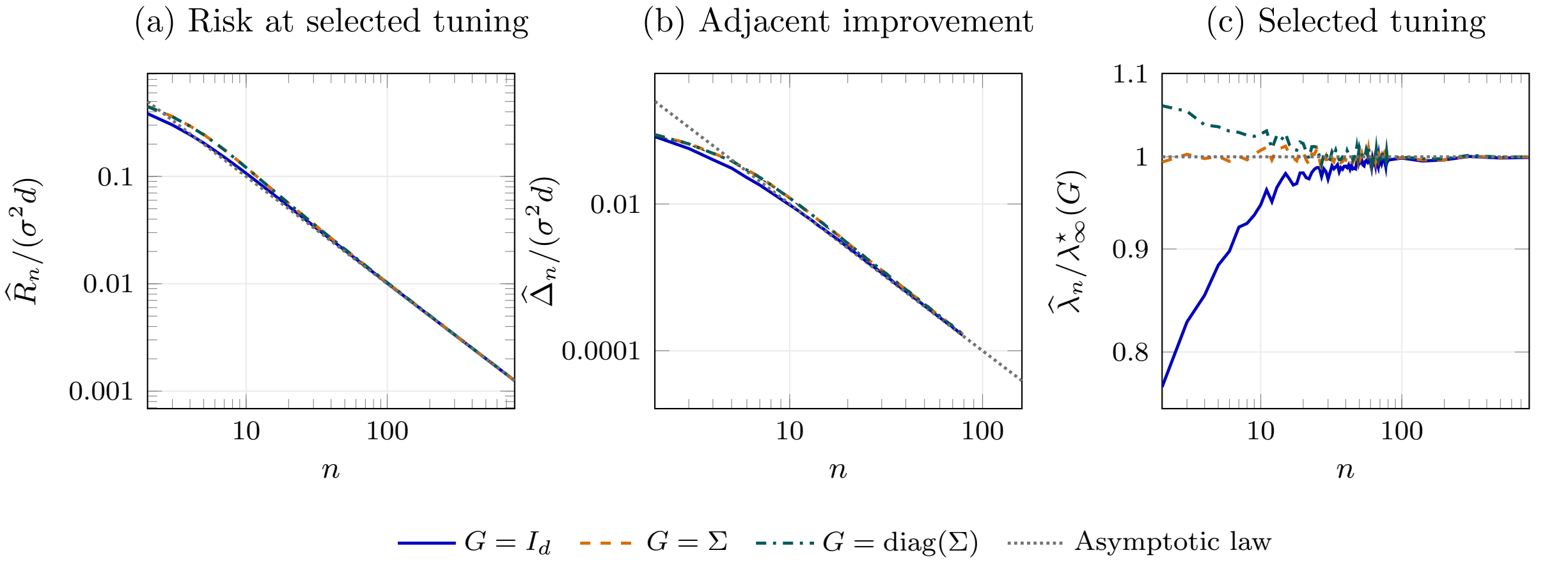

\centering
\begingroup
\pgfplotsset{storyline tuning/.style={ymin=0.75,ymax=1.1,ytick={0.8,0.9,1,1.1}}}
\StorylinePanels{generalized-ordinary_ridge}{generalized-covariance_aware}
 {generalized-population_diagonal}
 {$G=I_d$}{$G=\Sigma$}{$G=\operatorname{diag}(\Sigma)$}
 {penalty}{$\widehat\lambda_n/\lambda_\infty^\star(G)$}{800}
\endgroup
\caption{\textbf{Fixed penalty matrices in the same anisotropic model.}
In the model with moderate anisotropy, we compare ordinary, covariance-aware, and
population-diagonal ridge. Panels (a) and (b) show the estimated risks and
gains divided by $\sigma^2d$; the reference curves are $1/n$ and
$1/n^2$, respectively (Theorem~\ref{thm:deterministic-tail}).
Panel (c) divides each selected penalty by its own limit: the reference
line at one represents a different penalty strength for each matrix.
Monte Carlo error is reported as in Figure~\ref{fig:ordinary-ridge}. The population-diagonal estimator
here is not empirical feature dropout.}
\label{fig:ridge-risk}
\label{fig:ridge-curves}
\end{figure}

The change of coordinates preserves both $d$ and $\sigma^2$, so the
leading decrease in oracle risk remains $\sigma^2d/n^2$ for every fixed $G$.
Figure~\ref{fig:ridge-curves} compares three penalty matrices in the same
model against their common benchmarks for risk and gain. For $G=\Sigma$,
the tuning curve stays near one even at small sample sizes: the transformed
covariates are isotropic, so the limiting penalty is already optimal at
every sample size (Section~\ref{subsec:ridge-conjecture}).
For each fixed $G$, Theorem~\ref{thm:deterministic-tail} gives the full risk
expansion and Appendix~\ref{subapp:certificate} gives a sufficient sample size.

\subsection{Feature dropout as generalized ridge}
\label{subsec:ridge-dropout-identity}

Fix a retention probability $\gamma\in(0,1]$. Let the entries of the masks
$m_i$ be independent Bernoulli$(\gamma)$ variables across features and
observations, independent of the training data. Inverted dropout uses the
masked covariate $\widetilde x_i=\gamma^{-1}(m_i\odot x_i)$.
Conditional on the data, the masked prediction has mean $x_i^\top b$.
Its variance adds to the squared residual, and independence across features
makes this variance a sum of coordinatewise terms. Averaging the squared
training loss over the masks therefore gives
\begin{equation}
 \E_m\sum_{i=1}^n(y_i-\widetilde x_i^\top b)^2
 =\norm{y-Xb}^2+
 \frac{1-\gamma}{\gamma}b^\top\operatorname{diag}(X^\top X)b.
 \label{eq:dropout-loss-identity}
\end{equation}
Minimizing this loss over $b$ at fixed $\gamma$ gives a generalized
ridge fit with
\begin{equation}
 G_n=\operatorname{diag}(X^\top X/n),
 \qquad \lambda=n(1-\gamma)/\gamma.
 \label{eq:dropout-effective-penalty}
\end{equation}
Each diagonal entry of $G_n$ is the sample second moment of the
corresponding feature. Varying $\gamma$ changes the scalar penalty
$\lambda$, not these relative weights.
Replacing $G_n$ by $\operatorname{diag}(\Sigma)$, as in the
population-diagonal comparison in Figure~\ref{fig:ridge-curves}, would
change the estimator.

For $0<\gamma<1$, dropout and generalized ridge give the same penalized
fit even when $n<d$. Full column rank matters only at $\gamma=1$:
when $n\ge d$, the least squares solution is unique almost surely.
At $\gamma=0$, we define the fit by its limit, the zero estimator.
For $n\ge d$, \eqref{eq:dropout-effective-penalty} therefore gives the
same oracle risk whether we tune the deterministic retention probability
over $[0,1]$ or the deterministic scalar penalty over $[0,\infty]$.
Appendix~\ref{subapp:dropout-representation}
gives the normal equations and treats the least squares endpoint when the
design is rank deficient.

\subsection{Penalty matrices computed from the design}
\label{subsec:ridge-design-tuning}

The change of variables used for fixed $G$ does not settle the dropout
problem: when $G_n$ depends on $X$, the transformed design need not
have independent Gaussian rows. We now allow the penalty matrix $G_n$
to depend on the training covariates but not on the responses.
In $R_n(\lambda;G_n)$ we average over the training data, including the
randomness of $G_n$, before taking the infimum over deterministic
$\lambda$. In particular, $R_n^\star(G_n)$ is not a risk minimized
separately for each realized matrix.

\begin{theorem}[Oracle tuning with a design-dependent penalty matrix]
\label{thm:gaussian-stable-penalty}
Suppose Assumption~\ref{ass:regression-model} holds with
$x_i\sim N(0,\Sigma)$ and $\beta\ne0$. Hold $d,\Sigma,\beta,\sigma^2$
fixed as $n$ varies. Let $G_n=G_n(X)$ be positive definite almost surely
and suppose that for some fixed $G\succ0$,
\begin{equation}
 \E\norm{G_n-G}_{\op}^8\to0.
 \label{eq:gaussian-penalty-stability}
\end{equation}
For all sufficiently large $n$, $R_n(\lambda;G_n)$ has a global
minimizer. Let $\lambda_n^\star$ be any such minimizer. Then:
\begin{enumerate}
\renewcommand{\labelenumi}{(\roman{enumi})}
\item \emph{Oracle tuning.} Every such sequence satisfies
\begin{equation}
 \lambda_n^\star\to\lambda_\infty^\star(G).
 \label{eq:gaussian-stable-penalty-limit}
\end{equation}
\item \emph{Optimized risk.} The oracle excess prediction risk satisfies
\begin{equation}
 R_n^\star(G_n)
 =\frac{\sigma^2d}{n}
 +\frac{\sigma^2}{n^2}
 \bigl[d(d+1)-\lambda_\infty^\star(G)\tr(\Sigma^{-1}G)\bigr]
 +o(n^{-2}).
 \label{eq:gaussian-stable-risk}
\end{equation}
\item \emph{Adjacent improvement.} For all sufficiently large $n$,
\begin{equation}
 R_n^\star(G_n)-R_{n+1}^\star(G_{n+1})
 =\frac{\sigma^2d}{n^2}+o(n^{-2})>0.
 \label{eq:gaussian-stable-gap}
\end{equation}
\end{enumerate}
\end{theorem}

In \eqref{eq:gaussian-stable-gap}, the penalty matrix is recomputed and
the scalar penalty is optimized separately at each sample size.
By \eqref{eq:gaussian-stable-risk} and the expansion for fixed $G$
(Theorem~\ref{thm:deterministic-tail}), using $G_n$ instead of $G$
changes the oracle risk by only $o(n^{-2})$. The gain from one additional
observation therefore differs from the gain for fixed $G$ by only
$o(n^{-2})$, too little to offset its leading term $\sigma^2d/n^2$.
This proves strict decrease for all sufficiently large $n$, but does
not give an explicit sufficient sample size.

The penalty matrix first enters the risk expansion at order $n^{-2}$.
To identify its coefficient, the proof controls products of $G_n$ and
the inverse sample covariance without assuming they are independent.
Under \eqref{eq:gaussian-penalty-stability}, this gives the same limiting
quadratic in $\lambda$ as for fixed $G$, uniformly on every bounded
penalty interval. No particular rate of convergence in
\eqref{eq:gaussian-penalty-stability} is needed. A separate comparison
with least squares shows that, for large penalties, the squared bias
exceeds the variance saved. All oracle penalties therefore lie in a common
bounded interval for sufficiently large $n$. On that interval, the
limiting quadratic has the unique minimizer $\lambda_\infty^\star(G)$,
which gives \eqref{eq:gaussian-stable-penalty-limit}; minimizing the
expansion gives \eqref{eq:gaussian-stable-risk}.
Appendix~\ref{subapp:gaussian-stability} specializes the proof in
Appendix~\ref{app:stable-penalty} to Gaussian covariates. The condition
on the eighth moment is sufficient; we do not claim it is necessary.

For the dropout matrix $G_n$ in \eqref{eq:dropout-effective-penalty},
Lemma~\ref{lem:dropout-stability} shows that $G_n$ is positive definite
almost surely and satisfies \eqref{eq:gaussian-penalty-stability} with
$G=D_\Sigma=\operatorname{diag}(\Sigma)$.
Since tuning the retention probability is equivalent to tuning the scalar
penalty for $n\ge d$ (Section~\ref{subsec:ridge-dropout-identity}),
Theorem~\ref{thm:gaussian-stable-penalty} applies to optimally tuned dropout.
The limiting scalar penalty is
\begin{equation}
 \lambda_{\rm drop}:=\lambda_\infty^\star(D_\Sigma)
 =\frac{\sigma^2\tr(\Sigma^{-1}D_\Sigma)}
        {\beta^\top D_\Sigma\Sigma^{-1}D_\Sigma\beta}.
 \label{eq:dropout-geometry-summaries}
\end{equation}

\begin{corollary}[Eventual monotonicity of the optimal dropout risk]
\label{cor:dropout}
Under the model assumptions of Theorem~\ref{thm:gaussian-stable-penalty},
consider feature dropout as defined in Section~\ref{subsec:ridge-dropout-identity}.
Let $R_{n,\rm drop}^\star$ be the infimum of expected excess prediction
risk over deterministic retention probabilities $\gamma\in[0,1]$.
\begin{enumerate}
\renewcommand{\labelenumi}{(\roman{enumi})}
\item \emph{Oracle tuning.} For each sufficiently large $n$, the infimum
is attained. Let $\gamma_n^\star$ be any minimizing retention probability.
Then $\gamma_n^\star>0$ eventually, and every such sequence satisfies
\begin{equation}
 n\frac{1-\gamma_n^\star}{\gamma_n^\star}
 \to\lambda_{\rm drop},
 \qquad
 1-\gamma_n^\star=\frac{\lambda_{\rm drop}}n+o(n^{-1}).
 \label{eq:dropout-tuning-law}
\end{equation}
\item \emph{Optimized risk.} The oracle excess prediction risk satisfies
\begin{equation}
 R_{n,\rm drop}^\star
 =\frac{\sigma^2d}{n}
 +\frac{\sigma^2}{n^2}
 \bigl[d(d+1)-\lambda_{\rm drop}\tr(\Sigma^{-1}D_\Sigma)\bigr]
 +o(n^{-2}).
 \label{eq:dropout-risk-expansion}
\end{equation}
\item \emph{Adjacent improvement.} For all sufficiently large $n$,
\begin{equation}
 R_{n,\rm drop}^\star-R_{n+1,\rm drop}^\star
 =\frac{\sigma^2d}{n^2}+o(n^{-2})>0.
 \label{eq:dropout-adjacent-gap}
\end{equation}
\end{enumerate}
\end{corollary}

With dropout retuned at each sample size, one additional observation
strictly lowers the expected prediction risk for all sufficiently large $n$.
This answers the question of \citet{yang2024dropout} for sufficiently large
samples; whether the optimal dropout risk is nonincreasing at every sample
size remains open. The conclusion for tuning is different. Since
$1-\gamma=\lambda/(n+\lambda)$, the optimal drop probability is
asymptotic to $\lambda_{\rm drop}/n$, but \eqref{eq:dropout-tuning-law}
does not imply that it decreases at every step.
Appendix~\ref{subapp:dropout-law} gives the proof.

\begin{figure}[tbp]
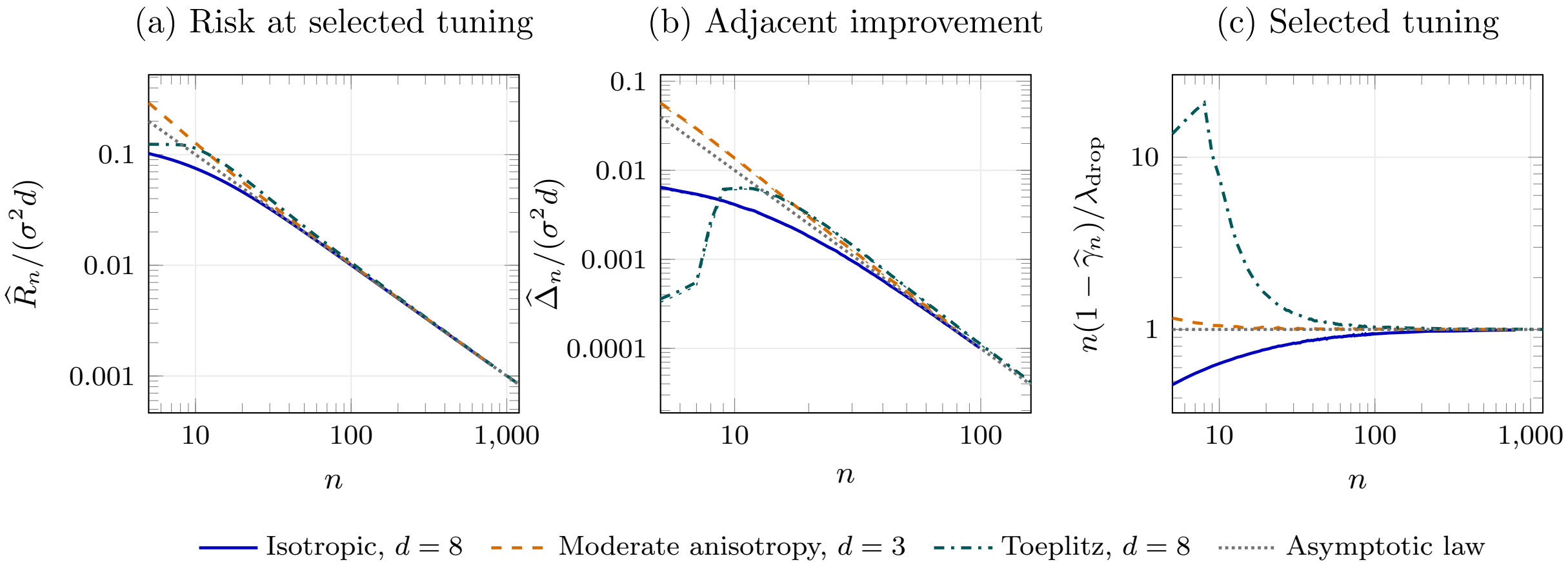

\centering
\begingroup
\pgfplotsset{storyline domain/.style={xmin=5,log basis x=10,
 restrict expr to domain={rawx}{5:1200},
 unbounded coords=jump,filter discard warning=false}}
\StorylinePanels{dropout-isotropic}{dropout-moderate}{dropout-toeplitz}
 {Isotropic, $d=8$}{Moderate anisotropy, $d=3$}{Toeplitz, $d=8$}
 {drop}{$n(1-\widehat\gamma_n)/\lambda_{\rm drop}$}{1200}
\endgroup
\caption{\textbf{Optimally tuned feature dropout with a penalty matrix estimated from the design.}
For the models in Figure~\ref{fig:ordinary-ridge}, panels (a) and (b)
scale risk and gain by $\sigma^2d$. Each fit uses the sample diagonal
$\operatorname{diag}(X^\top X/n)$.
Panel (c) plots $n(1-\widehat\gamma_n)/\lambda_{\rm drop}$ using the
numerically selected retention probability; its oracle counterpart tends to one.
Corollary~\ref{cor:dropout} supplies all three reference laws.
The nominal Monte Carlo lower bounds in panel (b) condition on the selected
penalties and concern the gain at those penalties, not the oracle gain. All panels omit
$n<5$: at any fixed $0<\gamma<1$, the excess risk conditional on
the design has infinite second moment over designs for $n\leq4$ and
infinite mean for $n\leq2$ (Proposition~\ref{prop:dropout-risk-moments}).}
\label{fig:dropout-risk}
\label{fig:dropout-curves}
\end{figure}

In the Toeplitz model in Figure~\ref{fig:dropout-curves}(b), the estimated
gain from five to six observations at the numerically selected penalties
is positive, but only about $0.9\%$ of the leading term in
\eqref{eq:dropout-adjacent-gap}.

\FloatBarrier 
\section{Numerical study}
\label{sec:numerics}

In this section, we ask whether the gain from one additional observation
is already positive at sample sizes where the leading term
$\sigma^2d/n^2$ is still a poor approximation.
Section~\ref{subsec:numerical-design} describes how we approximate oracle
tuning separately at each sample size and use independent simulations to
estimate the risk difference at the selected penalties.
Section~\ref{subsec:numerical-gaps} compares the sign of the estimated gain
and its size relative to $\sigma^2d/n^2$ across four methods and six
Gaussian models.

\subsection{Simulation design and risk estimation}
\label{subsec:numerical-design}

We compare three methods with fixed penalty matrices: ordinary ridge
uses $I_d$, covariance-aware ridge uses $\Sigma$, and population-diagonal
ridge uses $\operatorname{diag}(\Sigma)$. The fourth method, feature
dropout, uses $\operatorname{diag}(X^\top X/n)$, replacing the
population second moments in the diagonal penalty by their sample
counterparts.

Table~\ref{tab:study-models} (Appendix~\ref{subapp:numerical-models})
describes the six Gaussian models. One pair varies signal alignment at
fixed prediction energy: the signals lie in the directions of smallest
and largest variance of the same ill-conditioned covariance matrix, with
$\beta^\top\Sigma\beta=1$ and the same noise variance in both models.
The other pair varies prediction energy at fixed alignment: rescaling the
signal in the model with moderate anisotropy reduces its prediction energy
from $2.51$ to $0.05$ without changing the covariance matrix or the
noise variance. The remaining two models have isotropic and Toeplitz
covariances.

For each model, method, and sample size $n$, we select a raw penalty
$\widehat\lambda_n$ by approximately minimizing the average excess
prediction risk over 5,000 simulated designs. For each design, we compute
the risk by integrating out the response noise and the test covariate.
We thus approximate the oracle choice of a single penalty at each sample
size rather than tune a penalty separately for each simulated data set.

We evaluate the selected penalties on 50,000 independent design paths
drawn separately from the tuning designs. On each path, we compute the
risk at $\widehat\lambda_n$ using the first $n$ observations and the
risk at $\widehat\lambda_{n+1}$ after adding one observation to the
same sample. We subtract the second risk from the first and average
these paired differences to obtain $\widehat\Delta_n$. For each method,
let $R_n(\lambda)$ denote its expected excess risk at penalty
$\lambda$. When both risks are finite, independence from the tuning
designs gives
\[
 \E\!\bigl[\widehat\Delta_n\mid\widehat\lambda_n,\widehat\lambda_{n+1}\bigr]
 =R_n(\widehat\lambda_n)-R_{n+1}(\widehat\lambda_{n+1}).
\]

This difference need not have the same sign as the oracle gain
$R_n^\star-R_{n+1}^\star$. At either sample size, using a numerically
selected penalty can only increase risk relative to the oracle minimum,
but the increase can be larger at either size. A positive Monte Carlo
lower bound therefore provides evidence of a risk decrease at the
selected penalties, not necessarily at the oracle penalties. We report
one-sided lower bounds at a nominal 95\% level, with a Bonferroni
adjustment within each model rather than across all six models
(Appendix~\ref{subapp:numerical-uncertainty}).

\subsection{Sign and magnitude of the estimated risk difference}
\label{subsec:numerical-gaps}
\label{subsec:numerical-convergence}

Across the six models, we compared four methods at a total of 744 pairs
of consecutive sample sizes. All 2,976 one-sided Monte Carlo lower bounds
were positive. Thus, for every method and every pair examined, the
simulations support a decrease in expected risk from $n$ to $n+1$
at the numerically selected penalties.

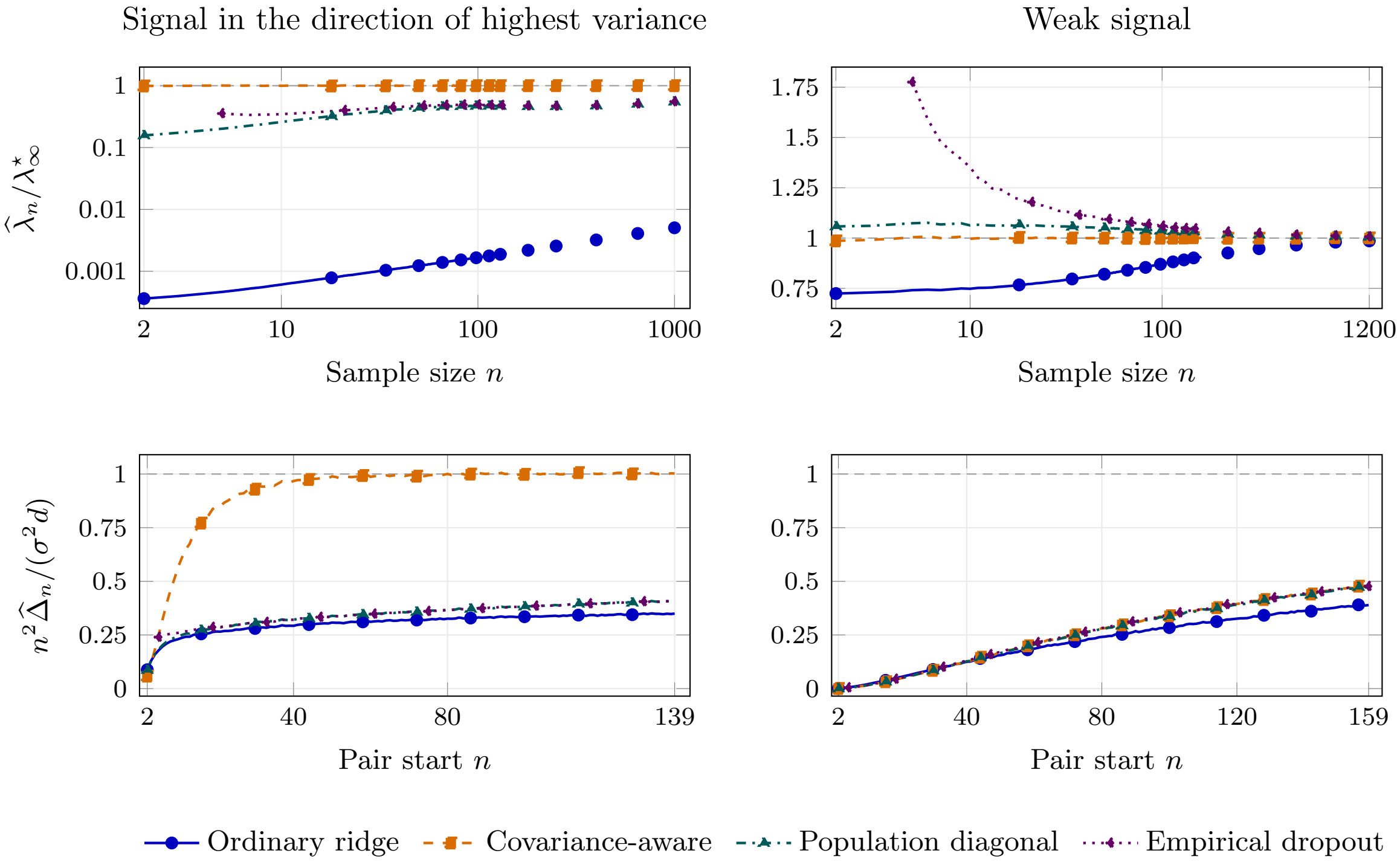
\begin{figure}[tbp]
\centering
\begingroup
\pgfplotsset{
 stress ordinary/.style={blue!75!black,solid,mark=*},
 stress covariance/.style={orange!85!black,dashed,mark=square*},
 stress diagonal/.style={teal!70!black,dashdotted,mark=triangle*},
 stress dropout/.style={violet!80!black,dotted,mark=diamond*},
}
\newcommand{\StressBlock}[5]{%
 \addplot[stress ordinary,#5,restrict expr to domain={rawx}{#2:#3}]
   table[x=n,y=ordinary,col sep=comma]{figures/data/#1.csv};
 \addplot[stress covariance,#5,restrict expr to domain={rawx}{#2:#3}]
   table[x=n,y=covariance,col sep=comma]{figures/data/#1.csv};
 \addplot[stress diagonal,#5,restrict expr to domain={rawx}{#2:#3}]
   table[x=n,y=population_diagonal,col sep=comma]{figures/data/#1.csv};
 \addplot[stress dropout,#5,restrict expr to domain={rawx}{#4:#3}]
   table[x=n,y=dropout,col sep=comma]{figures/data/#1.csv};
}
\newcommand{\StressLimit}[1]{%
 \addplot[gray!75,densely dashed,thin,no marks]
   coordinates {(2,1) (#1,1)};}
\begin{tikzpicture}
\begin{groupplot}[
 group style={group size=2 by 2,horizontal sep=1.55cm,vertical sep=1.6cm},
 scale only axis,width=0.365\textwidth,height=0.16\textwidth,
 tick label style={font=\scriptsize},label style={font=\footnotesize},
 title style={font=\small},grid=major,grid style={gray!16},
 every axis plot/.append style={line width=0.8pt,mark size=1.6pt},
 unbounded coords=discard,filter discard warning=false,
 xmin=1.9,
]
\nextgroupplot[title={Signal in the direction of highest variance},
 xlabel={Sample size $n$},ylabel={$\widehat\lambda_n/\lambda_\infty^\star$},
 xmode=log,log basis x=10,log ticks with fixed point,xmax=1200,
 xtick={2,10,100,1000},xticklabels={2,10,100,1000},
 ymode=log,log basis y=10,ymin=0.00025,ymax=2,
 ytick={0.001,0.01,0.1,1},yticklabels={0.001,0.01,0.1,1}]
\StressLimit{1000}
\StressBlock{tuning-ill-high}{2}{140}{5}{mark repeat=16}
\StressBlock{tuning-ill-high}{141}{1000}{141}{only marks}

\nextgroupplot[title={Weak signal},xlabel={Sample size $n$},
 xmode=log,log basis x=10,log ticks with fixed point,xmax=1400,
 xtick={2,10,100,1200},xticklabels={2,10,100,1200},
 ymin=0.65,ymax=1.85,ytick={0.75,1,1.25,1.5,1.75}]
\StressLimit{1200}
\StressBlock{tuning-weak}{2}{160}{5}{mark repeat=16}
\StressBlock{tuning-weak}{161}{1200}{161}{only marks}

\nextgroupplot[xlabel={Pair start $n$},ylabel={$n^2\widehat\Delta_n/(\sigma^2d)$},
 xmin=0,xmax=143,xtick={2,40,80,139},ymin=-0.035,ymax=1.09,
 ytick={0,0.25,0.5,0.75,1},legend style={at={(1.14,-0.50)},
 anchor=north,legend columns=4,draw=none,font=\footnotesize,
 /tikz/every even column/.append style={column sep=0.18cm}}]
\addlegendimage{stress ordinary}\addlegendentry{Ordinary ridge}
\addlegendimage{stress covariance}\addlegendentry{Covariance-aware}
\addlegendimage{stress diagonal}\addlegendentry{Population diagonal}
\addlegendimage{stress dropout}\addlegendentry{Empirical dropout}
\StressLimit{139}
\StressBlock{gap-ill-high}{2}{139}{5}{mark repeat=14}

\nextgroupplot[xlabel={Pair start $n$},xmin=0,xmax=163,
 xtick={2,40,80,120,159},ymin=-0.035,ymax=1.09,ytick={0,0.25,0.5,0.75,1}]
\StressLimit{159}
\StressBlock{gap-weak}{2}{159}{5}{mark repeat=14}
\end{groupplot}
\end{tikzpicture}
\endgroup
\caption{\textbf{A positive risk improvement need not be close to its leading term.}
Top: selected raw penalty divided by its limiting value. For dropout,
the numerator is $n(1-\widehat\gamma_n)/\widehat\gamma_n$ and the
denominator is $\lambda_{\rm drop}$; the upper left panel uses a
logarithmic vertical scale. Bottom: estimated gain from $n$ to $n+1$
at the selected penalties, divided by $\sigma^2d/n^2$. The dashed
line at one marks agreement with each prediction. Isolated sample
sizes contribute tuning points but no adjacent gains. Dropout is shown
only for $n\geq5$; the curves for fixed penalty matrices also include smaller sizes.
The lower panels show point estimates, not lower bounds.}
\label{fig:tuning-convergence}
\label{fig:gap-convergence}
\end{figure}

In five models, the first comparison is from five to six observations.
The Monte Carlo bounds use a normal approximation, and for dropout at
fixed interior retention probabilities the paired risk difference has
finite variance exactly when $n\geq 5$
(Proposition~\ref{prop:dropout-risk-moments}). In the ill-conditioned
model with the signal in the direction of smallest variance, we chose to
start at $n=11$, the first sample size at which the moment used in the
separate threshold calculation is finite
(Appendix~\ref{subapp:numerical-models}). Neither starting value
identifies the sample size beyond which the exact oracle risk decreases
at every step.

To assess sensitivity to the risk calculation and the penalty search, we
repeated the first comparison in three models. We compared five observations
with six for the isotropic model and the model with moderate anisotropy.
For the signal in the direction of smallest variance, we compared eleven
observations with twelve.
To check the risk calculation, we held the penalty originally selected at
each size fixed and recomputed the risks on the original evaluation paths
using a singular value decomposition. Across the four methods and three
pairs, all twelve estimated gains differed from their archived values by
less than $2\times10^{-16}$. To check the penalty search, we retuned on
the original tuning designs using a wider search that included both
endpoints and refined each local minimum detected. Evaluating both sets
of penalties on the same paths with the same risk calculation, we found
that every estimated gain changed by less than $6\times10^{-10}$
(Appendix~\ref{subapp:numerical-replays}). These checks do not measure
variation across tuning samples or establish that the selected penalties
minimize population risk.

Figure~\ref{fig:tuning-convergence} turns from the sign of the estimated
gain to its magnitude: how closely does the oracle leading term predict
the decrease at the selected penalties in two other models? The top row
compares each selected raw penalty with its oracle limit; the bottom row
compares each estimated gain with $\sigma^2d/n^2$. A positive gain ratio
means that the estimated risk fell; a ratio close to one means that the
leading term also approximates the size of the decrease.

In the model with signal in the direction of highest variance, the
selected ordinary ridge penalty at $n=139$ is $0.00194$ times its
limit, while the estimated gain from 139 to 140 observations is $0.349$
times its leading term. For covariance-aware ridge, the corresponding
ratios are $0.997$ and $1.002$. Here $G=\Sigma$ makes the
transformed design isotropic, so the oracle penalty equals its limit at
every sample size (Sections~\ref{subsec:ordinary-oracle}
and~\ref{subsec:ridge-fixed-matrix}). The small departure of the penalty
ratio from one reflects numerical tuning.

The model with a weak signal shows that a penalty close to its limit need
not imply a gain close to its leading term. At both 159 and 160 observations,
the selected covariance-aware penalty is within $0.15\%$ of its oracle
value, yet the estimated gain is only $0.476$ times its leading term.
In fact, for all four methods the estimated risk decreases over this
pair, but by less than half the amount predicted by the leading term.
\section{Related work}
\label{sec:related-work}

In this section, we review work on whether the expected prediction risk of a given learning rule is nonincreasing with the training sample size.
Section~\ref{sec:numerics} compares risks at numerically selected penalties; the ridge conjecture concerns the minimum expected risk at each of two consecutive sample sizes in the same model.
A different question is whether one can modify a learning rule to guarantee monotonicity.

\paragraph{Monotonicity of learning curves.}
\citet{viering2019open} ask whether, for a given empirical risk minimizer, there is a sample size beyond which expected risk is nonincreasing for every distribution on a given domain.
For least squares, \citet{loog2019minimizers} exhibit risk increases at arbitrarily large sample sizes, but the distribution can vary with the sample size.
For ordinary ridge with isotropic Gaussian covariates, \citet[Theorem~1 and Lemma~2]{nakkiran2021optimal} show that one penalty is optimal at every sample size and that the risk at this penalty is nonincreasing.
Their Conjecture~1 asks whether the optimal risk remains nonincreasing for Gaussian covariates with arbitrary covariance.
Theorem~\ref{thm:ordinary-tail} establishes an eventual version in each fixed model under its assumptions.
Our counterexample rules out their proposed sufficient condition (Conjecture~2), not Conjecture~1.

\citet{mhammedi2021risk} constructs learners whose risks are nonincreasing with high probability.
In multiclass classification, \citet{bousquet2022monotone} transform any learning algorithm into one whose expected classification error is nonincreasing with sample size.
\citet{patil2022mitigating} use cross-validation to modify a prediction procedure so that its limiting risk is monotone in the aspect ratio.

\paragraph{Limiting risk and deterministic approximations.}
When dimension and sample size grow proportionally, one can study the limiting risk as a function of the aspect ratio.
\citet{dobriban2018high} derive a limiting ridge risk under a random-effects model. For Gaussian covariates with a block spectrum, \citet{chen2022spectral} obtain monotonicity of the optimized limiting risk when the signal energy in each eigenspace is proportional to its dimension.
\citet[Theorem~6]{patil2023generalized} dispense with this balance: with the limiting spectrum, signal alignment, and signal and noise energies held fixed, the optimized limiting risk is nondecreasing in the aspect ratio.
The connection to bagging is that optimizing the subsample size gives a monotone limiting risk for a bagged predictor \citep{patil2023bagging}, and the optimal full ensemble of ridgeless fits attains the same limiting risk as optimal ridge \citep{du2023subsample}.
\citet{patil2024optimal} also establish monotonicity under covariate and regression shift, over a range that permits negative penalties.
These monotonicity results compare limiting risks at distinct aspect ratios. If $d/n\to\gamma>0$, then $d/(n+1)\to\gamma$ as well, so the two consecutive sample sizes correspond to the same point on the limiting risk curve.

\citet[Proposition~5.4.7]{wei2024learning} compares sample sizes directly and shows that \citeauthor{sollich2001gaussian}'s \citeyearpar{sollich2001gaussian} deterministic approximation to ridge risk decreases with $n$ when the penalty is optimized at each sample size.
To infer the same ordering for the exact risks, one must also rule out a change in approximation error large enough to reverse the predicted decrease.
Theorem~\ref{thm:ordinary-tail} proves eventual decrease for the exact oracle risks.

\paragraph{Prediction at observed and independent covariates.}
In fixed dimension, \citet{mu2018on} study prediction of the regression mean at the observed covariates.
We instead evaluate prediction at an independent covariate and average over training samples before optimizing the penalty.
For a fixed penalty matrix, the part of the second-order risk expansion that depends on the penalty is the same quadratic in both settings.
Its minimizer therefore gives the same limiting penalty for ordinary ridge \citep[Proposition~2]{mu2021on}.
The risk levels, however, differ even for least squares: with $n>d+1$ independent Gaussian training covariates, the expected excess risk is $\sigma^2d/n$ at the observed covariates and $\sigma^2d/(n-d-1)$ at an independent draw \citep{rosset2020from}.
Thus the common penalty limit does not tell us whether one more observation lowers the optimal risk at an independent covariate.

For prediction at a new covariate, nonasymptotic approximations are available for ridge and kernel ridge regression \citep{cheng2024dimension,misiakiewicz2024nonasymptotic}. An approximation to each risk level need not resolve a difference of order $n^{-2}$.
For ordinary ridge, Theorem~\ref{thm:ordinary-certificate} uses inverse moments of a Wishart matrix \citep{matsumoto2012general} to bound the expansion error over the range containing the oracle penalties. This gives an explicit sufficient sample size, in terms of the model parameters, beyond which every additional observation lowers risk.

\paragraph{Penalty matrices and feature dropout.}
When the penalty matrix is the population covariance of the covariates, as in \citet{dicker2011dense}, whitening reduces generalized ridge to ordinary ridge with isotropic covariates.
The isotropic monotonicity result of \citet[Theorem~1]{nakkiran2021optimal} then applies at every sample size.
Section~\ref{sec:generalized-ridge} instead allows any fixed positive definite penalty matrix: with the signal held fixed and only the penalty strength optimized, the risk strictly decreases for all sufficiently large sample sizes.
Choosing the matrix itself is a different question. When risk is averaged over centered signals before tuning, the classical choice is a matrix proportional to the inverse signal covariance \citep{haitovsky1980generalized,wu2020optimal,jin2024meta}.
Proposition~\ref{prop:matching} quantifies the second-order cost of using another matrix even after optimizing its strength.

For feature dropout \citep{srivastava2014dropout}, the training covariates determine the penalty matrix.
Averaging the squared loss over the dropout masks gives a diagonal penalty matrix whose entries are the sample second moments of the features; the dropout rate controls the strength of the penalty \citep{wager2013dropout}.
\citet{yang2024dropout} ask whether the optimal dropout risk is nonincreasing at every sample size.
Their analysis compares an approximation to the risk at a fixed rate in a restricted range.
Corollary~\ref{cor:dropout} applies the generalized ridge result for penalty matrices computed from the training covariates to this empirical diagonal, with the dropout rate optimized separately at $n$ and $n+1$.
In each fixed Gaussian model covered by the corollary, the minimum expected prediction risk is strictly lower at $n+1$ for every sufficiently large $n$.

\paragraph{Cross-validation for ridge regression.}
Generalized cross-validation (GCV) was introduced for choosing a ridge penalty by \citet{golub1979generalized}; \citet{li1986asymptotic} established an asymptotic optimality result for this choice.
In proportional asymptotics, GCV and leave-one-out estimates are uniformly consistent for squared prediction risk over a range of ridge penalties \citep{patil2021uniform}. Extensions of both criteria estimate the prediction error distribution and its functionals \citep{patil2022estimating}.
\citet{wei2022more} analyze GCV accuracy under a local random matrix law, and \citet{misiakiewicz2024nonasymptotic} bound the error of GCV for kernel ridge regression.

GCV tuning in fixed dimension has also been studied in regularized system identification \citep{mu2018asymptotic,mu2024on}. For ordinary ridge, \citet[Theorem~6]{mu2021on} show that the GCV penalty converges to the limiting oracle penalty for prediction at the observed covariates.
Convergence of the selected penalty does not determine how the expected risk of the GCV fit changes when one observation is added.
The same responses select the penalty and estimate the coefficients, so the tuning error and the coefficient error are dependent.
For signals shrinking at rate $n^{-1/2}$, \citet{adusumilli2026from} characterize the limiting distribution of the scaled prediction loss under leave-one-out tuning in terms of a shrinkage estimator in a normal means model.
For deterministic inputs, \citet{ju2026excess} isolate the contribution of tuning to parameter mean squared error.
Section~\ref{subsec:discussion-gcv} assumes Gaussian covariates and Gaussian noise independent of the design. With the dimension, nonzero signal, and positive definite penalty matrix held fixed, we recover the same tuning coefficient after whitening for prediction at an independent covariate.
Tuning raises this risk above the oracle risk at order $n^{-2}$, but the coefficient of that cost is the same at $n$ and $n+1$.
Thus one more observation lowers the expected risk of the GCV fit by $\sigma^2d/n^2+o(n^{-2})$, a strict decrease for every sufficiently large $n$.

\paragraph{Non-Gaussian covariates.}
Section~\ref{subsec:discussion-nongaussian} returns to oracle tuning and allows non-Gaussian covariates.
\citet[Theorem~4]{nakkiran2021optimal} give an example in which the optimal ridge risk is higher with two observations than with one.
\citet{bochkov2026multiple} construct, for every $d\ge 2$, a $d$-dimensional model in which the optimal ridge risk has at least $d-1$ local maxima as the sample size grows.
In both examples the noise variance depends on the covariates.
We retain constant conditional noise variance and impose moment and small-ball conditions on the covariates.
The latter condition lets us use the bounds of \citet{mourtada2022exact} to control inverse moments of the sample covariance.
Under the penalty stability condition of Section~\ref{subsec:discussion-nongaussian}, the leading term in the oracle excess risk remains $\sigma^2d/n$.
The fourth moment of the whitened covariates changes the second-order coefficient, but that coefficient is the same at consecutive sample sizes within a fixed model.
The leading decrease therefore agrees with the Gaussian oracle result.
\section{Extensions and discussion}
\label{sec:discussion}

In this section, we extend the eventual monotonicity results of Sections~\ref{sec:ordinary-ridge} and~\ref{sec:generalized-ridge} in two separate directions.
Section~\ref{subsec:discussion-gcv} replaces oracle tuning with generalized cross-validation for a fixed penalty matrix, assuming Gaussian covariates and Gaussian noise independent of the design.
Section~\ref{subsec:discussion-nongaussian} retains oracle tuning but allows non-Gaussian covariates satisfying moment and small-ball conditions.
Section~\ref{subsec:discussion-boundaries} proves monotonicity in one dimension and identifies where a counterexample to Conjecture~1 could still occur in higher dimensions.

\subsection{Tuning by generalized cross-validation}
\label{subsec:discussion-gcv}

Fix a penalty matrix $G\succ0$, and suppose the covariates are Gaussian and the noise is $N(0,\sigma^2 I_n)$, independent of the design. The dimension and the nonzero signal are fixed.
For $n>d$, let $L_\lambda=X(X^\top X+\lambda G)^{-1}X^\top$ be the matrix mapping the responses to their fitted values.
Generalized cross-validation (GCV) selects the smallest minimizer $\widehat\lambda_n^{\rm GCV}$ over $[0,\infty]$ of
\begin{equation}
 \operatorname{GCV}_n(\lambda)
 =\frac{n^{-1}\norm{(I-L_\lambda)y}^2}
        {\{1-\tr(L_\lambda)/n\}^2}.
 \label{eq:discussion-gcv}
\end{equation}
At infinity the fit is zero and the score is defined by continuity.
For each training sample $(X,y)$, we use the same responses $y$ to select $\widehat\lambda_n^{\rm GCV}$ and to fit the ridge coefficients at that penalty.
Denote the resulting estimator by $\widehat\beta_n^{\rm GCV}$.
Its expected excess prediction risk $R_n^{\rm GCV}=R(\widehat\beta_n^{\rm GCV})$ averages the squared prediction error in \eqref{eq:excess-risk} over the training sample and an independent test covariate.

Theorem~\ref{thm:gcv-tail} gives the same leading gain from one more observation as for the oracle:
\[
 R_n^{\rm GCV}-R_{n+1}^{\rm GCV}=\frac{\sigma^2d}{n^2}+o(n^{-2}).
\]
Thus the expected risk of the GCV fit strictly decreases for all sufficiently large $n$, even though it exceeds the oracle risk at the same sample size.
The selected penalty fluctuates around $\lambda_\infty^\star(G)$ on the $n^{-1/2}$ scale, and part of this fluctuation is correlated with the error in the least squares coefficients.
Equation~\eqref{eq:gcv-same-sample-cost} shows that the resulting increase in risk is $R_n^{\rm GCV}-R_n^\star(G)=C/n^2+o(n^{-2})$, where $C>0$ does not depend on $n$.
The tuning cost therefore changes by only $o(n^{-2})$ from $n$ to $n+1$, leaving the leading risk decrease unchanged.

For ordinary ridge with $\Sigma=I_d$, the tuning cost has coefficient $C=4\sigma^4d/\norm\beta^2$.
For every fixed $G\succ0$, the tuning coefficient agrees after whitening with that of \citet{ju2026excess} for parameter mean squared error under a deterministic design.

Since the denominator in \eqref{eq:fixed-matrix-penalty-limit} is positive for $\beta\ne0$, substituting consistent estimates of $\sigma^2$, $\Sigma^{-1}$, and $\beta$ gives a consistent estimate of $\lambda_\infty^\star(G)$.
Consistency of the penalty alone does not establish monotonicity of the risk of this plug-in fit.

The GCV theorem assumes a fixed penalty matrix and a fixed nonzero signal. It does not cover dropout tuned by GCV or non-Gaussian noise. Nor does it apply to leave-one-out cross-validation or to cross-validation with a fixed number of folds.
For signals shrinking at rate $n^{-1/2}$, even the scale of the oracle raw penalty can change from constant to order $n$ (Remark~\ref{rem:gcv-local-signal}).

\subsection{Oracle tuning with non-Gaussian covariates}
\label{subsec:discussion-nongaussian}

We now return to oracle tuning, keeping the dimension and the nonzero signal fixed but allowing the covariates in Assumption~\ref{ass:regression-model} to be non-Gaussian. As in Section~\ref{subsec:ridge-design-tuning}, the penalty matrix $G_n\succ0$ may be computed from the design, but not from the responses; its scalar multiplier is chosen after averaging the risk over training samples.
At each fixed multiplier, the fit is linear in the responses conditional on the design, so the conditional mean of zero and conditional covariance $\sigma^2 I_n$ in Assumption~\ref{ass:regression-model} suffice; the noise need not be Gaussian.

For the whitened covariate $z=\Sigma^{-1/2}x$, Theorem~\ref{thm:stable-penalty} assumes a finite sixteenth moment and the small-ball condition \eqref{eq:small-ball}.
The moment assumption bounds fluctuations of the sample covariance about its population value.
The small-ball condition addresses a different problem: it limits the probability that a projection $u^\top z$ is close to zero, uniformly over unit directions $u$.
This gives moment bounds for the inverse sample covariance for all sufficiently large $n$ \citep{mourtada2022exact}.
These are sufficient conditions; we do not claim they are necessary.

Suppose $G_n$ converges to a fixed $G\succ0$ as in \eqref{eq:gaussian-penalty-stability}.
For the same $\Sigma,\beta,\sigma^2$, and $G$, only the least squares contribution to the second-order risk coefficient in \eqref{eq:gaussian-stable-risk} can change.
It comes from the squared fluctuations of the sample covariance and equals $\sigma^2(\E\norm z^4-d)$, in place of the Gaussian value $\sigma^2d(d+1)$.
This term does not depend on the penalty, so the limiting oracle penalty remains $\lambda_\infty^\star(G)$.
Within a fixed model, the coefficient of $n^{-2}$ is the same at both sample sizes.
Its contribution to the risk decrease is therefore only $O(n^{-3})$, while the leading risk term $\sigma^2d/n$ gives a decrease of $\sigma^2d/n^2+o(n^{-2})$.
In particular, the oracle risk for empirical dropout eventually decreases, and the optimal drop probability still has leading term $\lambda_{\rm drop}/n$ (Corollary~\ref{cor:nongaussian-dropout}).
Unlike the Gaussian result for a fixed penalty matrix, this extension gives no explicit sample size from which the decrease is guaranteed.

\subsection{Scalar regression and the ridge monotonicity conjecture}
\label{subsec:discussion-boundaries}

Under Assumption~\ref{ass:regression-model}, if $d=1$, $\beta\ne0$, and the penalty matrix $G>0$ is fixed, the oracle risk strictly decreases at every sample size (Proposition~\ref{prop:exact-scalar}).
The same penalty minimizes the conditional risk for every realized design and therefore also minimizes the expected risk.
At this penalty, the conditional excess risk is $\sigma^2\Sigma/(\sum_{i=1}^n x_i^2+\sigma^2/\beta^2)$, where $\Sigma=\E x_i^2$.
Adding one observation increases the denominator by $x_{n+1}^2$.
Since $\Sigma>0$, this increment is nonnegative and is strictly positive with positive probability.
The expected risk therefore decreases strictly at every step, without the additional moment or small-ball conditions of Section~\ref{subsec:discussion-nongaussian}.

Averaging over signals before tuning answers a different question.
Suppose the covariates are Gaussian and the signal is independent of the design and noise, with second moment matrix $C=\E(\beta\beta^\top)\succ0$.
For each fixed penalty matrix $G$, we first average the risk over signals and then choose one penalty strength for the whole population at each sample size.
Proposition~\ref{prop:matching} quantifies the resulting cost, at order $n^{-2}$, of using a matrix that is not proportional to $C^{-1}$.
This compares matrices after tuning their strengths; it does not determine whether one more observation lowers the oracle risk for each fixed signal.

Return now to ordinary ridge under the model assumptions of Theorem~\ref{thm:ordinary-tail}.
Theorem~\ref{thm:ordinary-certificate} gives an explicit threshold $N$ such that $R_{n+1}^\star<R_n^\star$ for every $n\geq N$.
Across models with the same $d$, $\Sigma$, and $\sigma^2$, the sufficient bound can grow arbitrarily large as $\norm\beta$ tends to zero.
Within each comparison, however, the signal is fixed.
The bound is sufficient: a larger value does not imply that the risk increases at any smaller sample size.
Corollary~\ref{cor:ordinary-dimension-uniform} gives a common multiple of $d$ when the relative penalty is uniformly bounded across a family of models.

To prove Conjecture~1 of \citeauthor{nakkiran2021optimal}, it therefore suffices to show that $R_{n+1}^\star\leq R_n^\star$ for $1\leq n<N$ in each fixed model.
Theorem~\ref{thm:ordinary-certificate} leaves finitely many comparisons per model; it does not give a single finite list that suffices for all models.
The counterexample in Section~\ref{subsec:ridge-matrix-condition} violates a matrix inequality at a specified penalty, and the numerical comparisons in Section~\ref{sec:numerics} evaluate risks at selected penalties; neither establishes an increase in oracle risk.
A counterexample to Conjecture~1 would require one Gaussian model and one sample size for which $R_{n+1}^\star>R_n^\star$, with all model parameters held fixed and the infimum of expected risk taken separately over the ridge penalty at each sample size.

\section*{Acknowledgments}
We thank Anthropic and OpenAI for providing complimentary access to Claude and ChatGPT, which assisted with numerical experiments, exact computational checks, verification and simplification of proofs, the Lean formalization, literature searches, and proofreading.
We assume full responsibility for all paper content.

\bibliographystyle{plainnat}
\bibliography{references}

\clearpage
\appendix
\pdfbookmark[0]{Supplement}{supplement}
\begin{center}
\Large\bfseries\fbox{Supplement}
\end{center}
\bigskip

This supplement accompanies the paper ``\manuscripttitle''.
The supplement is organized as follows.
Appendix~\ref{app:section2} gives the matrix counterexample.
Appendix~\ref{app:section3} develops the Gaussian bounds used for ordinary
ridge and for the generalized ridge results in Appendix~\ref{app:section4}.
Appendix~\ref{app:section5} describes the numerical study;
Appendix~\ref{app:section7} proves the extensions in Section~\ref{sec:discussion}.
A detailed outline is provided below.

\startcontents[supplement]
{\setlength{\parskip}{.3\baselineskip}%
 \printcontents[supplement]{}{1}{\setcounter{tocdepth}{2}}}
\clearpage
\section[Details for Section 2]{Details for Section~\ref{sec:setup}}
\label{app:section2}
\label{app:conjecture2}

In this appendix, we show that the first matrix inequality in Conjecture~2 of
\citet{nakkiran2021optimal} can fail. Proposition~\ref{prop:counterexample}
shows that, at a fixed penalty, adding an observation can increase the squared
prediction bias averaged over the design when the signal lies along a heavily
penalized coordinate. Corollary~\ref{cor:thresholds} gives explicit bounds
that verify this increase from one observation to two in the example
with seven covariates from Section~\ref{subsec:ridge-matrix-condition}.

\subsection{A counterexample to the matrix conjecture}

Work in the whitened coordinates of Section~\ref{subsec:ridge-matrix-condition},
and give the first coordinate penalty weight $\eta\geq1$ and the remaining
coordinates weight one.
Let $Z_m\in\R^{m\times d}$ have independent standard Gaussian entries and
put $W_m=Z_m^\top Z_m$. For $\lambda>0$, define
\begin{equation}
 \begin{aligned}
 Q_\eta&=\operatorname{diag}(\eta,1,\ldots,1),&
 A_{m,\lambda}^{(\eta)}&=(W_m+\lambda Q_\eta)^{-1},\\
 M_m(\eta,\lambda)&=\lambda^2\E[(A_{m,\lambda}^{(\eta)})^2],&
 H_m(\eta,\lambda)&=\E\norm{A_{m,\lambda}^{(\eta)}Z_m^\top}_F^2
                  =\E\tr(A_{m,\lambda}^{(\eta)}W_mA_{m,\lambda}^{(\eta)}).
 \end{aligned}
 \label{eq:c2-definitions}
\end{equation}
These expectations are finite: the resolvent is bounded in operator norm
by $\lambda^{-1}$, and $\E\tr W_m=md$.
In the original coordinates of Section~\ref{subsec:ridge-matrix-condition},
this choice corresponds to ordinary ridge with $\Sigma=Q_\eta^{-1}$:
when $\eta>1$, the first coordinate has the smallest covariate variance.
Write
$\Delta M_n=M_n-M_{n+1}$ and $\Delta H_n=H_n-H_{n+1}$, with
$(\eta,\lambda)$ held fixed on both sides. In this notation, the two
proposed inequalities, for every $n\geq1$, $d\geq n$, and
$\lambda>0$, are
\begin{align}
 \Delta M_n(\eta,\lambda)&\succeq0,
 \label{eq:c2-first-condition}\\
 \Delta M_n(\eta,\lambda)
 -\Delta H_n(\eta,\lambda)
       \frac{\partial_\lambda M_n(\eta,\lambda)}
            {\partial_\lambda H_n(\eta,\lambda)}
 &\succeq0.
 \label{eq:c2-second-condition}
\end{align}
The original notation for $M_n$ is $G_\lambda^n$.
The denominator in \eqref{eq:c2-second-condition} is strictly negative.
Indeed, with $T=Q_\eta^{-1/2}W_nQ_\eta^{-1/2}$,
\[
 \partial_\lambda H_n
 =-2\E\tr\{Q_\eta^{-1}T(T+\lambda I_d)^{-3}\}<0.
\]
Here $T$ is nonzero almost surely for $n\geq1$. Differentiation under
expectation is justified on each compact subinterval of $(0,\infty)$
by the resolvent bound and the finite Gaussian moments.

For the whitened signal $\theta=\Sigma^{1/2}\beta$, the squared prediction bias averaged over the
design is $(Q_\eta\theta)^\top M_n(Q_\eta\theta)$. Thus the bias matrix for
$\theta$ is $Q_\eta M_nQ_\eta$; writing the quadratic form with $M_n$
alone requires using $Q_\eta\theta$ in place of $\theta$. Since $Q_\eta$
is invertible, $Q_\eta\theta$ ranges over all directions as $\theta$
varies. Hence the squared bias is nonincreasing for every signal if and only
if $\Delta M_n\succeq0$. The same change of variables applies to
\eqref{eq:c2-second-condition}, since $Q_\eta$ does not depend on $\lambda$.
Let $e_1$ denote the first coordinate unit vector in $\R^d$.

\begin{proposition}[Failure in the spiked direction]
\label{prop:counterexample}
Suppose $1\leq n<d-3$. There is a $\lambda_0(n,d)>0$ such that, for
every $0<\lambda<\lambda_0(n,d)$, there is a finite
$\eta_0(n,d,\lambda)\geq1$ for which
\begin{equation}
 e_1^\top\Delta M_n(\eta,\lambda)e_1<0,
 \qquad \eta\geq\eta_0(n,d,\lambda).
 \label{eq:negative-direction}
\end{equation}
Consequently, \eqref{eq:c2-first-condition} is false in general.
\end{proposition}

Since $Q_\eta e_1=\eta e_1$, the squared bias at $n$ minus that at $n+1$ is
$\eta^2 e_1^\top\Delta M_n e_1<0$: adding an observation increases the
squared bias in this direction. Conjecture~2 requires both
\eqref{eq:c2-first-condition} and \eqref{eq:c2-second-condition} to hold at
every positive penalty in the stated range. This violation of
\eqref{eq:c2-first-condition} alone disproves the conjecture; no conclusion
about \eqref{eq:c2-second-condition} is needed.

\subsubsection{Scalar reduction and proof of Proposition~\ref*{prop:counterexample}}

To compare the squared bias in the direction $e_1$, we separate the first
column of the design matrix from the remaining $d-1$ columns. The
contribution of those columns is described by the following scalar function.
For a standard Gaussian matrix $U_{m,p}\in\R^{m\times p}$, define
\begin{equation}
 \begin{aligned}
 f_{m,p}(\lambda)
 &=\E\tr\{U_{m,p}U_{m,p}^\top
               (U_{m,p}U_{m,p}^\top+\lambda I_m)^{-2}\},\\
 \Delta f_{n,p}(\lambda)&=f_{n,p}(\lambda)-f_{n+1,p}(\lambda).
 \end{aligned}
 \label{eq:f-definition}
\end{equation}
For $\lambda>0$, these expectations are finite even when the Gram matrix
is singular. Set $C_m(\lambda)=2m+m(m+2)/(2\lambda)$.

\begin{lemma}[Reduction to a scalar difference]
\label{lem:reduction}
For $m\geq1$, $d\geq2$, $\lambda>0$, and $\eta\geq1$,
\begin{equation}
 e_1^\top M_m(\eta,\lambda)e_1
 =\frac{1+f_{m,d-1}(\lambda)}{\eta^2}
    +r_m(\eta,\lambda),
 \qquad
 -\frac{C_m(\lambda)}{\lambda\eta^3}
 \leq r_m(\eta,\lambda)\leq0.
 \label{eq:remainder-bound}
\end{equation}
In particular, for fixed $n,d,\lambda$,
\begin{equation}
 e_1^\top\Delta M_n(\eta,\lambda)e_1
 =\frac{\Delta f_{n,d-1}(\lambda)}{\eta^2}
   +O(\eta^{-3})
 \quad\text{as }\eta\to\infty.
 \label{eq:reduction}
\end{equation}
\end{lemma}

\begin{proof}
Partition $Z_m=(z_m\ \ U_m)$, where $z_m\sim N(0,I_m)$ is independent
of the standard Gaussian $m\times(d-1)$ matrix $U_m$. Put
\[
 B_m=U_m^\top U_m+\lambda I_{d-1},\qquad
 S_m=I_m-U_mB_m^{-1}U_m^\top
     =\lambda(U_mU_m^\top+\lambda I_m)^{-1}.
\]
Then $0\preceq S_m\preceq I_m$, and the Schur complement in
\[
 W_m+\lambda Q_\eta
 =\begin{pmatrix}
 z_m^\top z_m+\lambda\eta&z_m^\top U_m\\
 U_m^\top z_m&B_m
 \end{pmatrix}
\]
is $\lambda\eta+z_m^\top S_mz_m$. The block inverse formula gives
\begin{equation}
 A_{m,\lambda}^{(\eta)}e_1
 =\frac{1}{\lambda\eta+z_m^\top S_mz_m}
   \begin{pmatrix}1\\-B_m^{-1}U_m^\top z_m\end{pmatrix}.
 \label{eq:first-column}
\end{equation}
Let $K_m=U_mB_m^{-2}U_m^\top$. Squaring the norm in
\eqref{eq:first-column} yields the exact identity
\begin{equation}
 \eta^2 e_1^\top M_m(\eta,\lambda)e_1
 =\E\biggl[
 (1+z_m^\top K_mz_m)
 \Bigl(1+\frac{z_m^\top S_mz_m}{\lambda\eta}\Bigr)^{-2}
 \biggr].
 \label{eq:exact-direction}
\end{equation}
Conditioning on $U_m$ and using a singular value decomposition gives
\[
 \E(z_m^\top K_mz_m)
 =\E\tr K_m
 =f_{m,d-1}(\lambda).
\]
Every eigenvalue of $K_m$ is bounded above by $1/(4\lambda)$, since
$s/(s+\lambda)^2\leq1/(4\lambda)$ for $s\geq0$.
Together with $0\leq1-(1+u)^{-2}\leq2u$, this proves that the remainder
in \eqref{eq:remainder-bound} is nonpositive and
\begin{align*}
 |r_m(\eta,\lambda)|
 &\leq\frac{2}{\lambda\eta^3}
  \E\biggl[\Bigl(1+\frac{\norm{z_m}^2}{4\lambda}\Bigr)
                  \norm{z_m}^2\biggr]\\
 &=\frac{1}{\lambda\eta^3}
   \Bigl\{2m+\frac{m(m+2)}{2\lambda}\Bigr\}.
\end{align*}
We used $\E\norm{z_m}^2=m$ and $\E\norm{z_m}^4=m(m+2)$.
All bounds hold without any rank condition on $U_m$.
The term $1/\eta^2$ in \eqref{eq:remainder-bound} is the same at $m=n$
and $m=n+1$, so it cancels on subtraction. This leaves
$\Delta f_{n,d-1}(\lambda)/\eta^2$ with an error of order $\eta^{-3}$
for fixed $\lambda>0$, giving \eqref{eq:reduction}.
\end{proof}

\begin{proof}[Proof of Proposition~\ref{prop:counterexample}]
For $m=n,n+1$, the assumption $n<d-3$ gives $d-1>m+1$.
Thus $V_m=U_{m,d-1}U_{m,d-1}^\top$ is invertible almost surely and
has an integrable inverse. More explicitly, a Schur complement of its
$i$th row and column gives
\[
 \{(V_m^{-1})_{ii}\}^{-1}\sim\chi^2_{d-m}.
\]
The residual projection has rank $(d-1)-(m-1)=d-m$, so the
expected value of $(V_m^{-1})_{ii}$ is $1/(d-m-2)$.
For each eigenvalue $s>0$,
$0\leq s/(s+\lambda)^2\leq s^{-1}$.
Dominated convergence therefore yields
\begin{equation}
 f_{m,d-1}(0):=\lim_{\lambda\downarrow0}f_{m,d-1}(\lambda)
 =\E\tr V_m^{-1}
 =\frac{m}{d-m-2}.
 \label{eq:zero-limit}
\end{equation}
Consequently,
\begin{equation}
 \Delta f_{n,d-1}(0)
 =\frac{n}{d-n-2}-\frac{n+1}{d-n-3}
 =-\frac{d-2}{(d-n-2)(d-n-3)}
 =:-\delta_{n,d}<0.
 \label{eq:negative-limit}
\end{equation}
By continuity from the right at zero, \eqref{eq:negative-limit} gives
$\Delta f_{n,d-1}(\lambda)<0$ for every sufficiently small positive
$\lambda$. Fix any such $\lambda$. After multiplication by $\eta^2$,
the error in \eqref{eq:reduction} is of order $\eta^{-1}$, with a constant
that depends on $\lambda$. Thus, as $\eta\to\infty$,
\[
 \eta^2e_1^\top\Delta M_n(\eta,\lambda)e_1
 \to\Delta f_{n,d-1}(\lambda)<0.
\]
Since the limit is strictly negative, \eqref{eq:negative-direction} holds
for every $\eta$ above a finite threshold $\eta_0(n,d,\lambda)$.
\end{proof}

\subsubsection{Sufficient conditions for failure of the matrix inequality}

Corollary~\ref{cor:thresholds} gives explicit sufficient bounds for these
two choices. The bound on $\lambda$
keeps the scalar difference at most $-\delta_{n,d}/2$; for that choice of
$\lambda$, the bound on $\eta$ ensures that the matrix quadratic form
is also negative.

\begin{corollary}[Explicit sufficient thresholds]
\label{cor:thresholds}
Suppose $1\leq n<d-3$ and
$0<\zeta<\min\{1,(d-n-3)/2\}$. With $\delta_{n,d}$ from
\eqref{eq:negative-limit}, define
\begin{align}
 \lambda_{\mathrm{suff}}(n,d,\zeta)
 &=
 \left[
 \frac{\delta_{n,d}\,
       \Gamma((d-n-1)/2)}
      {(n+1)^{1+\zeta}\Gamma((d-n-3)/2-\zeta)}
 \right]^{1/\zeta},
 \label{eq:lambda-suff}\\
 \eta_{\mathrm{suff}}(n,d,\lambda)
 &=\frac{2\{C_n(\lambda)+C_{n+1}(\lambda)\}}
          {\lambda\delta_{n,d}}.
 \label{eq:eta-suff}
\end{align}
If $0<\lambda\leq\lambda_{\mathrm{suff}}(n,d,\zeta)$,
$\eta\geq1$, and $\eta>\eta_{\mathrm{suff}}(n,d,\lambda)$, then
\begin{equation}
 e_1^\top\Delta M_n(\eta,\lambda)e_1
 \leq\frac{\delta_{n,d}}{2\eta^2}
       \Bigl\{\frac{\eta_{\mathrm{suff}}(n,d,\lambda)}{\eta}-1\Bigr\}
 <0.
 \label{eq:explicit-failure}
\end{equation}
\end{corollary}

\begin{proof}
For $s,\lambda>0$ and $0<\zeta<1$,
\begin{equation}
 0\leq\frac1s-\frac{s}{(s+\lambda)^2}
 \leq2^\zeta\lambda^\zeta s^{-1-\zeta}.
 \label{eq:fractional-bound}
\end{equation}
Indeed, $1-(1+u)^{-2}\leq\min\{1,2u\}\leq(2u)^\zeta$ for $u\geq0$.
Set $e_{m,p}(\lambda)=f_{m,p}(0)-f_{m,p}(\lambda)$.
Whenever the moments below exist, \eqref{eq:fractional-bound} implies
\[
 0\leq e_{m,p}(\lambda)
 \leq2^\zeta\lambda^\zeta
       \E\tr\{(U_{m,p}U_{m,p}^\top)^{-1-\zeta}\}.
\]
For a positive definite $m\times m$ matrix $V$, the power-sum
inequality for its inverse eigenvalues and convexity give
\begin{equation}
 \tr(V^{-1-\zeta})
 \leq(\tr V^{-1})^{1+\zeta}
 \leq m^\zeta\sum_{i=1}^m\{(V^{-1})_{ii}\}^{1+\zeta}.
 \label{eq:trace-bound}
\end{equation}
If $V=U_{m,p}U_{m,p}^\top$ with $p\geq m$, the same
Schur complement argument as above gives
$\{(V^{-1})_{ii}\}^{-1}\sim\chi^2_{p-m+1}$. Integrating its density,
\begin{equation}
 \E\{(V^{-1})_{ii}\}^{r}
 =2^{-r}\frac{\Gamma((p-m+1)/2-r)}{\Gamma((p-m+1)/2)},
 \qquad 0<r<(p-m+1)/2.
 \label{eq:diagonal-moment}
\end{equation}
Take $m=n+1$, $p=d-1$, and $r=1+\zeta$. The condition
$\zeta<(d-n-3)/2$ ensures that this inverse moment is finite. The separate
restriction $\zeta<1$ was used in \eqref{eq:fractional-bound}. Combining
\eqref{eq:fractional-bound}--\eqref{eq:diagonal-moment} gives
\begin{equation}
 e_{n+1,d-1}(\lambda)
 \leq\frac{(n+1)^{1+\zeta}}{2}\lambda^\zeta
      \frac{\Gamma((d-n-3)/2-\zeta)}{\Gamma((d-n-1)/2)}.
 \label{eq:e-explicit-bound}
\end{equation}
The factor $1/2$ is $2^\zeta2^{-(1+\zeta)}$.
At $\lambda=0$, the scalar difference is $-\delta_{n,d}$.
Only $e_{n+1,d-1}(\lambda)$ can move it toward zero, because
$e_{n,d-1}(\lambda)$ enters with a minus sign:
\[
 \Delta f_{n,d-1}(\lambda)
 =-\delta_{n,d}+e_{n+1,d-1}(\lambda)-e_{n,d-1}(\lambda)
 \leq-\delta_{n,d}+e_{n+1,d-1}(\lambda).
\]
For $0<\lambda\leq\lambda_{\mathrm{suff}}$, \eqref{eq:e-explicit-bound}
bounds this upward correction by $\delta_{n,d}/2$, giving
\begin{equation}
 \Delta f_{n,d-1}(\lambda)\leq-\delta_{n,d}/2
 \quad\text{for }0<\lambda\leq\lambda_{\mathrm{suff}}(n,d,\zeta).
 \label{eq:half-gap}
\end{equation}
Finally, the two remainder bounds in Lemma~\ref{lem:reduction} imply
\[
 e_1^\top\Delta M_n e_1
 \leq-\frac{\delta_{n,d}}{2\eta^2}
       +\frac{C_n(\lambda)+C_{n+1}(\lambda)}{\lambda\eta^3}.
\]
For $\eta>\eta_{\mathrm{suff}}$, the positive error bound is strictly
smaller than $\delta_{n,d}/(2\eta^2)$, so the quadratic form is strictly
negative. At equality, the upper bound in \eqref{eq:explicit-failure} is
zero and does not by itself establish strict negativity.
\end{proof}

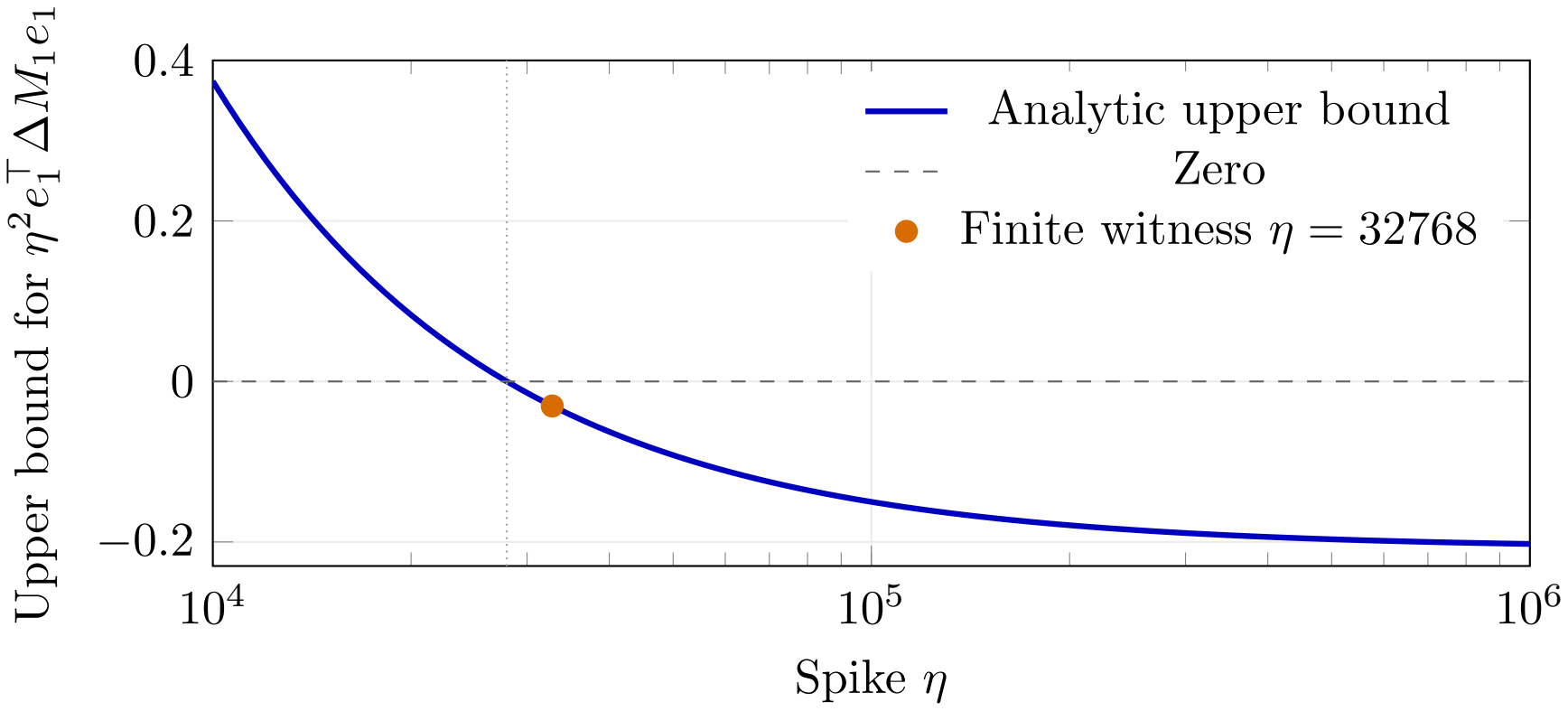
\begin{figure}[tbp]
\centering
\begin{tikzpicture}
\begin{axis}[
 width=0.68\textwidth,height=0.32\textwidth,
 xmode=log,xmin=10000,xmax=1000000,ymin=-0.23,ymax=0.4,
 xlabel={Spike $\eta$},ylabel={Upper bound for $\eta^2e_1^\top\Delta M_1e_1$},
 tick label style={font=\small},label style={font=\small},
 grid=major,grid style={gray!15},
 legend style={font=\small,draw=none,at={(0.98,0.98)},anchor=north east},
]
\addplot[blue!75!black,very thick,domain=10000:1000000,samples=100]
 {5/24*(139776/(5*x)-1)};
\addlegendentry{Analytic upper bound}
\addplot[black!60,dashed,domain=10000:1000000] {0};
\addlegendentry{Zero}
\addplot[gray!70,densely dotted,forget plot] coordinates {(27955.2,-0.23) (27955.2,0.4)};
\addplot[orange!85!black,only marks,mark=*,mark size=2.2pt]
 coordinates {(32768,-0.030598958333333333)};
\addlegendentry{Finite witness $\eta=32768$}
\end{axis}
\end{tikzpicture}
\caption{\textbf{An upper bound certifying failure of \eqref{eq:c2-first-condition}.}
For $n=1$, $d=7$, $\lambda=1/32$, and $\zeta=1/2$,
the curve is the upper bound on $\eta^2e_1^\top\Delta M_1 e_1$ derived
in the proof of \eqref{eq:explicit-failure}, not an estimate of that quantity.
To the right of the vertical line at $\eta=139776/5$, the bound is
negative, so \eqref{eq:c2-first-condition} fails. The marked point at
$\eta=32768$ gives \eqref{eq:c2-rational-certificate} after division
by $\eta^2$.}
\label{fig:conjecture2-certificate}
\end{figure}

\paragraph{A counterexample in seven dimensions.}
Take
\begin{equation}
 n=1,\qquad d=7,\qquad
 \lambda=\frac1{32},\qquad \eta=32768,\qquad
 Q_\eta=\operatorname{diag}(32768,1,1,1,1,1,1).
 \label{eq:c2-finite-example}
\end{equation}
Choose $\zeta=1/2$. Then $\delta_{1,7}=5/12$,
$\lambda_{\mathrm{suff}}=25\pi/2048>1/32$, and
$\eta_{\mathrm{suff}}=139776/5<32768$.
The first strict inequality follows already from $\pi>3$.
The certificate \eqref{eq:explicit-failure} therefore gives the exact bound
\begin{equation}
 e_1^\top\{M_1(\eta,\lambda)-M_2(\eta,\lambda)\}e_1
 \leq-\frac{47}{3\cdot2^{39}}<0.
 \label{eq:c2-rational-certificate}
\end{equation}
Thus, at the fixed penalty $\lambda=1/32$, the squared prediction bias for
the whitened signal $e_1$ increases from one observation to two.
Figure~\ref{fig:conjecture2-certificate} shows how the bound certifying this
increase varies with $\eta$.

\begin{remark}[Scope of the counterexample]
Conjecture~2 requires \eqref{eq:c2-first-condition} at every positive
penalty. Conjecture~1 instead compares risks minimized separately at each
sample size. In the example above, $\lambda=1/32$ is not optimal even at
one observation.

Take the whitened signal $\theta=e_1$. For $m=1$ and $p=6$, the Gram
matrix in \eqref{eq:f-definition} is the scalar
$s=\sum_{j=1}^6 Z_j^2\sim\chi^2_6$, where the $Z_j$ are independent
standard normal variables. Thus
$\E s^{-1}=1/4$ and $\E s^{-2}=1/8$. Using
$s^{-1}-s/(s+\lambda)^2\leq2\lambda s^{-2}$ gives
$f_{1,6}(1/32)\geq31/128$. Lemma~\ref{lem:reduction} therefore bounds
the actual squared bias below by
\[
 e_1^\top Q_\eta M_1Q_\eta e_1
 =\eta^2e_1^\top M_1e_1
 \geq1+\frac{31}{128}-\frac{25}{512}
 =\frac{611}{512}>1.
\]
The zero estimator has excess prediction risk $1$, whereas at
$\lambda=1/32$ the squared bias alone is at least $611/512$. Since the
variance is nonnegative, $R_1^\star\leq R_1(\infty)=1<R_1(1/32)$.
The bias increase at this penalty therefore does not establish
$R_2^\star>R_1^\star$.
\end{remark}
\section[Proofs and details for Section 3]{Proofs and details for Section~\ref{sec:ordinary-ridge}}
\label{app:section3}
\label{app:certificate}

In this appendix, we prove the results of Section~\ref{sec:ordinary-ridge}
for ordinary ridge regression. We work with a fixed positive definite penalty
matrix $G$ and optimize its scalar multiplier at each sample size. Taking
$G=I_d$ gives ordinary ridge; allowing general $G$ also gives the result
for fixed penalty matrices in Section~\ref{sec:generalized-ridge}.
Sections~\ref{subapp:gaussian-risk-bounds}--\ref{subapp:oracle-tail-proofs}
identify the limiting optimal penalty and the decrease in oracle risk from
one additional observation (Theorem~\ref{thm:ordinary-tail}).
Section~\ref{subapp:certificate} gives an explicit sample size beyond which
each additional observation strictly lowers the oracle risk
(Theorem~\ref{thm:ordinary-certificate}). Section~\ref{app:dimension-uniform}
shows when the same multiple of the dimension suffices for every model in a
family (Corollary~\ref{cor:ordinary-dimension-uniform}).

\subsection{Quadratic approximation to the prediction risk}
\label{subapp:gaussian-risk-bounds}

We first approximate the risk by a quadratic in the scalar penalty
$\lambda$. On each fixed bounded interval, the approximation error is
uniformly $O(n^{-3})$, smaller than the order $n^{-2}$ decrease we seek
to establish. For a nonzero signal, Section~\ref{subapp:oracle-localization}
shows that one such interval contains every optimal penalty for all sufficiently large $n$.
Introduce the whitened penalty matrix and signal
\[
 Q=\Sigma^{-1/2}G\Sigma^{-1/2},
 \qquad
 \theta=\Sigma^{1/2}\beta,
 \qquad
 q_G=\norm{Q}_{\op}.
\]
For the bias and variance calculations write
\begin{equation}
 A_G:=\beta^\top G\Sigma^{-1}G\beta,
 \qquad
 B_G:=\tr(\Sigma^{-1}G).
 \label{eq:geometry-summaries}
\end{equation}
Thus $A_G=\norm{Q\theta}^2$ and $B_G=\tr(Q)$.
Let $Z=X\Sigma^{-1/2}$, so that $W=Z^\top Z$ has the Wishart
distribution $W_d(n,I_d)$. For $n>d+5$, the two moments we need are
$\E(W^{-2})=c_n I_d$ and $\E\tr(W^{-3})=\mu_n$, where
\begin{equation}
 \begin{aligned}
 c_n&=\frac{n-1}{(n-d)(n-d-1)(n-d-3)},\\
 \mu_n&=
 \frac{d(n-1)(n+d-1)}
 {(n-d-5)(n-d-3)(n-d-1)(n-d)(n-d+1)}.
 \end{aligned}
 \label{eq:wishart-coefficients}
\end{equation}
For $n>d+5$, approximate the risk by the quadratic
\begin{equation}
 m_n(\lambda)
 =\frac{\sigma^2d}{n-d-1}
  +c_n(A_G\lambda^2-2\sigma^2B_G\lambda).
 \label{eq:quadratic-proxy}
\end{equation}

The constant term is the exact least squares risk. The quadratic term
approximates the squared bias, and the negative linear term represents the
reduction in variance. The third inverse moment $\mu_n$ controls the error
in both approximations. To see how these terms arise, write the exact risk
decomposition \eqref{eq:ridge-risk-decomposition} in the whitened coordinates:
\begin{align}
 R_n(\lambda;G)
 ={}&\lambda^2\E\norm{(W+\lambda Q)^{-1}Q\theta}^2
 \notag\\
 &+\sigma^2\E\tr\{(W+\lambda Q)^{-1}
 W(W+\lambda Q)^{-1}\}.
 \label{eq:whitened-risk}
\end{align}

The compactified risk path is continuous for $n>d+5$, so its
minimum is attained before any localization argument is used.
Indeed, with $C=Q^{-1/2}WQ^{-1/2}$,
\[
 \lambda(W+\lambda Q)^{-1}Q
 =Q^{-1/2}\lambda(C+\lambda I)^{-1}Q^{1/2}.
\]
Its operator norm is at most
$\{\norm Q_{\op}\norm{Q^{-1}}_{\op}\}^{1/2}$, uniformly over the
whole path. The conditional variance trace is at most $\tr(W^{-1})$,
as follows from the spectral representation below. These integrable
bounds justify dominated convergence at both endpoints, including
$R_n(\infty;G)=\norm\theta^2$.

We derive the third inverse moment first because its calculation also gives
the second. The third moment requires $n>d+5$; the calculation of the
second moment requires only $n>d+3$.

\subsubsection{Inverse moments of a Wishart matrix}
\label{app:inverse-wishart}

For the calculations below, write $P=W^{-1}$, $p_k=\tr(P^k)$,
and $\gamma=(n-d-1)/2$.

\begin{lemma}[Third inverse trace moment]
\label{lem:third-moment}
If $W\sim W_d(n,I_d)$ with $n>d+5$, then
\[
 \E\tr(W^{-3})
 =
 \frac{d(n-1)(n+d-1)}
 {(n-d-5)(n-d-3)(n-d-1)(n-d)(n-d+1)}
 =\mu_n.
\]
\end{lemma}

\begin{proof}
The Wishart density on the cone of symmetric positive definite matrices is
proportional to
\[
 (\det W)^\gamma\exp\{-\tr(W)/2\}.
\]
For a smooth scalar function $F$, define the derivative in symmetric
coordinates by
\[
 \partial^s_{ij}
 =\frac{1+\delta_{ij}}2\frac{\partial}{\partial w_{ij}},
 \qquad i\leq j,
\]
and extend it symmetrically to all $i,j$. For $F$ compactly supported in the cone, integration by parts gives the following form of the Wishart identity of \citet{haff1979identity}:
\begin{equation}
 \E[\partial^s_{ij}F(W)]
 =\E\!\Bigl[
  \bigl\{\frac12\delta_{ij}-\gamma P_{ij}\bigr\}F(W)
 \Bigr].
 \label{eq:wishart-stein}
\end{equation}
To apply the identity to inverse powers, write $W=Z^\top Z$, where $Z$ is an $n\times d$ matrix with independent standard Gaussian entries. Then $1/P_{ii}$ is the squared norm of the residual from projecting column $i$ of $Z$ onto the span of its other columns, by the Schur complement formula. Conditional on those columns, the residual has $n-d+1$ independent standard Gaussian coordinates in their orthogonal complement. Thus $1/P_{ii}\sim\chi^2_{n-d+1}$, and $\E P_{ii}^k<\infty$ when $n-d+1>2k$. Since $(\tr P)^k\le d^{k-1}\sum_i P_{ii}^k$, this gives $\E(\tr P)^k<\infty$ for $k=3$ when $n>d+5$, and for $k=2$ when $n>d+3$.

For a polynomial of degree at most $k-1$ in the entries of $P$, replace $P$ in the test function by $P_\epsilon=(W+\epsilon I)^{-1}$, $\epsilon>0$. The regularized test function is bounded at the boundary of the cone, where the density vanishes, and the exponential tail removes the boundary term at infinity. We may therefore integrate by parts before sending $\epsilon\downarrow0$. Since $\norm{P_\epsilon}_{\op}\le\tr P$ and differentiating $P_\epsilon$ introduces one additional inverse factor, the integrands on both sides are bounded by a constant times $1+(\tr P)^k$, uniformly in $\epsilon$. Dominated convergence now gives the identity for the inverse polynomials used below.
Matrix differentiation gives
\begin{equation}
 \partial^s_{ij}P_{kl}
 =-\frac12(P_{ki}P_{jl}+P_{kj}P_{il}).
 \label{eq:wishart-derivative}
\end{equation}

We spell out the contractions because they determine every denominator in the
final moment formula.  Summing \eqref{eq:wishart-stein} with $F=1$ over the
diagonal coordinates gives $\E p_1=d/(2\gamma)$.  For degree two,
\eqref{eq:wishart-derivative} gives
\[
 \sum_{i,j}\partial^s_{ij}P_{ji}
 =-\frac12(p_2+p_1^2),
 \qquad
 \sum_i\partial^s_{ii}p_1=-p_2.
\]
Substitution into \eqref{eq:wishart-stein}, first with
$F_{ij}=P_{ji}$ and then with $F=p_1$ on the diagonal, yields
\[
 \E p_1=\frac{d}{2\gamma},
\]
\[
 (2\gamma-1)\E p_2-\E p_1^2=\E p_1,
 \qquad
 \gamma\E p_1^2-\E p_2=\frac d2\E p_1.
\]
Thus
\[
 \E p_2
 =\frac{d(2\gamma+d)}
 {4\gamma(\gamma-1)(2\gamma+1)}
\]
and
\[
 \E p_1^2
 =\frac{d\{d(2\gamma-1)+2\}}
 {4\gamma(\gamma-1)(2\gamma+1)}.
\]

For degree three, the three needed derivative contractions are
\[
\begin{aligned}
 \sum_{i,j}\partial^s_{ij}(P^2)_{ji}
   &=-p_3-p_1p_2,\\
 \sum_{i,j}\partial^s_{ij}(p_1P_{ji})
   &=-p_3-\tfrac12p_1p_2-\tfrac12p_1^3,\\
 \sum_i\partial^s_{ii}(p_1^2)
   &=-2p_1p_2.
\end{aligned}
\]
These identities follow by applying the product rule once and then
\eqref{eq:wishart-derivative}.  Use them in
\eqref{eq:wishart-stein} with
\[
 F_{ij}=(P^2)_{ji},
 \qquad
 F_{ij}=p_1P_{ji},
 \qquad
 F=p_1^2.
\]
If
\[
 x=\E p_3,\qquad y=\E(p_1p_2),\qquad z=\E p_1^3,
\]
the resulting system is
\[
 \begin{aligned}
  (\gamma-1)x-y&=\tfrac12\E p_2,\\
  (\gamma-\tfrac12)y-x-\tfrac12z&=\tfrac12\E p_1^2,\\
  \gamma z-2y&=\tfrac d2\E p_1^2.
 \end{aligned}
\]
Solving gives
\[
 \E p_3
 =\frac{d(2\gamma+d)(\gamma+d)}
 {8\gamma(\gamma-1)(\gamma-2)(\gamma+1)(2\gamma+1)}.
\]
Substitution of $2\gamma=n-d-1$ proves the claim.
\end{proof}

\begin{lemma}[Second inverse moment]
\label{lem:second-inverse-moment}
If $W\sim W_d(n,I_d)$ with $n>d+3$, then
\[
 \E(W^{-2})=c_nI_d.
\]
\end{lemma}

\begin{proof}
Orthogonal invariance implies $\E(W^{-2})=\alpha I_d$ for a scalar
$\alpha$. The calculation of the second moments above uses only constant
and linear test functions in $P$. The argument with $k=2$ therefore
applies for $n>d+3$, without a third inverse moment.
Taking traces and substituting $\gamma=(n-d-1)/2$ in the formula for
$\E p_2$ gives $\alpha=d^{-1}\E p_2=c_n$.
\end{proof}

\subsubsection{Risk bounds and a uniform expansion}

\begin{proposition}[Upper and lower bounds on the risk]
\label{prop:risk-sandwich}
Fix a model satisfying Assumption~\ref{ass:regression-model} with $x_i\sim N(0,\Sigma)$.
Let $G\succ0$ be a fixed deterministic penalty matrix.
For every $n>d+5$ and $\lambda\geq0$,
\begin{equation}
 m_n(\lambda)-2q_GA_G\lambda^3\mu_n
 \leq R_n(\lambda;G)
 \leq m_n(\lambda)
 +(3\sigma^2q_G^2\lambda^2+2q_GA_G\lambda^3)\mu_n.
 \label{eq:risk-sandwich}
\end{equation}
\end{proposition}

The bounds in \eqref{eq:risk-sandwich} hold for every $\lambda\geq0$,
but the factors multiplying $\mu_n$ grow with $\lambda$. On any fixed
interval $[0,L]$, these factors are bounded independently of $n$, and
the approximation error is uniformly $O(n^{-3})$.

\begin{lemma}[Uniform risk expansion on bounded penalty intervals]
\label{lem:compact-risk-expansion}
Under the model and penalty assumptions of Proposition~\ref{prop:risk-sandwich},
for every fixed $0\leq L<\infty$,
\begin{equation}
 \sup_{0\leq\lambda\leq L}\biggl|
 R_n(\lambda;G)
 -\frac{\sigma^2d}{n}
 -\frac{\sigma^2d(d+1)-2\sigma^2B_G\lambda
             +A_G\lambda^2}{n^2}
 \biggr|=O(n^{-3}).
 \label{eq:compact-risk-expansion}
\end{equation}
\end{lemma}

\begin{proof}[Proof of Proposition~\ref{prop:risk-sandwich}]
Put
\[
 A_\lambda=(W+\lambda Q)^{-1},
 \qquad P=W^{-1},
 \qquad v=Q\theta.
\]
The resolvent identity and $W+\lambda Q\succeq W$ imply
\[
 \norm{A_\lambda^2-P^2}_{\op}
 \leq2\lambda q_G\norm{P}_{\op}^3.
\]
Since $A_G=\norm v^2$, Lemma~\ref{lem:second-inverse-moment} gives
$\E\norm{Pv}^2=c_nA_G$. To bound the error from replacing $A_\lambda$
by $P$, use $\norm{P}_{\op}^3\leq\tr(P^3)$ and
Lemma~\ref{lem:third-moment}. This gives
\begin{equation}
 \bigl|
 \lambda^2\E\norm{A_\lambda v}^2-c_nA_G\lambda^2
 \bigr|
 \leq2q_GA_G\lambda^3\mu_n.
 \label{eq:bias-enclosure}
\end{equation}

For the variance term, diagonalize
\[
 Q^{-1/2}WQ^{-1/2}
 =U\operatorname{diag}(x_1,\ldots,x_d)U^\top
\]
and set $\omega_i=(U^\top Q^{-1}U)_{ii}>0$.  Conditional on $W$, the
variance trace in \eqref{eq:whitened-risk} is
\[
 V_W(\lambda)
 =\sum_{i=1}^d\omega_i\frac{x_i}{(x_i+\lambda)^2}.
\]
The scalar inequality
\begin{equation}
 0\leq
 \frac{x}{(x+\lambda)^2}-\frac1x+\frac{2\lambda}{x^2}
 \leq\frac{3\lambda^2}{x^3},
 \qquad x>0,\ \lambda\geq0,
 \label{eq:scalar-variance-enclosure}
\end{equation}
shows that the variance lies above its linear approximation. Its remainder
therefore contributes only to the upper bound in \eqref{eq:risk-sandwich}.
The three weighted inverse powers in
\eqref{eq:scalar-variance-enclosure} are
\[
 \tr(P),\qquad
 \tr(PQP),\qquad
 \tr(PQPQP),
\]
respectively.  Schatten H\"older's inequality gives
\[
 \tr(PQPQP)
 \leq\norm{PQPQP}_1
 \leq\norm P_3^3\norm Q_{\op}^2
 =q_G^2\tr(P^3).
\]
Finally,
\[
 \E\tr(P)=\frac d{n-d-1},
 \qquad
 \E\tr(PQP)=c_nB_G,
\]
by orthogonal invariance and the second inverse moment of $W$, while
Lemma~\ref{lem:third-moment} controls the remainder.  Combining these facts
with \eqref{eq:bias-enclosure} proves
\eqref{eq:risk-sandwich}.
\end{proof}

\begin{proof}[Proof of Lemma~\ref{lem:compact-risk-expansion}]
The exact coefficients in \eqref{eq:wishart-coefficients} satisfy
\[
 c_n=n^{-2}+O(n^{-3}),
 \qquad
 \mu_n=dn^{-3}+O(n^{-4}),
\]
and
\[
 \frac{\sigma^2d}{n-d-1}
 =\frac{\sigma^2d}{n}
  +\frac{\sigma^2d(d+1)}{n^2}
  +O(n^{-3}).
\]
On a fixed interval, both remainders in
\eqref{eq:risk-sandwich} are $O(\mu_n)=O(n^{-3})$, uniformly in
$\lambda$.  Substitution into \eqref{eq:quadratic-proxy} gives the claimed
expansion.
\end{proof}

The expansion allows the penalty to vary with $n$, provided it stays in a
fixed bounded interval. To apply it at an oracle penalty, we must show that
one such interval contains every minimizer for all sufficiently large $n$.
Section~\ref{subapp:oracle-localization} proves this.

\subsection{Localization of the oracle penalty}
\label{subapp:oracle-localization}

Suppose now that $\beta\ne0$, so $A_G>0$.
We first compare ridge with least squares to rule out large penalties. We
then compare the remaining penalties with
$\lambda_\infty^\star=\sigma^2B_G/A_G$, the minimizer of the quadratic
approximation $m_n$ in \eqref{eq:quadratic-proxy}. Together, these
comparisons show that every oracle penalty lies in
$[0,2\lambda_\infty^\star]$ for all sufficiently large $n$.

Let
\[
 s_n=(\sqrt n+\sqrt d)^2+1,
 \qquad
 \kappa_n=s_n/n,
\]
and define the localization function
\begin{equation}
 H_n(\lambda)
 =\frac{A_G\lambda^2}{(s_n+q_G\lambda)^2}
  -2\sigma^2B_Gc_n\lambda.
 \label{eq:localization-function}
\end{equation}
Whenever $H_n$ has two positive roots, let $\ell_n$ denote the smaller
one.  To measure separation from the limiting optimizer, set
\begin{align}
 E_G&=3\sigma^2q_G^2(\lambda_\infty^\star)^2
       +2q_GA_G(\lambda_\infty^\star)^3,
 \notag\\
 \Psi_n(\lambda)
 &=A_G(\lambda-\lambda_\infty^\star)^2
   -\frac{\mu_n}{c_n}\{2q_GA_G\lambda^3+E_G\}.
 \label{eq:certificate-separation}
\end{align}

\begin{lemma}[Eventual compact localization]
\label{lem:eventual-localization}
Suppose the model and penalty assumptions of Proposition~\ref{prop:risk-sandwich}
hold and $\beta\ne0$.
For all sufficiently large $n$, every minimizer of $R_n(\lambda;G)$ over
$\lambda\in[0,\infty]$ lies in $[0,2\lambda_\infty^\star]$.
\end{lemma}

\begin{proof}

For the standard Gaussian matrix $Z$, $\E\norm Z_{\op}\le\sqrt n+\sqrt d$ \citep[Theorem~7.3.1]{vershynin2018high}. The map $Z\mapsto\norm Z_{\op}$ is $1$-Lipschitz in the Frobenius norm, so the Gaussian Poincar\'e inequality gives $\operatorname{Var}(\norm Z_{\op})\le1$ \citep[Theorem~3.20]{boucheron2013concentration}. Adding this variance bound to the squared bound on the mean yields
\begin{equation}
 \E\norm W_{\op}
 =\E\norm Z_{\op}^2
 \leq(\sqrt n+\sqrt d)^2+1=s_n.
 \label{eq:expected-wishart-norm}
\end{equation}
For every realization of $W$,
\[
 \norm{(W+\lambda Q)^{-1}Q\theta}
 \geq\frac{\sqrt{A_G}}{\norm W_{\op}+\lambda q_G}.
\]
Because $t\mapsto(t+\lambda q_G)^{-2}$ is convex, Jensen's inequality and
\eqref{eq:expected-wishart-norm} imply
\begin{equation}
 \lambda^2\E\norm{(W+\lambda Q)^{-1}Q\theta}^2
 \geq\frac{A_G\lambda^2}{(s_n+q_G\lambda)^2}.
 \label{eq:global-bias-lower-bound}
\end{equation}

Dropping the quadratic remainder from
\eqref{eq:scalar-variance-enclosure} gives
\[
 0\leq V_W(0)-V_W(\lambda)
 \leq2\lambda\tr(PQP).
\]
Consequently,
\begin{equation}
 R_n(\lambda;G)-R_n(0;G)
 \geq H_n(\lambda),
 \label{eq:risk-localization-lower-bound}
\end{equation}
where $H_n$ is defined in \eqref{eq:localization-function}.

At $\lambda=n/q_G$, the lower bound on squared bias in
\eqref{eq:global-bias-lower-bound} tends to $A_G/(4q_G^2)>0$, whereas
the upper bound on the variance saved tends to zero. Thus $H_n(n/q_G)>0$
for all sufficiently large $n$. For $\lambda\geq n/q_G$, the same bias
bound is increasing in $\lambda$ and already exceeds the entire least
squares risk, which tends to zero.
The infinite penalty is excluded as well: the zero fit has risk $R_n(\infty;G)=\norm\theta^2\ge A_G/q_G^2>0$, since $A_G=\norm{Q\theta}^2$ and $q_G=\norm Q_{\op}$. The bound $A_G/q_G^2$ exceeds the least squares risk $R_n(0;G)$ for all sufficiently large $n$, because that risk tends to zero.
Since $H_n$ is negative just to the
right of zero and for large $\lambda$, its two positive roots lie on
opposite sides of $n/q_G$. Below the cutoff,
\eqref{eq:risk-localization-lower-bound} rules out
$\ell_n<\lambda\leq n/q_G$, since $H_n$ is positive between its roots.

It remains to locate $\ell_n$.  For
\[
 h_n=2\sigma^2B_Gc_ns_n^2,
 \qquad u_n=q_G/s_n,
\]
the equation for a positive root is
\[
 A_G\ell_n=h_n(1+u_n\ell_n)^2.
\]
Here $h_n\to2\sigma^2B_G$ and $u_n\to0$. The limiting equation has
the simple root $2\lambda_\infty^\star$, so continuity of this root gives
$\ell_n\to2\lambda_\infty^\star$; the other root diverges. Moreover,
$c_ns_n^2>c_nn^2>1$, and hence
\[
 H_n(2\lambda_\infty^\star)
 =4A_G(\lambda_\infty^\star)^2
 \{(s_n+2q_G\lambda_\infty^\star)^{-2}-c_n\}<0.
\]
Since $H_n(n/q_G)>0$, this proves
$2\lambda_\infty^\star<\ell_n<n/q_G$ for all sufficiently large $n$.

The quadratic approximation has the same value at $2\lambda_\infty^\star$
as at zero. To rule out the remaining interval
$[2\lambda_\infty^\star,\ell_n]$, we therefore compare with
$\lambda_\infty^\star$ instead of least squares. Applying the lower
bound in \eqref{eq:risk-sandwich} at $\lambda$ and the upper bound at
$\lambda_\infty^\star$ gives
\begin{equation}
 R_n(\lambda;G)-R_n(\lambda_\infty^\star;G)
 \geq c_n\Psi_n(\lambda).
 \label{eq:tight-localization-bound}
\end{equation}
On this shrinking interval,
$(\lambda-\lambda_\infty^\star)^2\geq(\lambda_\infty^\star)^2$, while
$\mu_n/c_n=O(n^{-1})$ and $\lambda$ remains bounded.  Thus the minimum
of $\Psi_n$ over the interval is positive for all sufficiently large $n$.
Equation \eqref{eq:tight-localization-bound} excludes this entire interval,
including $\ell_n$. Together with the preceding exclusions, this
places every global minimizer in $[0,2\lambda_\infty^\star]$.
\end{proof}

\subsection{Oracle tuning and eventual monotonicity}
\label{subapp:oracle-tail-proofs}

We first prove Theorem~\ref{thm:deterministic-tail} for a fixed positive
definite penalty matrix $G$. Taking $G=I_d$ then gives
Theorem~\ref{thm:ordinary-tail} for ordinary ridge.

\begin{proof}[Proof of Theorem~\ref{thm:deterministic-tail}]
Consider the terms involving $\lambda$ in the coefficient of $n^{-2}$
in \eqref{eq:compact-risk-expansion}. Completing the square gives
\[
 A_G(\lambda-\lambda_\infty^\star)^2
 -\frac{\sigma^4B_G^2}{A_G}.
\]
By Lemma~\ref{lem:eventual-localization}, both $\lambda_n^\star$ and
$\lambda_\infty^\star$ lie in $[0,2\lambda_\infty^\star]$ for all
sufficiently large $n$. Since
$R_n(\lambda_n^\star;G)\leq R_n(\lambda_\infty^\star;G)$, applying
\eqref{eq:compact-risk-expansion} at the two penalties gives
\[
 \frac{A_G}{n^2}
 (\lambda_n^\star-\lambda_\infty^\star)^2=O(n^{-3}),
\]
uniformly over the choice of minimizer. Since $A_G>0$, this bound implies
\eqref{eq:oracle-penalty-limit} for every choice of oracle penalties. It
also shows that evaluating the quadratic at $\lambda_n^\star$ rather than
at $\lambda_\infty^\star$ changes its contribution to the risk by only
$O(n^{-3})$. Substituting its minimum value in
\eqref{eq:compact-risk-expansion} therefore gives \eqref{eq:oracle-risk-expansion}.

To compare the optimized risks at consecutive sample sizes, note that
\[
 \frac1n-\frac1{n+1}=\frac1{n^2}+O(n^{-3}),
 \qquad
 \frac1{n^2}-\frac1{(n+1)^2}=O(n^{-3}).
\]
Although the oracle penalties can differ at $n$ and $n+1$, the
coefficient of the second-order term in \eqref{eq:oracle-risk-expansion} is
the same. That term therefore contributes only $O(n^{-3})$ to the risk
difference, while the leading term contributes $\sigma^2d/[n(n+1)]$.
The difference of the remainders is $o(n^{-2})$, which gives
\eqref{eq:oracle-adjacent-gap}. Since $\sigma^2d>0$, the oracle risk
strictly decreases for all sufficiently large $n$.
\end{proof}

\begin{proof}[Proof of Theorem~\ref{thm:ordinary-tail}]
Take $G=I_d$ in the preceding argument. Then
$A_G=\beta^\top\Sigma^{-1}\beta$ and $B_G=\tr(\Sigma^{-1})$.
Substituting these values gives \eqref{eq:ordinary-penalty-limit}--\eqref{eq:ordinary-adjacent-gap},
since $\sigma^4B_G^2/A_G=\sigma^2\lambda_\infty^\star\tr(\Sigma^{-1})$.
The same specialization of the compact expansion gives
\eqref{eq:ordinary-compact-expansion}.
\end{proof}

\subsection{A sufficient sample size for strict decrease}
\label{subapp:certificate}

The preceding argument proves strict decrease for all sufficiently large $n$
but does not specify how large $n$ must be. We now give conditions at a
single sample size $m$ that guarantee at least one quarter of the least
squares risk decrease at every $n\geq m$. We call these conditions a
\emph{certificate} for the fixed penalty matrix $G\succ0$. For ordinary
ridge, $N_{\rm cert}$ is the smallest integer $m>d+5$ that passes the
checks with $G=I_d$. We show below that $N$ from
Theorem~\ref{thm:ordinary-certificate} always passes.

Write $\Delta_n^{\mathrm{OLS}}$ for the decrease in risk from $n$ to
$n+1$ observations for ordinary least squares (OLS). The checks compare
this decrease with the change in the quadratic correction, $K_GD_n$,
and a bound on the remainder, $C_G\mu_n$, where
\begin{align}
 \Delta_n^{\mathrm{OLS}}
 &=\frac{\sigma^2d}{(n-d-1)(n-d)},
 &D_n&=c_n-c_{n+1},
 \notag\\
 K_G&=\frac{\sigma^4B_G^2}{A_G},
 &C_G&=18q_GA_G(\lambda_\infty^\star)^3
       +3\sigma^2q_G^2(\lambda_\infty^\star)^2.
 \label{eq:certificate-gap-quantities}
\end{align}
\begin{theorem}[A sufficient condition checked at one sample size]
\label{thm:one-shot}
Suppose the model and penalty assumptions of Proposition~\ref{prop:risk-sandwich}
hold and $\beta\ne0$. Let $m>d+5$ be an integer for which $H_m$ has
two positive roots, and let $\ell_m$ be the smaller root.
Suppose the following three groups of conditions hold.
\smallskip
\noindent\textit{Localization:}
\begin{equation}
 2\lambda_\infty^\star<\ell_m<\frac{m}{q_G},
 \qquad
 \frac{A_G}{q_G^2(\kappa_m+1)^2}>
       2\sigma^2\frac{B_G}{q_G}mc_m,
 \qquad
 \frac{A_G}{q_G^2(\kappa_m+1)^2}>
       \frac{\sigma^2d}{m-d-1}.
 \label{eq:certificate-localization}
\end{equation}

\noindent\textit{Accuracy of the quadratic approximation:}
\begin{equation}
 \min_{2\lambda_\infty^\star\leq\lambda\leq\ell_m}
 \Psi_m(\lambda)>0.
 \label{eq:certificate-tight-localization}
\end{equation}

\noindent\textit{Bounds relative to the least squares gain:}
\begin{equation}
 K_GD_m\leq\frac12\Delta_m^{\mathrm{OLS}},
 \qquad
 C_G\mu_m\leq\frac14\Delta_m^{\mathrm{OLS}}.
 \label{eq:certificate-gap-dominance}
\end{equation}
Then, for every integer $n\geq m$,
\begin{equation}
 R_n^\star(G)-R_{n+1}^\star(G)
 \geq\frac{\sigma^2d}{4(n-d-1)(n-d)}>0.
 \label{eq:certified-adjacent-gap}
\end{equation}
\end{theorem}

Conditions \eqref{eq:certificate-localization} and
\eqref{eq:certificate-tight-localization} together confine every oracle
penalty to $[0,2\lambda_\infty^\star]$. Lemma~\ref{lem:localization-persists}
shows that once these conditions hold at $m$, they hold at every larger
sample size: in \eqref{eq:certificate-tight-localization}, the interval to
be checked shrinks, while $\Psi_n$ does not decrease on that interval.
On the resulting penalty range, the oracle risk decrease is at least the
least squares decrease minus two terms: the change in the quadratic
correction and a bound on the remainder. By Lemma~\ref{lem:gap-persists},
both terms decrease \emph{relative to the least squares decrease}. Thus
the bounds of one half and one quarter in \eqref{eq:certificate-gap-dominance},
checked at $m$, leave at least one quarter of the least squares decrease
at every $n\geq m$.

\paragraph{Computing the smallest certified sample size.}
Only five inputs are required:
$d,\sigma^2,A_G,B_G$, and $q_G$.  At a candidate $m$, solving $H_m(\lambda)=0$ for a nonzero root amounts to solving the scalar quadratic
\[
 2\sigma^2B_Gc_m(s_m+q_G\lambda)^2-A_G\lambda=0.
\]
Its smaller positive root gives $\ell_m$. The minimum of $\Psi_m$ need only be evaluated at
the two interval endpoints and at any roots in the interval of
\[
 3q_G\frac{\mu_m}{c_m}\lambda^2-\lambda+\lambda_\infty^\star=0,
\]
because these are precisely its interior stationary points.  The remaining
checks are direct scalar inequalities.  Persistence permits a doubling
search followed by binary search for the smallest certified integer.
The cutoff $m/q_G$ in the localization condition is essential: together
with the transformations
$(A_G,B_G,q_G,\lambda_\infty^\star)\mapsto
(t^2A_G,tB_G,tq_G,\lambda_\infty^\star/t)$, it makes the entire certificate
invariant to rescaling $G$.

These checks use population parameters. Substituting estimates does not by
itself preserve the guarantee.

\subsubsection{An example with two penalty matrices}
\label{ex:worked-certificate}
Consider the three-dimensional model
\[
 \Sigma=
 \begin{pmatrix}
  2&0.3&0.2\\
  0.3&1&0.1\\
  0.2&0.1&0.5
 \end{pmatrix},
 \qquad
 \beta=(1,-0.5,0.8)^\top,
 \qquad
 \sigma^2=1.2.
\]
Holding the model fixed, we compare the smallest sample size certified by
Theorem~\ref{thm:one-shot} for ordinary ridge, $G=I_3$, and for the
fixed diagonal penalty $G=\operatorname{diag}(\Sigma)$.
\begin{center}
\small
\begin{tabular}{lrrrrr}
\toprule
$G$ & $A_G$ & $B_G$ & $q_G$ & $\lambda_\infty^\star$ & $m$ \\
\midrule
$I_3$ & 2.1195 & 3.7045 & 2.1454 & 2.0974 & 2778 \\
$\operatorname{diag}(\Sigma)$
  & 2.8110 & 3.1918 & 1.2982 & 1.3626 & 609 \\
\bottomrule
\end{tabular}
\end{center}

For ordinary ridge at $m=2778$, the calculation gives
$\ell_m=4.8315$, $\min\Psi_m=8.4256$,
$K_GD_m/\Delta_m^{\mathrm{OLS}}=0.0019$, and
$C_G\mu_m/\Delta_m^{\mathrm{OLS}}=0.2499$.  For the diagonal penalty matrix at
$m=609$, the corresponding values are $3.7070$, $4.3274$, $0.0048$,
and $0.2497$.  Thus the bound on the remainder is the active
constraint in both calculations. The same model is revisited in
Section~\ref{sec:numerics}.

We report rounded values above but verify both thresholds using exact
arithmetic. Treat the entries of
$\Sigma,\beta$, and $\sigma^2$ above as rational numbers and enclose
the largest generalized eigenvalue for each penalty matrix by
\[
 \begin{aligned}
  2.1453616990&<q_{I_3}<2.1453616992,\\
  1.2981653902&<q_{\operatorname{diag}(\Sigma)}<1.2981653904.
 \end{aligned}
\]
For each upper endpoint $q_+$, the leading principal minors of
$q_+\Sigma-G$ are positive; at the lower endpoint $q_-$, its
determinant is negative. Sylvester's criterion therefore certifies
both enclosures using rational arithmetic. Rational upper bounds on
$\sqrt{md}$ then verify the certificate at the stated $m$.
In these examples, $\ell_m<3\lambda_\infty^\star<m/q_G$, and the approximation
condition follows from the stronger inequality
\[
 A_G(\lambda_\infty^\star)^2>
 \frac{\mu_m}{c_m}
 \{2q_GA_G(3\lambda_\infty^\star)^3+E_G\}.
\]
Thus we need not compute roots or stationary points numerically.
The rational bounds verify all three conditions at $m=2778$ for ordinary
ridge and at $m=609$ for the diagonal penalty. In each case, the lower
eigenvalue bound at $m-1$ gives
$C_G\mu_{m-1}/\Delta_{m-1}^{\mathrm{OLS}}>1/4$.
Since this ratio decreases with sample size by Lemma~\ref{lem:gap-persists},
every smaller admissible integer also fails that check. Thus the diagonal
penalty gives an earlier guarantee in this model. Neither calculation
determines the first sample size from which the corresponding oracle risk
actually decreases at every step.

For the calculations for ordinary ridge in this subsection, write $A=A_{I_d}$, $B=B_{I_d}$, and $q=q_{I_d}=\norm{\Sigma^{-1}}_{\op}$.
Then $k=B/q=r_{\mathrm{eff}}(\Sigma^{-1})$ and $u=q\lambda_\infty^\star=\lambda_{\mathrm{rel}}$ are the two inputs in Theorem~\ref{thm:ordinary-certificate}.
To evaluate its bound, note that $(72k+12)u^2=(72Bq+12q^2)(\lambda_\infty^\star)^2$ is increasing in $q$ at fixed $B,\lambda_\infty^\star$.
In the example above, for ordinary ridge, both endpoints of the enclosure for $q$ give $N=2778$.
For the two ill-conditioned models in Table~\ref{tab:onsets}, the population precision matrix has $q=50$, $B=61.12$, and hence $k=1.2224$.
With unit prediction energy along a covariance eigenvector of eigenvalue $h$, one has $A=1/h^2$.
In the direction of smallest variance ($h=0.02$), $u=1.2224$, and the explicit threshold is $1223$.
In the direction of highest variance ($h=50$), $u=7{,}640{,}000$; the remainder check alone then requires $m>5.83\times10^{15}$, as the proof below shows.
This explains the unsuccessful search up to $10^9$; it is not a lower bound on the sample size needed for monotonicity itself.

\subsubsection{Persistence of the certificate and proof of Theorem~\ref*{thm:ordinary-certificate}}

To extend the checks at one sample size to every larger size, we use monotonicity of several rational sequences.
The next two lemmas collect these algebraic facts so that the proof of
Theorem~\ref{thm:one-shot} can focus on the statistical comparison.

\begin{lemma}[Localization conditions persist]
\label{lem:localization-persists}
Suppose $m>d+5$, and that
\eqref{eq:certificate-localization} and
\eqref{eq:certificate-tight-localization} hold at $m$.  Then they hold for
every $n\geq m$, and
\[
 2\lambda_\infty^\star<\ell_{n+1}\leq\ell_n.
\]
\end{lemma}

\begin{proof}
The sequences $\kappa_n$ and $nc_n$ decrease.  To verify the latter,
set $t=n-d-6$. After taking the adjacent decrement over a common positive
denominator, its numerator is
\[
\begin{split}
P_1(t,d)={}&t^4+4t^3d+3t^2d^2+24t^3+67t^2d+31td^2\\
&+215t^2+371td+78d^2+852t+678d+1260,
\end{split}
\]
which is positive for $t\geq0$ and $d\geq1$.  Thus the two numerical
inequalities in \eqref{eq:certificate-localization} persist.

For fixed $\lambda\geq0$, the quantity
$c_n(s_n+q_G\lambda)^2$ decreases.  Indeed, after extending $n$
continuously,
\[
 \frac{2s_n'}{s_n+q_G\lambda}
 \leq\frac{2s_n'}{s_n}<\frac2n,
\]
whereas
\[
 \frac{c_n'}{c_n}
 =\frac1{n-1}-\frac1{n-d}-\frac1{n-d-1}-\frac1{n-d-3}.
\]

For $d\ge1$, $1/(n-d)\ge1/(n-1)$, while both $1/(n-d-1)$ and $1/(n-d-3)$ strictly exceed $1/(n-1)$. Thus $c_n'/c_n<-2/(n-1)<-2/n$, and the logarithmic derivative of the product is negative. At
$\lambda=\ell_n$, the two sides of the root equation
$A_G\lambda=2\sigma^2B_Gc_n(s_n+q_G\lambda)^2$ agree. Replacing $n$
by $n+1$ decreases the right side, so $H_{n+1}(\ell_n)>0$.
Since $H_{n+1}$ is negative immediately to the right of zero, its
smaller positive root lies to the left of $\ell_n$.

Moreover, $c_ns_n^2>c_nn^2>1$, so
$H_n(2\lambda_\infty^\star)<0$.  The larger root exceeds
$n/q_G>2\lambda_\infty^\star$, placing $2\lambda_\infty^\star$ below the smaller
root.  Since $\ell_{n+1}\leq\ell_n<n/q_G<(n+1)/q_G$, the upper root
condition also persists.
Finally,
\[
 \frac{\mu_n}{c_n}
 =\frac{d(n+d-1)}{(n-d-5)(n-d+1)}
\]
decreases.  Hence $\Psi_{n+1}\geq\Psi_n$ pointwise while the interval in
\eqref{eq:certificate-tight-localization} shrinks.  The separation condition
therefore persists.
\end{proof}

\begin{lemma}[The two error ratios decrease]
\label{lem:gap-persists}
Both $D_n/\Delta_n^{\mathrm{OLS}}$ and
$\mu_n/\Delta_n^{\mathrm{OLS}}$ decrease for $n>d+5$.
\end{lemma}

\begin{proof}
Again set $t=n-d-6$. After subtraction over common positive
denominators, the two decrement numerators, up to fixed positive factors, are
\[
\begin{split}
P_2(t,d)={}&2t^4+6t^3d+44t^3+90t^2d+370t^2\\
&+448td+1392t+736d+1952
\end{split}
\]
and
\[
\begin{split}
P_3(t,d)={}&t^4+6t^3d+6t^2d^2+22t^3+87t^2d+50td^2\\
&+185t^2+411td+86d^2+672t+582d+844.
\end{split}
\]
Every coefficient is positive, which proves both monotonicity claims.
\end{proof}

\begin{proof}[Proof of Theorem~\ref{thm:one-shot}]
Fix $n\geq m$. By Lemma~\ref{lem:localization-persists},
\eqref{eq:certificate-localization} and \eqref{eq:certificate-tight-localization}
hold at $n$, so the two risk comparisons in
Section~\ref{subapp:oracle-localization} exclude every finite penalty outside $[0,2\lambda_\infty^\star]$ from the oracle set. The third inequality in \eqref{eq:certificate-localization} at $n$ gives
$R_n(0;G)<A_G/\{q_G^2(\kappa_n+1)^2\}\le A_G/q_G^2\le R_n(\infty;G)$, excluding the infinite penalty at this same sample size. The minimum of the quadratic approximation is
\[
 m_n^*
 =\frac{\sigma^2d}{n-d-1}-K_Gc_n.
\]
The lower side of \eqref{eq:risk-sandwich}, evaluated at an optimizer, gives
\[
 R_n^\star(G)\geq m_n^*-16q_GA_G(\lambda_\infty^\star)^3\mu_n.
\]
The upper side, evaluated at $\lambda_\infty^\star$ at sample size $n+1$, gives
\[
 R_{n+1}^\star(G)\leq m_{n+1}^*+E_G\mu_{n+1}.
\]
Since $\mu_{n+1}\leq\mu_n$,
\[
 R_n^\star(G)-R_{n+1}^\star(G)
 \geq\Delta_n^{\mathrm{OLS}}-K_GD_n-C_G\mu_n.
\]
By Lemma~\ref{lem:gap-persists}, neither correction term, divided by
$\Delta_n^{\mathrm{OLS}}$, exceeds its ratio at $m$. By
\eqref{eq:certificate-gap-dominance}, the two terms therefore account for
at most one half and one quarter of the least squares decrease, respectively.
This leaves the lower bound in \eqref{eq:certified-adjacent-gap}.
\end{proof}

\begin{proof}[Proof of Theorem~\ref{thm:ordinary-certificate}]
Take $G=I_d$, suppress the subscripts indexing the penalty matrix, and write $L=\lambda_\infty^\star$.
We verify the three checks of Theorem~\ref{thm:one-shot} at $n=N$.
We use $AL=\sigma^2B$, $k=B/q\in[1,d]$, and $u=qL$.
Recall that $k=r_{\mathrm{eff}}(\Sigma^{-1})$ and
$u=\lambda_{\mathrm{rel}}$. At $n=N$, the first term in the maximum,
$200d\max(1,u)$, ensures that both $d/n$ and $du/n$ are at most
$1/200$. These bounds suffice for \eqref{eq:certificate-localization},
\eqref{eq:certificate-tight-localization}, and the first inequality in
\eqref{eq:certificate-gap-dominance}. For the remaining inequality, we show
that it suffices to have $n-4d-5\geq(72k+12)u^2$, which is precisely
what the second term in the maximum ensures.
From \eqref{eq:wishart-coefficients} and $s_n=(\sqrt n+\sqrt d)^2+1$,
\[
 1<n^2c_n\leq(50/49)^3<2,\qquad
 \kappa_n\leq1+1/7+1/100,\qquad
 \frac{\mu_n}{c_n}=
 \frac{d(n+d-1)}{(n-d-5)(n-d+1)}\leq\frac{3d}{n}.
\]
Indeed, each denominator factor in $c_n$ is at least $n-4d$, and in the last ratio both factors exceed $3n/4$ while $n+d-1<3n/2$.

\emph{Localization.}
The common left side of the two scalar comparisons in \eqref{eq:certificate-localization} is $\sigma^2 k/[u(\kappa_n+1)^2]$.
Dividing the two right sides by this quantity gives ratios at most $36u/n$ and $18du/(kn)$, respectively, since $\kappa_n+1<3$ and $n-d-1>n/2$.
Both ratios are strictly less than one.
To locate the smaller root of $H_n$, note that the sign of $H_n(xL)$ for $x>0$ is that of $x-2c_n(s_n+xu)^2$.
It is negative at $x=2$, because $c_ns_n^2>1$, and positive at $x=3$, because
\[
 c_n(s_n+3u)^2\leq (50/49)^3(1+1/7+1/100+3/200)^2<3/2 .
\]
Since the quadratic in $x$ is concave, its smaller root lies between $2$ and $3$. Hence $2L<\ell_n<3L<n/q$.

\emph{Accuracy of the quadratic approximation.}
On $[2L,\ell_n]$ the positive term in $\Psi_n$ is at least $AL^2$.
The subtracted term, divided by $AL^2$, is at most
\[
 \frac{\mu_n}{c_n}\Bigl(56u+\frac{3u}{k}\Bigr)
 \leq \frac{177du}{n}\leq\frac{177}{200}<1 .
\]
Here we used $\lambda<3L$ in \eqref{eq:certificate-separation}.
This proves \eqref{eq:certificate-tight-localization}, including its strict endpoint condition.

\emph{Bounds relative to the least squares gain.}
Since $K=\sigma^2ku$ and $\Delta_n^{\mathrm{OLS}}\geq \sigma^2d/n^2$, the first ratio in \eqref{eq:certificate-gap-dominance} is at most $12ku/(dn)<1/2$.
Indeed $D_n\leq12/n^3$: for real $x\geq n$, $c_x<2/x^2$ as above and $-c_x'/c_x\leq6/x$ by logarithmic differentiation; integrate from $n$ to $n+1$.

For the second comparison, $4C/\sigma^2=(72k+12)u^2$.
Cancellation of the moment factors gives
\[
 \frac{\Delta_n^{\mathrm{OLS}}}{\sigma^2\mu_n}
 =(n-d-5)\Bigl(1-\frac{d+2}{n-1}\Bigr)
          \Bigl(1-\frac{2(d-1)}{n+d-1}\Bigr).
\]
For every $n>d+5$, this product is strictly less than $n-d-5$ and at least $n-4d-5$: expanding the two parentheses, the linear losses after multiplication are at most $d+2$ and $2(d-1)$, and the cross term is nonnegative.
Our choice of $n$ ensures $n-4d-5\geq(72k+12)u^2$, proving $C\mu_n\leq\Delta_n^{\mathrm{OLS}}/4$.
Conversely, this check cannot pass at any $n\leq d+5+(72k+12)u^2$.
This necessary condition concerns the certificate, not the first sample size from which the risk strictly decreases.

All the checks hold at $N$, so $N_{\rm cert}\leq N$.
Theorem~\ref{thm:one-shot} gives the claimed decrement from either certified size onward.
\end{proof}
\subsection{A uniform sample size bound for families of models}
\label{app:dimension-uniform}

We ask when the same multiple of the dimension suffices for every model in
a family. The dimension and model parameters may vary across the family.
Within each comparison, the model and penalty matrix are fixed, and the
scalar penalty is optimized separately at $n$ and $n+1$.

\begin{proof}[Proof of Corollary~\ref{cor:ordinary-dimension-uniform}]
Suppose that $\lambda_{\mathrm{rel}}\leq M$ throughout the family.
Since $r_{\mathrm{eff}}(\Sigma^{-1})\leq d$ and $d\geq1$, the two terms
in the maximum defining $N$ in Theorem~\ref{thm:ordinary-certificate}
are at most $200d\max(1,M)$ and $d(9+84M^2)$, respectively.
Both are at most $200d\max(1,M^2)$, so
$N\leq d\lceil 200\max(1,M^2)\rceil$ in every model.
The conclusion follows from \eqref{eq:ordinary-certified-gap}.
\end{proof}

For a fixed penalty matrix $G\succ0$, the change of coordinates in
Section~\ref{subsec:ridge-fixed-matrix} gives the relative penalty
\begin{equation}
 q_G\lambda_\infty^\star(G)=\frac{\sigma^2 q_G B_G}{A_G},
 \qquad
 q_G=\norm{\Sigma^{-1/2}G\Sigma^{-1/2}}_{\op}.
 \label{eq:scale-free-family-summaries}
\end{equation}
Rescaling $G$ multiplies $q_G$ and divides $\lambda_\infty^\star(G)$
by the same factor, leaving the relative penalty unchanged.

\begin{corollary}[A uniform bound for fixed penalty matrices]
\label{cor:dimension-uniform}
Consider a family of models satisfying the assumptions of
Theorem~\ref{thm:ordinary-certificate}, each with a fixed penalty matrix
$G\succ0$. If $q_G\lambda_\infty^\star(G)\leq M<\infty$ throughout the
family, then every model satisfies
\begin{equation}
 R_n^\star(G)-R_{n+1}^\star(G)
 \geq\frac{\sigma^2d}{4(n-d-1)(n-d)}>0,
 \qquad n\geq d\lceil 200\max(1,M^2)\rceil .
 \label{eq:dimension-uniform-gap}
\end{equation}
\end{corollary}

\begin{proof}
In the coordinates of Section~\ref{subsec:ridge-fixed-matrix}, ordinary ridge
has the same prediction risk at every scalar penalty, hence also the same
oracle risk. The transformed covariance is $G^{-1/2}\Sigma G^{-1/2}$.
Writing $T=\Sigma^{-1/2}G^{1/2}$, the transformed precision matrix is
$T^\top T$, while $TT^\top=\Sigma^{-1/2}G\Sigma^{-1/2}$.
These matrices have the same eigenvalues,
so the largest eigenvalue of the transformed precision matrix is $q_G$.
The limiting penalty in these coordinates is still
$\lambda_\infty^\star(G)$, since the risk paths agree. Thus the
relative penalty in Corollary~\ref{cor:ordinary-dimension-uniform} is
$q_G\lambda_\infty^\star(G)$. Applying that corollary gives
\eqref{eq:dimension-uniform-gap}, since neither $d$ nor $\sigma^2$
changes under the transformation.
\end{proof}

For example, suppose the noise variance satisfies $\sigma^2\leq\overline s$
throughout the family. Suppose also that the normalized signal energy
satisfies $dA_G/B_G^2\geq\underline\alpha>0$, and that the ratio of the
largest to the mean eigenvalue of $Q=\Sigma^{-1/2}G\Sigma^{-1/2}$
satisfies $dq_G/B_G\leq\overline\chi$. Dividing this eigenvalue ratio
by the normalized signal energy gives $q_G B_G/A_G$, so by
\eqref{eq:scale-free-family-summaries} we may take
$M=\overline s\,\overline\chi/\underline\alpha$. If all three bounds
equal one, $n\geq200d$ suffices; this bound need not be sharp.
\section[Proofs and details for Section 4]{Proofs and details for Section~\ref{sec:generalized-ridge}}
\label{app:section4}

In this appendix, we show why optimally tuned feature dropout has the same
leading decrease in prediction risk as ridge regression with a fixed penalty
matrix. Section~\ref{subapp:fixed-geometry} gives the precise statement for
a fixed matrix; the proof is in Section~\ref{subapp:oracle-tail-proofs}. Section~\ref{subapp:dropout-representation}
shows that averaging the dropout loss over the masks gives a generalized ridge
penalty whose diagonal entries are the sample second moments of the features.
Since this matrix depends on the training covariates, Section~\ref{subapp:gaussian-stability}
specializes the stability theorem of Section~\ref{app:non-gaussian} to Gaussian
covariates (Theorem~\ref{thm:gaussian-stable-penalty}). Section~\ref{subapp:dropout-law}
verifies the stability condition for the dropout matrix and concludes that the
optimal dropout risk strictly decreases for all sufficiently large $n$
(Corollary~\ref{cor:dropout}).

\subsection{Generalized ridge with a fixed penalty matrix}
\label{subapp:fixed-geometry}

Recall $A_G$ and $B_G$ from \eqref{eq:geometry-summaries}.
Here Assumption~\ref{ass:regression-model} holds with Gaussian covariates,
$\beta\neq0$, and a fixed deterministic $G\succ0$.
For $n>d+5$, the risk is continuous on $[0,\infty]$
(Section~\ref{subapp:gaussian-risk-bounds}), so the oracle infimum is attained.
We may therefore write
\[
 R_n(\lambda;G)=R\bigl(\widehat\beta_{n,\lambda}(G)\bigr),
 \qquad
 R_n^\star(G)=\min_{0\leq\lambda\leq\infty}R_n(\lambda;G).
\]
Fix a finite scalar penalty $\lambda$. Averaging over the independent test
covariate weights the squared coefficient error by $\Sigma$. Conditional on
the training design $X$, the noise has mean zero and covariance
$\sigma^2 I_n$, giving the following decomposition:
\begin{align}
 R_n(\lambda;G)
 ={}&\lambda^2\E\!\bigl[
  \beta^\top G(X^\top X+\lambda G)^{-1}
  \Sigma(X^\top X+\lambda G)^{-1}G\beta\bigr]
 \notag\\
 &+\sigma^2\E\!\Bigl[\tr\!\bigl\{
  \Sigma(X^\top X+\lambda G)^{-1}X^\top X
  (X^\top X+\lambda G)^{-1}\bigr\}\Bigr].
 \label{eq:ridge-risk-decomposition}
\end{align}
The two terms are the squared prediction bias and the prediction variance
conditional on $X$, each averaged over $X$. The oracle minimizes their
sum after this averaging. The same identity holds when the penalty matrix is
computed from $X$, since conditioning on $X$ then fixes the matrix.
Theorem~\ref{thm:deterministic-tail} concerns the case in which $G$ is
fixed in advance.

\begin{theorem}[Oracle tuning and monotonicity for fixed generalized ridge]
\label{thm:deterministic-tail}
Under the model assumptions of Theorem~\ref{thm:ordinary-tail}, fix a deterministic penalty matrix $G\succ0$.
For each $n>d+5$, let $\lambda_n^\star$ be any minimizing penalty
for $R_n(\lambda;G)$.
\begin{enumerate}
\renewcommand{\labelenumi}{(\roman{enumi})}
\item \emph{Oracle tuning.} Every such sequence satisfies
\begin{equation}
 \lambda_n^\star\to
 \lambda_\infty^\star(G)=\frac{\sigma^2B_G}{A_G}.
 \label{eq:oracle-penalty-limit}
\end{equation}
\item \emph{Optimized risk.} The oracle excess prediction risk satisfies
\begin{equation}
 R_n^\star(G)
 =\frac{\sigma^2d}{n}
 +\frac{\sigma^2d(d+1)-\sigma^4B_G^2/A_G}{n^2}
 +o(n^{-2}).
 \label{eq:oracle-risk-expansion}
\end{equation}
\item \emph{Adjacent improvement.} The exact oracle risks satisfy
\begin{equation}
 R_n^\star(G)-R_{n+1}^\star(G)
 =\frac{\sigma^2d}{n^2}+o(n^{-2}).
 \label{eq:oracle-adjacent-gap}
\end{equation}
\end{enumerate}
Consequently, there is a finite $N_0=N_0(\Sigma,\beta,\sigma^2,G)$ such
that $R_n^\star(G)>R_{n+1}^\star(G)$ for every integer $n\geq N_0$.
\end{theorem}

Changing the relative weights in $G$ can change both the limiting oracle
penalty in \eqref{eq:oracle-penalty-limit} and the coefficient of $n^{-2}$
in the oracle risk in \eqref{eq:oracle-risk-expansion}. Within each fixed
model, however, that coefficient is the same at $n$ and $n+1$, so it
does not affect the leading risk decrease $\sigma^2d/n^2$ in
\eqref{eq:oracle-adjacent-gap}. Changing only the scale of $G$ has no
effect on the oracle risk: for $t>0$, the fit with matrix $tG$ and
penalty $\lambda/t$ is exactly the fit with $G$ and $\lambda$.

\begin{remark}[Scope of the conclusion]
\label{rem:deterministic-scope}
Ordinary ridge is recovered by taking $G=I_d$.  The theorem rules out risk increases at all sufficiently large sample sizes. It does not exclude an increase at a smaller sample size under anisotropic covariance.
\end{remark}

Section~\ref{subapp:oracle-tail-proofs} proves all three parts of
Theorem~\ref{thm:deterministic-tail} using the risk expansion in
Section~\ref{subapp:gaussian-risk-bounds} and the bound on the oracle penalties
in Section~\ref{subapp:oracle-localization}. For a specified model and fixed
$G$, Theorem~\ref{thm:one-shot} gives conditions at one sample size that
guarantee strict decrease at every subsequent step. Corollary~\ref{cor:dimension-uniform}
gives a common sufficient multiple of the dimension for families in which
the relative penalty from the change of coordinates in
Section~\ref{subsec:ridge-fixed-matrix} is uniformly bounded.

\subsection{Feature dropout as generalized ridge}
\label{subapp:dropout-representation}

Fix the training data $(X,y)$ and a coefficient vector $b$. For
retention probability $0<\gamma\leq1$, averaging only over the
independent mask coordinates gives
\[
 \E_m\widetilde x_i=x_i,
 \qquad
 \Var_m(\widetilde x_i^\top b)
 =\frac{1-\gamma}{\gamma}\sum_{j=1}^d x_{ij}^2b_j^2.
\]
The expected squared residual for observation $i$ is therefore
$(y_i-x_i^\top b)^2$ plus the variance above. Summing over observations
gives \eqref{eq:dropout-loss-identity}. Under the Gaussian design, each
column of $X$ has positive squared norm almost surely, so
$\operatorname{diag}(X^\top X)$ is positive definite even when $X$
is rank deficient. For $0<\gamma<1$, the penalized loss thus has a
unique minimizer, and its normal equations give
\begin{equation}
 \widehat\beta_{n,\gamma}^{\rm drop}
 =\{X^\top X+\rho\operatorname{diag}(X^\top X)\}^{-1}X^\top y,
 \qquad \rho=\frac{1-\gamma}{\gamma}.
 \label{eq:dropout-generalized-ridge}
\end{equation}
Writing $\operatorname{diag}(X^\top X)=nG_n$ gives the scalar penalty
$\lambda=n(1-\gamma)/\gamma$ in \eqref{eq:dropout-effective-penalty}.
At a fixed sample size, varying $\gamma$ therefore traces the
generalized ridge path without changing $G_n$.

At $\gamma=1$, the penalty vanishes. If $X$ has full column rank,
\eqref{eq:dropout-generalized-ridge} gives the unique least squares
solution. Otherwise, the unpenalized loss does not select a unique
solution: writing $u=G_n^{1/2}b$ shows that the limit as
$\gamma\uparrow1$ selects the least squares solution minimizing
$b^\top G_n b$, not necessarily $\norm{b}^2$. At $\gamma=0$,
we define the fit by the limit as $\gamma\downarrow0$, which is the
zero estimator. Thus, for $n\geq d$, the fits agree almost surely at
every pair of corresponding tuning parameters, including the endpoints.
Minimizing expected prediction risk over $\gamma\in[0,1]$ or over
$\lambda\in[0,\infty]$ gives the same oracle risk.

\subsection{Penalty matrices computed from Gaussian covariates}
\label{subapp:gaussian-stability}

Conditioning on $X$ gives the risk decomposition
\eqref{eq:ridge-risk-decomposition} for $G_n(X)$, but
Theorem~\ref{thm:deterministic-tail} requires the same penalty matrix
across training samples. We therefore derive
Theorem~\ref{thm:gaussian-stable-penalty} from Theorem~\ref{thm:stable-penalty},
which allows the matrix to depend on the design. We first verify
the moment and small-ball conditions for Gaussian covariates, then express
the penalty condition \eqref{eq:gaussian-penalty-stability} in whitened
coordinates.

\begin{proof}[Proof of Theorem~\ref{thm:gaussian-stable-penalty}]
The whitened covariate is a standard Gaussian vector $z$, so all
positive moments are finite. For each unit vector $u$,
\[
 \Pr\{|u^\top z|\leq t\}\leq \sqrt{2/\pi}\,t\leq t,\qquad t>0.
\]
This gives the small-ball bound in Assumption~\ref{ass:stable-penalty-regime}
with $C=\alpha=1$. Since $\norm z^2$ has a chi-squared distribution with
$d$ degrees of freedom, $\E\norm z^4=d(d+2)$, and hence
$\kappa_z=\E\norm z^4-d=d(d+1)$.

We now check the penalty condition. Put
$Q_n=\Sigma^{-1/2}G_n\Sigma^{-1/2}$, $Q=\Sigma^{-1/2}G\Sigma^{-1/2}$
and $\theta=\Sigma^{1/2}\beta$. Submultiplicativity gives
$\norm{Q_n-Q}_{\op}\leq\norm{\Sigma^{-1}}_{\op}\norm{G_n-G}_{\op}$;
in the other direction,
$\norm{G_n-G}_{\op}\leq\norm{\Sigma}_{\op}\norm{Q_n-Q}_{\op}$.
Since $\Sigma$ is fixed and positive definite,
\eqref{eq:gaussian-penalty-stability} and \eqref{eq:penalty-stability}
are equivalent. Also, $\tr(Q)=\tr(\Sigma^{-1}G)$ and
$\norm{Q\theta}^2=\beta^\top G\Sigma^{-1}G\beta$.
Theorem~\ref{thm:stable-penalty} therefore gives existence of an oracle
penalty for all sufficiently large $n$ and yields
\eqref{eq:gaussian-stable-penalty-limit}--\eqref{eq:gaussian-stable-gap}.
In both theorems, we minimize over the scalar penalty after averaging
over the training sample, including the randomness in $G_n(X)$.
\end{proof}

\subsection{Eventual monotonicity of the optimal dropout risk}
\label{subapp:dropout-law}

To apply Theorem~\ref{thm:gaussian-stable-penalty} to the dropout matrix
from Section~\ref{subapp:dropout-representation}, it remains to show that the
empirical diagonal is positive definite almost surely and satisfies
\eqref{eq:gaussian-penalty-stability} with limit
$D_\Sigma=\operatorname{diag}(\Sigma)$. The same lemma applies to
non-Gaussian covariates in Corollary~\ref{cor:nongaussian-dropout}.

\begin{lemma}[Empirical diagonal stability]
\label{lem:dropout-stability}
Suppose the covariates satisfy the design conditions of
Assumption~\ref{ass:stable-penalty-regime}. Let
\[
 G_n=\operatorname{diag}(X^\top X/n),
 \qquad
 D_\Sigma=\operatorname{diag}(\Sigma).
\]
Then $G_n\succ0$ almost surely and
\begin{equation}
 \E\norm{
 \Sigma^{-1/2}G_n\Sigma^{-1/2}
 -\Sigma^{-1/2}D_\Sigma\Sigma^{-1/2}
 }_{\op}^8
 =O(n^{-4}).
 \label{eq:dropout-geometry-rate}
\end{equation}
\end{lemma}

\begin{proof}
Since the whitened covariates have a finite sixteenth moment,
each centered variable $x_{ij}^2-\E x_{ij}^2$ has a finite eighth
moment. For every coordinate $j$, the scalar Rosenthal inequality gives
\[
 \E\biggl|
 \frac1n\sum_{i=1}^n(x_{ij}^2-\E x_{ij}^2)
 \biggr|^8
 =O(n^{-4}).
\]
The diagonal entries of $G_n-D_\Sigma$ are precisely these centered sample
averages. Its operator norm is the largest absolute diagonal entry, so
submultiplicativity gives
\[
 \norm{\Sigma^{-1/2}(G_n-D_\Sigma)\Sigma^{-1/2}}_{\op}^8
 \leq \norm{\Sigma^{-1}}_{\op}^8
 \sum_{j=1}^d
 \biggl|\frac1n\sum_{i=1}^n(x_{ij}^2-\E x_{ij}^2)\biggr|^8.
\]
Taking expectations and using fixed $d$ proves the claimed rate.

It remains only to check positive definiteness.  Condition
\eqref{eq:small-ball}, followed by $t\downarrow0$, implies that every
nonzero linear functional of $z_i$ has no atom at zero.  Since
$x_{ij}=e_j^\top\Sigma^{1/2}z_i$ and $\Sigma^{1/2}e_j\neq0$, each
diagonal entry $n^{-1}\sum_i x_{ij}^2$ is positive almost surely.
\end{proof}

\begin{proof}[Proof of Corollary~\ref{cor:dropout}]
For each $n\ge d$, Section~\ref{subapp:dropout-representation} gives the same
expected risk at corresponding values of $\gamma$ and $\lambda$,
including the endpoints. Thus a minimizing scalar penalty corresponds to
a minimizing retention probability, and the two oracle risks are equal.
Lemma~\ref{lem:dropout-stability} verifies
\eqref{eq:penalty-stability} with
\[
 Q=\Sigma^{-1/2}D_\Sigma\Sigma^{-1/2}.
\]
By the equivalence in Appendix~\ref{subapp:gaussian-stability},
the unwhitened matrices satisfy \eqref{eq:gaussian-penalty-stability}
with $G=D_\Sigma$. Theorem~\ref{thm:gaussian-stable-penalty} therefore
gives attainment for all sufficiently large $n$. Since the oracle risks
agree at each sample size, the theorem's risk expansion and strict decrease from
$n$ to $n+1$ give \eqref{eq:dropout-risk-expansion} and
\eqref{eq:dropout-adjacent-gap} for dropout.

For any optimal retention probability $\gamma_n^\star$, write
$\lambda_n^\star=n(1-\gamma_n^\star)/\gamma_n^\star$ for the
corresponding scalar penalty, with $\lambda_n^\star=\infty$ when
$\gamma_n^\star=0$. The penalty limit in
\eqref{eq:gaussian-stable-penalty-limit}, together with
\eqref{eq:dropout-geometry-summaries}, gives
$\lambda_n^\star\to\lambda_{\rm drop}$ for every such sequence.
Since this limit is finite, every optimal retention probability is
eventually positive. Finally,
\[
 1-\gamma_n^\star
 =\frac{\lambda_n^\star}{n+\lambda_n^\star}
 =\frac{\lambda_{\rm drop}}n+o(n^{-1}),
\]
which completes the proof.
\end{proof}
\section[Numerical details for Section 5]{Numerical details for Section~\ref{sec:numerics}}
\label{app:section5}

In this appendix, we describe the simulation settings
(Section~\ref{subapp:numerical-models}) and how we estimate the gain from one
additional observation (Section~\ref{subapp:numerical-tuning}).
Section~\ref{subapp:dropout-moments} establishes when the paired risk
difference for dropout has finite variance. Section~\ref{subapp:numerical-replays}
reports sufficient sample sizes for fixed penalty matrices and examines
how the risk calculation and penalty search affect the estimated gains.

\newcommand*{\numericalCodeURL}{https://github.com/LeonardoDusini/ridge-monotonicity}
The code and simulation results needed to reproduce the figures and
tables are available in the
\ifx\numericalCodeURL\empty
  companion repository%
\else
  \href{\numericalCodeURL}{companion repository}%
\fi.

\subsection{Simulation settings}
\label{subapp:numerical-models}

Table~\ref{tab:study-models} summarizes the six Gaussian models.
In the isotropic and Toeplitz models, $\Sigma=I_d$ and
$\Sigma_{jk}=0.9^{|j-k|}$, respectively. In both, $\beta$ is proportional
to $(1,-1,\ldots,1,-1)^\top$ with $\beta^\top\Sigma\beta=1$.

\begin{table}[tbp]
\centering
\small
\caption{Models and evaluated sample sizes. Energy is
$\beta^\top\Sigma\beta$. Pair starts refer to the range shared by all four methods; methods with fixed penalty matrices can also be evaluated below $n=5$.}
\label{tab:study-models}
\setlength{\tabcolsep}{3.5pt}
\begin{tabular}{@{}lrrrlll@{}}
\toprule
Model & $d$ & $\sigma^2$ & Energy & Dense window & Isolated sizes & Pair starts\\
\midrule
Isotropic & 8 & 1 & 1 & 3--100 & 125, 160, 220, 320, 500, 800 & 5--99 \\
Moderate anisotropy & 3 & 1.2 & 2.51 & 2--80 & 100, 140, 200, 300, 500, 800 & 5--79 \\
Ill-conditioned, low & 5 & 1 & 1 & 11--140 & 180, 250, 400, 650, 1000 & 11--139 \\
Ill-conditioned, high & 5 & 1 & 1 & 2--140 & 180, 250, 400, 650, 1000 & 5--139 \\
Toeplitz (0.9) & 8 & 1 & 1 & 3--160 & 220, 320, 500, 800, 1200 & 5--159 \\
Weak signal & 3 & 1.2 & 0.05 & 2--160 & 220, 320, 500, 800, 1200 & 5--159 \\
\bottomrule
\end{tabular}
\end{table}

The model with moderate anisotropy is the one in
Appendix~\ref{ex:worked-certificate}. We obtain the model with a weak
signal by rescaling $\beta$ alone.

The two ill-conditioned models have the same covariance matrix, obtained
by applying a fixed orthogonal rotation to
$\operatorname{diag}(0.02,0.1,1,10,50)$. We align $\beta$ with the
eigenvector corresponding to the smallest eigenvalue in one model and
the largest in the other, keeping $\beta^\top\Sigma\beta=1$.

The last column of Table~\ref{tab:study-models} gives the values of $n$
for which we compare $n$ with $n+1$ across all four methods. The isolated
sample sizes contribute risk and penalty estimates but no adjacent pairs.
In five models the comparisons start at $n=5$, the first sample size at
which the paired dropout difference has finite variance
(Proposition~\ref{prop:dropout-risk-moments}). For the ill-conditioned
model with signal in the direction of smallest variance, we chose to start
at $n=d+6=11$. The third inverse moment of the Wishart matrix,
used in Theorem~\ref{thm:one-shot}, first becomes finite at this sample size.

\subsection{Penalty selection and risk estimation}
\label{subapp:numerical-tuning}
\label{subapp:numerical-uncertainty}

\paragraph{Penalty selection.}
Let $\ell_n(X;\lambda)$ denote the excess prediction risk conditional on
the design $X$ at raw penalty $\lambda$. For each model and sample size,
we averaged this risk over the same 5,000 simulated designs for all
methods and candidate penalties. We compared 17 positive penalties on
a logarithmic grid with
the zero estimator ($\lambda=\infty$), whose risk is
$\beta^\top\Sigma\beta$. If an interior grid point gave the lowest
risk, we refined the search between its two neighbors on the log scale
and compared the result with the zero estimator. We did not evaluate
the unregularized fit ($\lambda=0$). Neither extreme of the positive
grid was selected.

\paragraph{Conditional risk.}
We computed $\ell_n(X;\lambda)$ from the squared bias and variance in
\eqref{eq:ridge-risk-decomposition} before averaging over $X$. For
dropout, we used the sample diagonal from the same design $X$.
Writing $Z=X\Sigma^{-1/2}$, $W=Z^\top Z$, and
$Q_n=\Sigma^{-1/2}G_n\Sigma^{-1/2}$, we evaluated the variance as
\begin{equation}
 \sigma^2\tr(AWA^\top)=\sigma^2\norm{AL}_F^2,
 \qquad W=LL^\top,\quad A=(W+\lambda Q_n)^{-1}.
 \label{eq:numerical-variance}
\end{equation}
The squared norm keeps the computed variance nonnegative, but small
errors in $W$ can still affect the inverse when $Z$ is rank deficient
and $\lambda$ is small.

\paragraph{Paired comparisons.}
On each of $M=50{,}000$ independent evaluation paths, we used the same
first $n$ observations in the two fits. With penalties selected
independently of these paths, the estimated gain is
\[
 \widehat\Delta_n=\frac1M\sum_{j=1}^M\delta_{j,n},
 \qquad
 \delta_{j,n}
 =\ell_n(X^{(j)}_{1:n};\widehat\lambda_n)
  -\ell_{n+1}(X^{(j)}_{1:n+1};\widehat\lambda_{n+1}).
\]
When both risks are finite, let $e_n=R_n(\widehat\lambda_n)-R_n^\star$
denote the excess over the oracle minimum. By
Section~\ref{subsec:numerical-design},
\[
 \E(\widehat\Delta_n\mid\widehat\lambda_n,\widehat\lambda_{n+1})
 =R_n^\star-R_{n+1}^\star+e_n-e_{n+1}.
\]
The tuning errors are nonnegative but enter with opposite signs.
A lower bound on the gain at the selected penalties therefore need not
be a lower bound on the oracle gain.

\paragraph{Monte Carlo uncertainty.}
From the paired differences across paths, we estimated the variance
of $\widehat\Delta_n$ and computed a one-sided lower bound as follows:
\[
 \widehat s_n^2
 =\frac1{M^2}\sum_{j=1}^M(\delta_{j,n}-\widehat\Delta_n)^2,
 \qquad
 L_n=\widehat\Delta_n-
       \Phi^{-1}(1-0.05/K)\widehat s_n,
\]
where $\Phi$ is the standard normal distribution function.
For each model, the Bonferroni factor $K$ counts all four methods
and all consecutive pairs in the dense window of
Table~\ref{tab:study-models}, including pairs with $n<5$.
Thus we used $K=4(100-3)=388$ for the isotropic model even though
we report only the $4(100-5)=380$ comparisons starting at $n\geq5$.
The nominal 95\% level applies simultaneously to the reported comparisons
within each model, conditional on the selected penalties. It relies on a
normal approximation across paths and does not account for variability
in penalty selection.

\subsection{Moments of the dropout risk}
\label{subapp:dropout-moments}

Feature dropout penalizes each coefficient in proportion to the squared
norm of its design column. When a column is nearly zero, its penalty is
also small, and the conditional prediction risk can be large. For the
comparisons in Section~\ref{sec:numerics}, the question is whether this
contribution cancels when we add one observation to the same sample.
For retention probability $0<\gamma<1$, the dropout odds are
$\rho=(1-\gamma)/\gamma=\lambda/n$ (Section~\ref{subsec:ridge-dropout-identity}).
The coefficient map is
\[
 F_\rho(X)=
 \{X^\top X+\rho\operatorname{diag}(X^\top X)\}^{-1}X^\top.
\]
The conditional risk is therefore
\[
 \ell_n(X;\lambda)
 =\norm{\Sigma^{1/2}\{F_\rho(X)X\beta-\beta\}}^2
   +\sigma^2\tr\{\Sigma F_\rho(X)F_\rho(X)^\top\}.
\]

\begin{proposition}[Dropout risk moments]
\label{prop:dropout-risk-moments}
Suppose the rows of $X$ are independent $N(0,\Sigma)$, with
$\Sigma\succ0$ and $\sigma^2>0$. For every fixed
$\lambda\in(0,\infty)$, the mean of $\ell_n(X;\lambda)$ is finite
if and only if $n>2$, and its second moment is finite if and only
if $n>4$. For any fixed dropout odds $\rho_n,\rho_{n+1}\in(0,\infty)$, the
paired difference
\[
 \delta_n=\ell_n(X_{1:n};n\rho_n)
          -\ell_{n+1}(X_{1:n+1};(n+1)\rho_{n+1})
\]
has finite second moment if and only if $n>4$.
At $n=2$, its mean is $+\infty$.
\end{proposition}

\begin{proof}
Let $t_j=\norm{X_{:j}}$, $D=\operatorname{diag}(t_1,\ldots,t_d)$,
and $U=XD^{-1}$. Almost surely each $t_j>0$, and each column
$u_j$ of $U$ has norm one. The factorization $X=UD$ gives
\[
 F_\rho=D^{-1}(U^\top U+\rho I_d)^{-1}U^\top
       =D^{-1}U^\top(UU^\top+\rho I_n)^{-1}.
\]
Since $\norm{UU^\top}_{\mathrm{op}}\leq\tr(UU^\top)=d$, the
matrix $H=(UU^\top+\rho I_n)^{-1}$ satisfies
$H\succeq(d+\rho)^{-1}I_n$. The norm of row $j$ of $F_\rho$
is therefore at least $1/\{(d+\rho)t_j\}$. In particular,
\[
 \ell_n(X;\lambda)\geq
 \frac{\sigma^2\lambda_{\min}(\Sigma)}{(d+\rho)^2}
 \sum_{j=1}^d t_j^{-2}.
\]
Each $t_j^2/\Sigma_{jj}$ has distribution $\chi_n^2$.
The negative moment $\E[(\chi_n^2)^{-q}]$ is finite exactly when
$n>2q$, as follows by integrating its density near zero.
Thus the stated first and second moments diverge for $n\leq2$
and $n\leq4$, respectively.

For sufficiency, put $B=(U^\top U+\rho I_d)^{-1}U^\top$.
The bound $s/(s^2+\rho)\leq1/(2\sqrt\rho)$ for each singular value $s$ of $U$
and the inequality $\norm{BU}_{\mathrm{op}}\leq1$ imply
\[
 \norm{F_\rho}_F^2\leq\frac1{4\rho}\sum_jt_j^{-2},
 \qquad
 \norm{F_\rho X\beta}
 \leq\norm\beta\,\frac{\max_k t_k}{\min_j t_j}.
\]
Consequently, for a finite constant $C$ depending on the fixed
model and $\rho$,
\[
 \ell_n(X;\lambda)\leq
 C\left(1+\sum_jt_j^{-2}+\sum_{j,k}\frac{t_k^2}{t_j^2}\right).
\]
For Gaussian columns, $X_{:k}=a_{kj}X_{:j}+Z_{kj}$, where
$a_{kj}=\Sigma_{kj}/\Sigma_{jj}$ and the residual $Z_{kj}$ is
independent of $X_{:j}$ and has all positive moments.
The inequality
$\norm{a_{kj}X_{:j}+Z_{kj}}^p
 \leq2^{p-1}(|a_{kj}|^p t_j^p+\norm{Z_{kj}}^p)$,
for $p=2,4$, proves that
$\E[t_k^2/t_j^2]<\infty$ when $n>2$ and
$\E[t_k^4/t_j^4]<\infty$ when $n>4$.
The upper bound, and its square, establish sufficiency.

Apply these bounds with $\rho_n$ at size $n$ and $\rho_{n+1}$ at
size $n+1$. When $n>4$, the paired second moment is finite because both
individual second moments are finite. For the converse, an infinite
second moment for the risk at size $n$ does not by itself rule out
cancellation in the paired difference. We consider designs in which the
first column is nearly zero in the first $n$ rows, but the added
observation keeps every column norm at size $n+1$ bounded away from
zero. To this end, restrict all entries outside the first column in the
first $n$ rows to $[-1,1]$, and all entries of the added row to
$[1,2]$. Let the vector $v=X_{1:n,1}$
approach zero. On this bounded region the joint Gaussian density is
bounded below by a positive constant. The lower bound above gives
$\ell_n\geq c/\norm v^2$. All column norms at size $n+1$
are at least one, so the upper bound makes $\ell_{n+1}$
uniformly bounded there. For sufficiently small $\norm v$,
$\delta_n\geq c/(2\norm v^2)$. Its second moment therefore
dominates a positive multiple of
$\int_0^\epsilon r^{n-1}r^{-4}\,dr$, which diverges for
$n\leq4$. Finally, at $n=2$ the risk at the next sample size has finite
mean while the current risk has infinite mean; hence
$\E\delta_2=+\infty$.
\end{proof}

All selected dropout penalties were finite and positive. Conditional on
these penalties, Proposition~\ref{prop:dropout-risk-moments} rules out
the usual standard error calculation for $n\leq4$, even with pairing.
We therefore omit dropout results for $n<5$ from the figures. The
divergence concerns risk at a fixed positive penalty, not the oracle
minimum, which is bounded above by the risk of the zero estimator.

\subsection{Additional numerical results}
\label{subapp:numerical-replays}

\paragraph{Computed sufficient sample sizes.}
Table~\ref{tab:onsets} reports the smallest integer $m$ found to satisfy
the checks in Theorem~\ref{thm:one-shot} for each fixed penalty matrix.
These calculations use population parameters, not simulated risks.
Passing the checks guarantees strict decrease of the oracle risk for
every $n\geq m$, but the bound can be conservative. For instance, the
search returns $37{,}669$ for ordinary ridge in the isotropic model,
although monotonicity holds at every sample size. The theorem does not
apply to the random penalty matrix induced by dropout.

\begin{table}[tbp]
\centering
\small
\caption{Computed sufficient thresholds for fixed penalty matrices. The two
bold entries also have exact rational verification
(Appendix~\ref{ex:worked-certificate}); the remaining numbers are
floating-point outputs. A dash means no threshold was found by
$10^9$, not that monotonicity fails up to that size.}
\label{tab:onsets}
\begin{tabular}{@{}lrrr@{}}
\toprule
Model & Ordinary ridge & Population diagonal & Covariance-aware \\
\midrule
Isotropic & 37,669 & 37,669 & 37,669 \\
Moderate anisotropy & \textbf{2,778} & \textbf{609} & 486 \\
Ill-conditioned, low & 174 & 227 & 9,325 \\
Ill-conditioned, high & --- & --- & 9,325 \\
Toeplitz (0.9) & 11,849 & 11,849 & 37,669 \\
Weak signal & 6,955,745 & 1,490,445 & 1,181,969 \\
\bottomrule
\end{tabular}
\end{table}

\paragraph{Sensitivity to the risk calculation and penalty search.}
For each of the three pairs in Section~\ref{subsec:numerical-gaps}, we used
the same tuning designs and evaluation paths as in the original study.
This allows us to assess the two sources of numerical error separately.

First, we held the selected penalties fixed and recomputed the risks
using the singular value decomposition of $ZQ_n^{-1/2}$ rather than
the Gram matrix $W$. Across all twelve comparisons, the estimated risks
changed by less than $8\times10^{-16}$ and the estimated gains by
less than $2\times10^{-16}$ in absolute value.

Second, we used the singular value decomposition throughout and varied
only the penalty search. We widened the search range, refined every
local minimum detected, and included both endpoints. At $\lambda=0$,
we used the limit as $\lambda\downarrow0$, which selects the least
squares solution of minimum $G_n$-norm. This distinction matters in
the isotropic model, where $d=8$ and $n=5,6$.

In the ill-conditioned model with signal in the direction of smallest
variance, the wider search detected two local minima at both $n=11$
and $n=12$ for ordinary ridge, population-diagonal ridge, and dropout,
but only one for covariance-aware ridge. Even so, all twelve estimated
gains remained positive after retuning, and none changed by as much as
$6\times10^{-10}$. For comparison, the Monte Carlo standard errors of
the original gains ranged from about $0.00016$ to $0.0018$. These checks
assess numerical sensitivity on the same draws, not variation across
tuning samples or attainment of the population minimum. The companion
repository reports the results for each comparison.
\section[Details for Section 7]{Details for Section~\ref{sec:discussion}}
\label{app:section7}
\label{app:section6}

In this appendix, we prove the two extensions of eventual monotonicity
stated in Section~\ref{sec:discussion}. Section~\ref{sec:gcv} replaces
oracle tuning with generalized cross-validation for a fixed penalty
matrix, assuming Gaussian covariates and Gaussian noise independent of
the design. Section~\ref{app:non-gaussian} retains oracle tuning but
allows non-Gaussian covariates and penalty matrices computed from the
design, including the matrix induced by feature dropout.
Section~\ref{app:scalar} proves that, in scalar regression with a nonzero signal
and a fixed penalty matrix, the oracle risk strictly decreases at every sample size.
Section~\ref{sec:matching} considers a different question: after
averaging risk over signals and tuning the penalty strength, what is the
cost of using a misspecified penalty matrix?

\subsection{Tuning by generalized cross-validation}
\label{sec:gcv}

In the Gaussian model of Section~\ref{subsec:discussion-gcv}, tuning by
generalized cross-validation raises expected prediction risk
relative to oracle tuning at order $n^{-2}$, yet leaves the leading
risk decrease from $n$ to $n+1$ unchanged. To explain why, we track
how the selected penalty varies with the least squares coefficient when
both are computed from the same responses.

Fix a penalty matrix $G\succ0$. We work with $n>d$, so the
criterion is defined at the least squares endpoint without a $0/0$
ratio. Write the hat matrix as
\[
 L_\lambda=X(X^\top X+\lambda G)^{-1}X^\top,
\]
and define the GCV criterion on the compactified half-line by
\begin{equation}
 \operatorname{GCV}_n(\lambda)
 :=\frac{n^{-1}\norm{(I-L_\lambda)y}^2}
 {\{1-\tr(L_\lambda)/n\}^2},
 \qquad 0\leq\lambda\leq\infty,
 \label{eq:gcv-definition}
\end{equation}
where $\operatorname{GCV}_n(\infty)=\norm y^2/n$ corresponds to the zero fit.
Let $\widehat\lambda_n=\widehat\lambda_n^{\rm GCV}$ be the smallest
minimizer of \eqref{eq:gcv-definition}, which exists by continuity and
compactness. For $t\geq0$, $\widehat\lambda_n\leq t$ if and only if the
minima on $[0,t]$ and $[0,\infty]$ agree. Both minima are measurable
in the data as infima over countable dense subsets.

\subsubsection{An exact reduction of the GCV criterion}

For each training sample, we can evaluate the entire GCV criterion from
the Gram matrix, the least squares coefficient, and the residual sum of
squares in whitened coordinates. We therefore need not work with the
$n\times n$ hat matrix at each penalty. Write
\[
 Z=X\Sigma^{-1/2},\qquad
 W=Z^\top Z,\qquad
 Q=\Sigma^{-1/2}G\Sigma^{-1/2},\qquad
 \theta=\Sigma^{1/2}\beta.
\]
The matrix $W$ is nonsingular almost surely. The OLS coefficient,
the projection onto the fitted subspace, and the residual sum of
squares are, respectively,
\[
 \widetilde\theta=W^{-1}Z^\top y,\qquad
 P_Z=ZW^{-1}Z^\top,\qquad
 A_n=\norm{(I-P_Z)y}^2.
\]
The OLS residual is orthogonal to the fitted subspace. Shrinking the
OLS coefficient therefore adds a term $\lambda^2 B_n(\lambda)$ to the
residual sum of squares. We define $B_n(\lambda)$ and the quantities
in the GCV denominator by
\begin{align}
 B_n(\lambda)
 &:=\widetilde\theta^\top Q(W+\lambda Q)^{-1}W
       (W+\lambda Q)^{-1}Q\widetilde\theta,
 \notag\\
 t_n(\lambda)
 &:=\tr\{Q(W+\lambda Q)^{-1}\},\qquad
 D_n(\lambda):=n-d+\lambda t_n(\lambda).
 \label{eq:gcv-reduction-terms}
\end{align}

\begin{proposition}[Exact reduced GCV criterion]
\label{prop:gcv-reduction}
For $n>d$ and every realized sample with $W\succ0$,
\begin{equation}
 \operatorname{GCV}_n(\lambda)
 =\frac{n\{A_n+\lambda^2B_n(\lambda)\}}
        {D_n(\lambda)^2},
 \qquad 0\leq\lambda\leq\infty.
 \label{eq:gcv-reduction}
\end{equation}
\end{proposition}

\begin{proof}
The OLS residual is orthogonal to the column space of $Z$, while
\[
 (I-L_\lambda)Z\widetilde\theta
 =\lambda Z(W+\lambda Q)^{-1}Q\widetilde\theta.
\]
Pythagoras therefore gives
$\norm{(I-L_\lambda)y}^2=A_n+\lambda^2B_n(\lambda)$.
The resolvent identity also gives
$\tr(L_\lambda)=d-\lambda t_n(\lambda)$.  Substitution into
\eqref{eq:gcv-definition} proves \eqref{eq:gcv-reduction}, including its
continuous limit at infinity.
\end{proof}

Since \eqref{eq:gcv-reduction} equals \eqref{eq:gcv-definition} at every
penalty, minimizing the reduced criterion gives the same
$\widehat\lambda_n$ and the same ridge fit. Write
\[
 \widehat\beta_n^{\rm GCV}
 =(X^\top X+\widehat\lambda_nG)^{-1}X^\top y,\qquad
 R_n^{\rm GCV}
 =R(\widehat\beta_n^{\rm GCV}).
\]
At $\widehat\lambda_n=\infty$, the coefficient estimate is zero.
The risk averages over training samples and an independent test covariate.
Within each training sample, the same responses select the penalty and
fit the coefficients. Thus averaging the risks at fixed penalties over
the distribution of $\widehat\lambda_n$ does not in general give
$R_n^{\rm GCV}$.

\subsubsection{Fluctuations of the selected penalty and eventual risk decrease}

Three population summaries describe the second-order risk and the
tuning fluctuation:
\begin{equation}
 a:=\norm{Q\theta}^2,\qquad
 b:=\tr(Q),\qquad
 c:=\theta^\top Q^3\theta.
 \label{eq:gcv-geometry}
\end{equation}
In these coordinates, the limiting oracle penalty from
Theorem~\ref{thm:deterministic-tail} is $\lambda_\infty^\star=\sigma^2b/a$.
To describe the tuning fluctuation, center the sample covariance,
OLS coefficient, and residual variance at their population limits:
\begin{equation}
 \mathcal H_n:=\sqrt n(W/n-I),\qquad
 U_n:=\sqrt n(\widetilde\theta-\theta),\qquad
 V_n:=\sqrt n(A_n/n-\sigma^2).
 \label{eq:gcv-leading-statistics}
\end{equation}
The first-order penalty error is the following linear combination of
those three statistics:
\begin{equation}
 \Delta_n:=
 \frac{
 bV_n-\sigma^2\tr(Q\mathcal H_n)
 -\lambda_\infty^\star\{2U_n^\top Q^2\theta
              -\theta^\top Q\mathcal H_nQ\theta\}}
 {a}.
 \label{eq:gcv-leading-fluctuation}
\end{equation}
This quantity describes the tuning error. Since the centering uses population
parameters, it does not give a correction based on the data alone.

\begin{theorem}[Eventual monotonicity of generalized ridge tuned by GCV]
\label{thm:gcv-tail}
Suppose the model assumptions of Theorem~\ref{thm:ordinary-tail} hold and the
noise vector $\varepsilon\sim N(0,\sigma^2I_n)$ is independent of the design.
Fix a deterministic penalty matrix $G\succ0$, and let $\widehat\lambda_n$
be the smallest minimizer of \eqref{eq:gcv-definition} over $[0,\infty]$.
\begin{enumerate}
\renewcommand{\labelenumi}{(\roman{enumi})}
\item \emph{Tuning and localization.}
There is a deterministic $L>\lambda_\infty^\star$ such that, for every fixed
$m<\infty$,
\begin{equation}
 \Pr\{\widehat\lambda_n\notin[0,L]\}=O(n^{-m}).
 \label{eq:gcv-global-localization}
\end{equation}
Moreover, outside a sequence of events whose probabilities are
$O(n^{-m})$ for every fixed $m$, the global minimizer is the unique
stationary point in $[0,L]$.  After assigning any finite value to
$\widehat\lambda_n$ on this negligible exceptional event, if needed, its
first-order fluctuation satisfies
\begin{equation}
 \sqrt n(\widehat\lambda_n-\lambda_\infty^\star)
 =\Delta_n+o_p(1),
 \qquad
 \Delta_n\Rightarrow N(0,\tau^2),
 \label{eq:gcv-tuning-expansion}
\end{equation}
where
\begin{equation}
 \tau^2
 =\frac{
 2\sigma^4\{b^2+\tr(Q^2)\}
 +4(\lambda_\infty^\star)^2\sigma^2\theta^\top Q^4\theta
 +2(\lambda_\infty^\star)^2a^2-4\lambda_\infty^\star\sigma^2c}
 {a^2}.
 \label{eq:gcv-tuning-variance}
\end{equation}
\item \emph{Prediction risk.} The selected estimator satisfies
\begin{equation}
 R_n^{\rm GCV}
 =\frac{\sigma^2d}{n}
 +\frac{
   \sigma^2d(d+1)-\sigma^4b^2/a+4\sigma^4bc/a^2
 }{n^2}
 +o(n^{-2}),
 \label{eq:gcv-risk-expansion}
\end{equation}
\item \emph{Adjacent improvement.} Its expected prediction risks satisfy
\begin{equation}
 R_n^{\rm GCV}-R_{n+1}^{\rm GCV}
 =\frac{\sigma^2d}{n^2}+o(n^{-2})>0
 \label{eq:gcv-adjacent-gap}
\end{equation}
for every sufficiently large $n$.
\end{enumerate}
\end{theorem}

Even in one dimension, GCV can select $\lambda=\infty$ with positive
probability. The selected penalty then has no finite positive moments,
but the fitted coefficient at this endpoint is zero. The finite
replacement in part (i) is used only to describe the fluctuation of the
penalty in \eqref{eq:gcv-tuning-expansion}. Parts (ii) and (iii) concern
the original GCV fit, including this endpoint.
Lemma~\ref{lem:gcv-exception} bounds the contribution of the exceptional
event to its expected risk.

Subtracting the oracle expansion \eqref{eq:oracle-risk-expansion} from
\eqref{eq:gcv-risk-expansion} gives the excess risk of GCV relative to
oracle tuning, $R_n^{\rm GCV}-R_n^\star(G)$:
\begin{equation}
 \frac{4\sigma^4bc}{a^2n^2}+o(n^{-2}).
 \label{eq:gcv-same-sample-cost}
\end{equation}
The coefficient in \eqref{eq:gcv-same-sample-cost} is positive and
unchanged by rescaling $G$. It arises from the component of the tuning
fluctuation in \eqref{eq:gcv-leading-fluctuation} that is correlated with
the least squares coefficient error. Thus, for all sufficiently large
$n$, the GCV fit has higher expected risk than the oracle fit at the
same sample size. But the coefficient is the same at $n$ and $n+1$,
so the tuning cost changes by only $o(n^{-2})$. Both fits therefore
have the same leading risk decrease.

\citet{ju2026excess} separate the contribution of estimating the hyperparameter from the other terms in the mean squared parameter error relative to least squares for deterministic inputs.
To compare coefficients, take equation~(A.14) in the open version \citep{ju2025excess}, set its limiting input Gram matrix to $I_d$, its inverse kernel shape $K^{-1}$ to $Q$, its parameter vector to $\theta$, and its GCV scale $\alpha$ to one.
The tuning contribution then has coefficient $4\sigma^4\tr(Q)\,\theta^\top Q^3\theta/(\theta^\top Q^2\theta)^2=4\sigma^4bc/a^2$, as in \eqref{eq:gcv-same-sample-cost}.
This agreement concerns the tuning term, not the entire risk expansion. Whitening makes prediction at an independent test point equivalent to squared parameter error in our coordinates, but the training Gram matrix remains random. Parts~(ii) and~(iii) of Theorem~\ref{thm:gcv-tail} average over that matrix as well as the responses.

When $Q=I_d$, which is ordinary ridge for $\Sigma=I_d$ and
covariance-aware ridge more generally, \eqref{eq:gcv-risk-expansion} becomes
\begin{equation}
 R_n^{\rm GCV}
 =\frac{\sigma^2d}{n}
 +\frac{\sigma^2d(d+1)
       +\sigma^4d(4-d)/\norm{\theta}^2}{n^2}
 +o(n^{-2}).
 \label{eq:gcv-isotropic-risk}
\end{equation}
The regularization contribution relative to OLS is positive below dimension
four, zero at dimension four, and negative above dimension four.  Eventual
monotonicity holds in all three cases.

\paragraph{Proof idea.}
Proposition~\ref{prop:gcv-reduction} expresses the GCV criterion as a rational
function of the penalty using matrices of fixed dimension. We locate its
global minimizer by considering three ranges: penalties of order $n$ or
larger, intermediate penalties, and a fixed compact interval. Expanding both
the GCV score and its derivative uniformly on this interval gives uniqueness and
\eqref{eq:gcv-tuning-expansion}.  The joint Gaussian limit of
$(\mathcal H_n,U_n,V_n)$ yields \eqref{eq:gcv-tuning-variance} and isolates
the score--coefficient covariance.  Finally, an operator bound on the entire
ridge path makes the localization exception negligible at the $n^{-2}$
risk scale.  Appendix~\ref{app:gcv} gives the complete argument.

\begin{remark}[Why the signal must stay fixed]
\label{rem:gcv-local-signal}
Theorem~\ref{thm:gcv-tail} holds for each fixed nonzero signal. To see
why keeping the signal fixed matters, take $d=1$, $Q=1$, and
$\theta_n=h/\sqrt n$ with $h\ne0$. By Proposition~\ref{prop:exact-scalar},
the oracle raw penalty at sample size $n$ is exactly
$\sigma^2/\theta_n^2=n\sigma^2/h^2$. Thus the signal is nonzero at every
sample size, yet even the oracle penalty leaves every fixed bounded
interval. Theorem~\ref{thm:gcv-tail} makes no claim about the GCV risk
along this sequence. For related results on leave-one-out tuning with
shrinking signals, see \citet{adusumilli2026from}.
\end{remark}
\subsubsection{Proof of Theorem~\ref*{thm:gcv-tail}}
\label{app:gcv}

Lemmas~\ref{lem:gcv-localization}--\ref{lem:gcv-tuning-fluctuation} use the
model and penalty assumptions of Theorem~\ref{thm:gcv-tail}.
We retain the whitened notation of Section~\ref{sec:gcv}.  Thus
$W=Z^\top Z$, $S_n=W/n$, $Q=\Sigma^{-1/2}G\Sigma^{-1/2}$,
$\theta=\Sigma^{1/2}\beta$, and
\[
 \widehat\theta_\lambda=(W+\lambda Q)^{-1}Z^\top y.
\]
All $L^p$ bounds below use $1\leq p<\infty$ and hold for all
sufficiently large $n$ (depending on $p$); constants may
depend on $p,d,\Sigma,G,\beta$, and $\sigma^2$, but not on $n$.

\paragraph{Localization of the GCV minimizer.}

GCV is minimized over $[0,\infty]$, so finding a minimum on a fixed
interval $[0,L]$ is not enough. We first compare criterion values to
rule out penalties $\lambda\geq\delta n$, including infinity. We then
use the derivative to show that the criterion is increasing on
$[L,\delta n]$ and has a unique minimum on $[0,L]$, outside an event
of probability $O(n^{-m})$ for every fixed $m$.

Proposition~\ref{prop:gcv-reduction} reduces the GCV curve to the functions
$A_n,B_n,t_n$, and $D_n$ in
\eqref{eq:gcv-reduction-terms}.  Define its derivative score by
\begin{equation}
 \Phi_n(\lambda)
 :=\Bigl\{\lambda B_n(\lambda)
          +\frac{\lambda^2}{2}B_n'(\lambda)\Bigr\}D_n(\lambda)
 -\{A_n+\lambda^2B_n(\lambda)\}
    \{t_n(\lambda)+\lambda t_n'(\lambda)\}.
 \label{eq:gcv-score}
\end{equation}
Direct differentiation of \eqref{eq:gcv-reduction} gives the exact identity
\begin{equation}
 \operatorname{GCV}_n'(\lambda)
 =\frac{2n}{D_n(\lambda)^3}\Phi_n(\lambda).
 \label{eq:gcv-score-derivative}
\end{equation}
The denominator is positive, so $\Phi_n$ determines the direction of the
GCV curve.

To study the GCV criterion over the full range of penalties, diagonalize
\[
 Q^{-1/2}WQ^{-1/2}
 =O\operatorname{diag}(s_1,\ldots,s_d)O^\top,\qquad
 \eta=O^\top Q^{1/2}\widetilde\theta.
\]
Then
\begin{equation}
 B_n(\lambda)=\sum_{j=1}^d
       \frac{s_j\eta_j^2}{(s_j+\lambda)^2},
 \qquad
 t_n(\lambda)=\sum_{j=1}^d\frac1{s_j+\lambda}.
 \label{eq:gcv-spectral-reduction}
\end{equation}
In particular,
\begin{equation}
 B_n+\frac{\lambda}{2}B_n'
 =\sum_{j=1}^d\frac{s_j^2\eta_j^2}{(s_j+\lambda)^3},
 \qquad
 t_n+\lambda t_n'
 =\sum_{j=1}^d\frac{s_j}{(s_j+\lambda)^2}.
 \label{eq:gcv-positive-derivatives}
\end{equation}
Both functions in \eqref{eq:gcv-positive-derivatives} are nonnegative.

\begin{lemma}[Unrestricted GCV localization]
\label{lem:gcv-localization}
There are a deterministic $L>\lambda_\infty^\star$ and events $\mathcal L_n$ such
that, for every fixed $m<\infty$,
\[
 \Pr(\mathcal L_n^c)=O(n^{-m}).
\]
On $\mathcal L_n$, the score $\Phi_n$ has exactly one zero in
$[0,L]$, is negative before that zero and positive afterward on this
interval, and no global
GCV minimizer lies outside $[0,L]$.  The zero is therefore the unique
global minimizer.  In particular,
$\Pr\{\widehat\lambda_n\notin[0,L]\}=O(n^{-m})$.
\end{lemma}

\begin{proof}
Let $\mathcal E_n$ be the event that
\begin{equation}
 \norm{S_n-I}_{\op}+\norm{\widetilde\theta-\theta}
 +|A_n/n-\sigma^2|
 \leq n^{-1/4}.
 \label{eq:gcv-concentration-event}
\end{equation}
The three terms are $O_{L^p}(n^{-1/2})$ for every fixed $p$, by the
Wishart law of $W$, the conditional Gaussian law of the OLS error
with covariance $\sigma^2 W^{-1}$, and the chi-squared law of
$A_n/\sigma^2$, respectively. Markov's inequality with $p=4m$ gives
$\Pr(\mathcal E_n^c)=O(n^{-m})$ for every integer $m\geq1$.

First exclude penalties of order $n$ or larger. Write $\lambda=n\alpha$.
Substitution into \eqref{eq:gcv-reduction}, followed by
\eqref{eq:gcv-concentration-event}, gives uniformly on the compactified
interval $\alpha\in[\delta,\infty]$,
\begin{equation}
 \operatorname{GCV}_n(n\alpha)
 =\sigma^2+
   \norm{\alpha Q(I+\alpha Q)^{-1}\theta}^2+o(1).
 \label{eq:gcv-large-penalty-limit}
\end{equation}
Uniformity at infinity follows after the change of variable
$u=(1+\alpha)^{-1}$, which puts all matrix functions on a compact interval.
Because $Q\succ0$ and $\theta\neq0$, the second term in
\eqref{eq:gcv-large-penalty-limit} is bounded away from zero for
$\alpha\geq\delta$.  By contrast,
$\operatorname{GCV}_n(\lambda_\infty^\star)=\sigma^2+o(1)$. Thus, on
$\mathcal E_n$, no global minimizer lies in $[\delta n,\infty]$ for
all sufficiently large $n$.

Next exclude intermediate penalties by the sign of the score.
On $\mathcal E_n$, the matrix $S_n$ and coefficient
$\widetilde\theta$ approach $I$ and $\theta$, respectively.
Equations
\eqref{eq:gcv-spectral-reduction}--\eqref{eq:gcv-positive-derivatives} and
continuity at $\lambda/n=0$ therefore imply that, for a sufficiently small
fixed $\delta>0$, uniformly over $0\leq\lambda\leq\delta n$,
\begin{equation}
 n\Bigl(B_n+\frac{\lambda}{2}B_n'\Bigr)\geq\frac a2,\qquad
 n(t_n+\lambda t_n')\leq2b,\qquad
 B_n\leq\frac Cn,\qquad D_n\geq\frac n2.
 \label{eq:gcv-intermediate-bounds}
\end{equation}
The same event has $A_n\leq2\sigma^2n$.  It follows that
\[
 \Bigl(\lambda B_n+\frac{\lambda^2}{2}B_n'\Bigr)D_n
 \geq\frac{a\lambda}{4},
\]
whereas
\[
 (A_n+\lambda^2B_n)(t_n+\lambda t_n')
 \leq4\sigma^2b+C'\delta^2.
\]
After decreasing $\delta$ if necessary, choose a deterministic
$L>\lambda_\infty^\star$ such that $aL/4>4\sigma^2b+C'\delta^2$.
Then $\Phi_n(\lambda)>0$ throughout
$[L,\delta n]$.

Finally consider the fixed compact interval. Lemma
\ref{lem:gcv-score-expansion} below and Markov's inequality, with arbitrarily
large moment order, imply outside an $O(n^{-m})$ event that, uniformly on
$[0,L]$,
\[
 \Phi_n(\lambda)=a\lambda-\sigma^2b+o(1),\qquad
 \Phi_n'(\lambda)=a+o(1).
\]
Thus $\Phi_n$ is strictly increasing, is negative at zero, and is positive
at $L$.  It has exactly one zero on $[0,L]$, with the asserted sign
pattern.  Equation \eqref{eq:gcv-score-derivative} and the exclusion of
global minimizers from the two larger ranges show that this zero is the
unique global minimizer. Taking $\mathcal L_n$ to be the event on which
these conclusions hold gives $\Pr(\mathcal L_n^c)=O(n^{-m})$ for every
fixed $m$.
\end{proof}

Lemma~\ref{lem:gcv-localization} controls how often localization fails,
but not how large the prediction error can be on those samples. To bound
their contribution to expected risk, we control the fitted coefficient
uniformly over all penalties, including $\lambda=\infty$.

\begin{lemma}[Negligible localization exception]
\label{lem:gcv-exception}
Let $\mathcal L_n$ be the event from
Lemma~\ref{lem:gcv-localization}.  For every fixed $k<\infty$,
\[
 \E\Bigl[
 \norm{\widehat\theta_{\widehat\lambda_n}-\theta}^2
 \mathbf1_{\mathcal L_n^c}\Bigr]=O(n^{-k}).
\]
\end{lemma}

\begin{proof}
For $C=Q^{-1/2}WQ^{-1/2}$,
\[
 (W+\lambda Q)^{-1}W
 =Q^{-1/2}(C+\lambda I)^{-1}C Q^{1/2}.
\]
Consequently,
\begin{equation}
 \sup_{0\leq\lambda\leq\infty}
 \norm{(W+\lambda Q)^{-1}W}_{\op}
 \leq\sqrt{\kappa(Q)}.
 \label{eq:gcv-full-path-bound}
\end{equation}
Here $\kappa(Q)=\norm Q_{\op}\norm{Q^{-1}}_{\op}$ is the
spectral condition number. The full ridge path is therefore bounded by a constant times
$\norm{\widetilde\theta}$. Inverse moments of the Wishart matrix $W$ give
uniform bounds on each fixed moment of $\widetilde\theta$ for all sufficiently
large $n$. For any fixed $p>1$, H\"older's inequality therefore gives
\[
 \E\!\Bigl[
 \norm{\widehat\theta_{\widehat\lambda_n}-\theta}^2
 \mathbf1_{\mathcal L_n^c}\Bigr]
 \leq C_p\Pr(\mathcal L_n^c)^{1-1/p}.
\]
Choose $m$ so that $m(1-1/p)>k$. The same bound applies if we use
$\lambda_\infty^\star$ on $\mathcal L_n^c$ and retain the GCV penalty
on $\mathcal L_n$. The two fits agree on $\mathcal L_n$, and each
contributes only $O(n^{-k})$ to expected risk on its complement. Their
risks therefore differ by at most $O(n^{-k})$.

No positive moment of the unrestricted selected penalty is used.
Indeed, for $d=1$, $Q=1$, and $W=w>0$, the GCV minimum is
at infinity whenever
$A_n\geq(n-1)w\widetilde\theta^2$. To see this, parametrize the
fit by its shrinkage factor $h=w/(w+\lambda)\in[0,1]$; the derivative
of GCV with respect to $h$ has the sign of
$A_n-(n-1)w\widetilde\theta^2(1-h)$.
The displayed event has positive probability under the conditional
Gaussian law of $\widetilde\theta$ and its independent chi-squared
residual. Thus the finite fallback is essential for $L^p$ tuning
claims, although the original fitted estimator has negligible
exceptional risk.
\end{proof}

\paragraph{Expansions of the GCV score and the selected penalty.}

On the event in Lemma~\ref{lem:gcv-localization}, the GCV penalty is the
unique zero of the score on $[0,L]$. The limiting score
$a\lambda-\sigma^2b$ vanishes at $\lambda_\infty^\star$. To determine
how far the selected penalty lies from this limit, we retain the first
random term in the score expansion and bound the remainder uniformly on
$[0,L]$, so that the expansion applies at the selected penalty itself.

Recall the centered statistics
$(\mathcal H_n,U_n,V_n)$ from
\eqref{eq:gcv-leading-statistics}, and define
\begin{equation}
 T_{1n}:=-\tr(Q\mathcal H_n),\qquad
 B_{1n}:=2U_n^\top Q^2\theta
       -\theta^\top Q\mathcal H_nQ\theta.
 \label{eq:gcv-first-order-components}
\end{equation}
All their fixed moments are bounded.  Moreover, $A_n$ is independent of
$(W,\widetilde\theta)$.

\begin{lemma}[Uniform expansion of the GCV score and its derivative on bounded intervals]
\label{lem:gcv-score-expansion}
For every fixed $L<\infty$ and finite $p$,
\begin{align}
 \sup_{0\leq\lambda\leq L}
 \left|
 \Phi_n(\lambda)-(a\lambda-\sigma^2b)
 -\frac{\lambda B_{1n}-bV_n-\sigma^2T_{1n}}{\sqrt n}
 \right|
 &=O_{L^p}(n^{-1}),
 \label{eq:gcv-score-expansion}\\
 \sup_{0\leq\lambda\leq L}
 \left|
 \Phi_n'(\lambda)-a-\frac{B_{1n}}{\sqrt n}
 \right|
 &=O_{L^p}(n^{-1}).
 \label{eq:gcv-score-derivative-expansion}
\end{align}
\end{lemma}

\begin{proof}
Let $R_{n,\lambda}=(S_n+\lambda Q/n)^{-1}$. The resolvent identity and
bounds on the inverse moments of $S_n$ give, uniformly on $[0,L]$,
\[
 R_{n,\lambda}
 =I-\frac{\mathcal H_n}{\sqrt n}+O_{L^p}(n^{-1}),\qquad
 \partial_\lambda R_{n,\lambda}
 =-\frac1nR_{n,\lambda}QR_{n,\lambda}.
\]
Because $\widetilde\theta=\theta+U_n/\sqrt n$, substitution into
\eqref{eq:gcv-reduction-terms} yields
\begin{equation}
 nB_n(\lambda)
 =a+\frac{B_{1n}}{\sqrt n}+O_{L^p}(n^{-1}),\qquad
 nt_n(\lambda)
 =b+\frac{T_{1n}}{\sqrt n}+O_{L^p}(n^{-1}),
 \label{eq:gcv-Bt-expansion}
\end{equation}
uniformly in $\lambda$.  Differentiating the resolvents, rather than an
unspecified remainder, also gives
\[
 B_n'=O_{L^p}(n^{-2}),\quad
 B_n''=O_{L^p}(n^{-3}),\quad
 t_n'=O_{L^p}(n^{-2}),\quad
 t_n''=O_{L^p}(n^{-3})
\]
uniformly on the same interval.  Finally,
\[
 A_n/n=\sigma^2+V_n/\sqrt n,\qquad
 D_n/n=1+O_{L^p}(n^{-1}).
\]
Substitution into \eqref{eq:gcv-score} proves
\eqref{eq:gcv-score-expansion}.  Differentiating
\eqref{eq:gcv-score} and using the displayed derivative bounds proves
\eqref{eq:gcv-score-derivative-expansion}.
\end{proof}

The limiting distribution describes the variability of the selected
penalty. To compute prediction risk, we also need its dependence on the
least squares error, since the same responses determine both.
Equation~\eqref{eq:gcv-score-coefficient-covariance} gives the mixed
moment that enters the risk expansion.

\begin{lemma}[Tuning fluctuation and joint limit]
\label{lem:gcv-tuning-fluctuation}
Define the finite-valued localized penalty
\[
 \bar\lambda_n
 :=\begin{cases}
 \widehat\lambda_n,&\text{on }\mathcal L_n,\\
 \lambda_\infty^\star,&\text{on }\mathcal L_n^c.
 \end{cases}
\]
For every fixed finite $p$,
\begin{equation}
 \sqrt n(\bar\lambda_n-\lambda_\infty^\star)
 =\Delta_n+O_{L^p}(n^{-1/2}).
 \label{eq:gcv-localized-root-expansion}
\end{equation}
Moreover, $\Delta_n\Rightarrow N(0,\tau^2)$, with $\tau^2$ given in
\eqref{eq:gcv-tuning-variance}, and
\begin{equation}
 \E\{\Delta_nU_n^\top Q\theta\}
 \to-\frac{2\lambda_\infty^\star\sigma^2c}{a}.
 \label{eq:gcv-score-coefficient-covariance}
\end{equation}
\end{lemma}

\begin{proof}
On $\mathcal L_n$, the localized penalty $\bar\lambda_n$ lies in
$[0,L]$ and satisfies $\Phi_n(\bar\lambda_n)=0$. Evaluating
\eqref{eq:gcv-score-expansion} at this root gives
$\bar\lambda_n-\lambda_\infty^\star=O_{L^p}(n^{-1/2})$, since the
limiting score has slope $a>0$ and the penalty equals
$\lambda_\infty^\star$ off $\mathcal L_n$. Substituting this bound
back into the first random term allows us to replace $\bar\lambda_n B_{1n}$
by $\lambda_\infty^\star B_{1n}$ there, giving the following expansion
on $\mathcal L_n$:
\[
 \sqrt n(\bar\lambda_n-\lambda_\infty^\star)
 =\frac{bV_n+\sigma^2T_{1n}-\lambda_\infty^\star B_{1n}}a
 +O_{L^p}(n^{-1/2}).
\]
The leading term is exactly $\Delta_n$ in
\eqref{eq:gcv-leading-fluctuation}.  On $\mathcal L_n^c$, the same
conclusion follows from Hölder's inequality, bounded moments of the
first-order statistics, and the probability bound of arbitrarily high polynomial order.

For the limit law, write
\[
 U_n
 =S_n^{-1}\frac1{\sqrt n}\sum_{i=1}^nz_i\varepsilon_i.
\]
The multivariate central limit theorem applied jointly to
\[
 \frac1{\sqrt n}\sum_{i=1}^n(z_iz_i^\top-I)
 \quad\text{and}\quad
 \frac1{\sqrt n}\sum_{i=1}^nz_i\varepsilon_i
\]
shows that $(\mathcal H_n,U_n)\Rightarrow(\mathcal H,U)$, where
\[
 \operatorname{Cov}(\mathcal H_{jk},\mathcal H_{\ell r})
 =\delta_{j\ell}\delta_{kr}+\delta_{jr}\delta_{k\ell},
 \qquad U\sim N(0,\sigma^2I_d),
\]
and $\mathcal H$ and $U$ are independent.  The residual statistic is
independent of $(W,\widetilde\theta)$, and
$A_n/\sigma^2\sim\chi^2_{n-d}$, so
$V_n\Rightarrow N(0,2\sigma^4)$ independently of both limits.

Let $v=Q\theta$.  The Gaussian covariance identities
\[
 \Var\{\tr(Q\mathcal H)\}=2\tr(Q^2),\qquad
 \Var(v^\top\mathcal Hv)=2a^2,\qquad
 \operatorname{Cov}\{v^\top\mathcal Hv,\tr(Q\mathcal H)\}=2c
\]
and $\Var(U^\top Q^2\theta)=\sigma^2\theta^\top Q^4\theta$
give \eqref{eq:gcv-tuning-variance}. Equivalently, its numerator is
\[
 2\sigma^4b^2
 +2\tr\{(\lambda_\infty^\star vv^\top-\sigma^2Q)^2\}
 +4(\lambda_\infty^\star)^2\sigma^2\theta^\top Q^4\theta,
\]
which is strictly positive because of the independent residual term.
Only the
$-2\lambda_\infty^\star U_n^\top Q^2\theta/a$ component of $\Delta_n$ correlates
with $U_n^\top Q\theta$: conditional centering eliminates the
Gram term, and independence eliminates the residual term. In fact,
$\E(U_nU_n^\top)=\sigma^2nI_d/(n-d-1)$ gives the exact identity
\[
 \E\{\Delta_nU_n^\top Q\theta\}
 =-\frac{2\lambda_\infty^\star\sigma^2c}{a}\frac{n}{n-d-1},
 \qquad n>d+1.
\]
Its limit proves \eqref{eq:gcv-score-coefficient-covariance} without
an additional interchange of weak convergence and expectation.
\end{proof}

\paragraph{Risk expansion.}

When the penalty depends on the responses, substituting it into the bias--variance formula for a fixed penalty and then averaging does not give the risk.
We instead expand the coefficient error jointly with the tuning
fluctuation. The bound on the exceptional event justifies this calculation
for the original unrestricted procedure.

\begin{proof}[Proof of Theorem~\ref{thm:gcv-tail}]
Lemma~\ref{lem:gcv-localization} proves
\eqref{eq:gcv-global-localization}.  Lemma
\ref{lem:gcv-tuning-fluctuation}, together with the negligible localization
exception, proves \eqref{eq:gcv-tuning-expansion}.

It remains to compute the risk.  Put $P=W^{-1}$ and
$e=\widetilde\theta-\theta$.  A second-order resolvent expansion gives,
uniformly for $0\leq\lambda\leq L$,
\begin{equation}
 \widehat\theta_\lambda-\theta
 =e-\lambda PQ\theta-\lambda PQe+\mathrm{Rem}_{n,\lambda},
 \qquad
 \sup_{\lambda\leq L}
 \norm{\mathrm{Rem}_{n,\lambda}}=O_{L^p}(n^{-2}).
 \label{eq:gcv-estimator-expansion}
\end{equation}
Lemma~\ref{lem:gcv-exception} permits replacement of
$\widehat\lambda_n$ by $\bar\lambda_n$.  Squaring
\eqref{eq:gcv-estimator-expansion} and applying Hölder's inequality to the
omitted cross-products yields
\begin{align}
 R_n^{\rm GCV}
 ={}&\E\norm{e}^2
 -2\E\{\bar\lambda_ne^\top PQ\theta\}
 -2\E\{\bar\lambda_ne^\top PQe\}
 \notag\\
 &+\E\{\bar\lambda_n^2\theta^\top QP^2Q\theta\}
 +o(n^{-2}).
 \label{eq:gcv-risk-decomposition}
\end{align}

The mean of $W^{-1}$ gives the OLS term exactly:
\begin{equation}
 \E\norm{e}^2
 =\frac{\sigma^2d}{n-d-1}
 =\frac{\sigma^2d}{n}
  +\frac{\sigma^2d(d+1)}{n^2}+O(n^{-3}).
 \label{eq:gcv-ols-term}
\end{equation}
If the penalty is fixed, the first cross term in
\eqref{eq:gcv-risk-decomposition} vanishes because the least squares error
is centered conditional on $W$. With GCV, the same responses determine
the penalty and the least squares error. Their dependence, quantified in
\eqref{eq:gcv-score-coefficient-covariance}, gives the positive
contribution in \eqref{eq:gcv-same-sample-term}. This is the only term
in which the fluctuation of the selected penalty affects risk at order
$n^{-2}$. Since
\[
 P=n^{-1}I+O_{L^p}(n^{-3/2}),\qquad
 e=U_n/\sqrt n,
\]
equations \eqref{eq:gcv-localized-root-expansion} and
\eqref{eq:gcv-score-coefficient-covariance} give
\begin{equation}
 -2\E\{\bar\lambda_ne^\top PQ\theta\}
 =\frac{4\lambda_\infty^\star\sigma^2c/a}{n^2}+o(n^{-2}).
 \label{eq:gcv-same-sample-term}
\end{equation}

The remaining two terms do not retain the $n^{-1/2}$ tuning fluctuation at
the $n^{-2}$ risk scale.  Conditional on $W$,
$e\sim N(0,\sigma^2P)$; hence
\begin{align}
 -2\E\{\bar\lambda_ne^\top PQe\}
 &=-\frac{2\lambda_\infty^\star\sigma^2b}{n^2}+o(n^{-2}),
 \label{eq:gcv-variance-reduction-term}\\
 \E\{\bar\lambda_n^2\theta^\top QP^2Q\theta\}
 &=\frac{(\lambda_\infty^\star)^2a}{n^2}+o(n^{-2}).
 \label{eq:gcv-bias-term}
\end{align}
For completeness, replacing $\bar\lambda_n$ by $\lambda_\infty^\star$ in these
two displays costs $O(n^{-5/2})$ by
\eqref{eq:gcv-localized-root-expansion}. Bounds on the inverse moments
of $W$ justify the expectation estimates uniformly.

Combining \eqref{eq:gcv-ols-term}--\eqref{eq:gcv-bias-term} and using
$\lambda_\infty^\star=\sigma^2b/a$ proves \eqref{eq:gcv-risk-expansion}.  Finally,
\[
 \frac1n-\frac1{n+1}=\frac1{n^2}+O(n^{-3}),\qquad
 \frac1{n^2}-\frac1{(n+1)^2}=O(n^{-3}),
\]
and, for a fixed model, the coefficient of $n^{-2}$ in
\eqref{eq:gcv-risk-expansion}, including the cost of GCV tuning, is the
same at both sample sizes. The explicit second-order term therefore
contributes $O(n^{-3})$ to the difference, while the difference of the
two remainders is $o(n^{-2})$. Thus the leading decrease in
\eqref{eq:gcv-adjacent-gap} comes from $\sigma^2d/n$ alone:
it is $\sigma^2d/n^2+o(n^{-2})$, which is positive for all sufficiently
large $n$.
\end{proof}

\paragraph{Check for an orthogonal design.}

We check the regularization term in \eqref{eq:gcv-isotropic-risk} by
fixing the Gram matrix at $W=nI_d$ and taking $Q=I_d$. Independence
of the OLS coefficient and residual gives
\[
 \widetilde\theta=\theta+\frac{\sigma}{\sqrt n}\xi,\qquad
 \xi\sim N(0,I_d),\qquad
 A_n/\sigma^2\sim\chi^2_{n-d}.
\]
Direct minimization of \eqref{eq:gcv-reduction} yields
\begin{equation}
 \widehat\lambda_n=
 \begin{cases}
 \displaystyle
 \frac{A_ndn}{n(n-d)\norm{\widetilde\theta}^2-A_nd},
 &n(n-d)\norm{\widetilde\theta}^2>A_nd,\\[1.2ex]
 \infty,&\text{otherwise}.
 \end{cases}
 \label{eq:gcv-orthogonal-optimizer}
\end{equation}
Expanding the corresponding shrinkage estimator gives
\[
 \E\norm{\widehat\theta_{\widehat\lambda_n}-\theta}^2
 =\frac{\sigma^2d}{n}
  +\frac{\sigma^4d(4-d)}{\norm{\theta}^2n^2}
  +o(n^{-2}),
\]
where $\sigma^2d/n$ is exactly the least squares risk. The displayed
second-order term therefore measures the net effect of regularization
relative to least squares. Its factor $d(4-d)=4d-d^2$ separates the
positive cost of GCV tuning from the reduction in risk under oracle
tuning. The calculation checks the regularization term in
\eqref{eq:gcv-isotropic-risk}, but not the additional term due to the
random Gram matrix.

For a direct check of this coefficient, put
$T=\norm{\widetilde\theta}^2$ and
$k_n=dA_n/\{n(n-d)\}$. The fitted estimator is
$(1-k_n/T)_+\widetilde\theta$, interpreted as zero when $T=0$.
Conditional Gaussian integration by parts gives the exact identity
\[
 \begin{aligned}
 \E\norm{\widehat\theta_{\widehat\lambda_n}-\theta}^2
 ={}&\frac{\sigma^2d}{n}
 +\E\!\biggl[
 \Bigl\{\frac{k_n^2}{T}
 -\frac{2\sigma^2(d-2)k_n}{nT}\Bigr\}
 \mathbf1_{\{T>k_n\}}\biggr]\\
 &+\E\!\biggl[
 \Bigl(T-\frac{2\sigma^2d}{n}\Bigr)
 \mathbf1_{\{T\leq k_n\}}\biggr].
 \end{aligned}
\]
The shrinkage correction is continuous and has bounded weak
derivatives across $T=k_n$, so this identity has no boundary term.
For fixed $\theta\neq0$, Gaussian and chi-squared concentration imply that
the contributions from $T<\norm\theta^2/4$ and from the case $T\leq k_n$,
where the fitted estimator is zero, are exponentially small.
We can therefore expand the reciprocal on $T\geq\norm\theta^2/4$, where
it is smooth. Using
$\E k_n=d\sigma^2/n$ and
$\E k_n^2=d^2\sigma^4/n^2+O(n^{-3})$
recovers the coefficient $\sigma^4d(4-d)/\norm\theta^2$.
The indicators must not simply be dropped globally:
$\E(T^{-1})=\infty$ in dimensions one and two, even though the
selected fit and the displayed risk identity are integrable.
\subsection{Oracle tuning with non-Gaussian covariates}
\label{app:non-gaussian}

We now return to oracle tuning and allow the covariates to be
non-Gaussian. The penalty matrix may be computed from the training
covariates, but its scalar multiplier is chosen to minimize risk after
averaging over training samples. At each fixed multiplier, the fit is
linear in the responses conditional on the design, so only the conditional
mean and covariance of the noise enter the risk.

\begin{assumption}[Model and moment conditions]
\label{ass:stable-penalty-regime}
In the linear model $y=X\beta+\varepsilon$, the dimension $d$, the
covariate distribution, the signal $\beta\neq0$, and the noise variance
$\sigma^2>0$ are fixed as $n$ varies. The covariates are independent
and identically distributed with
$\E x_i=0$ and $\E(x_ix_i^\top)=\Sigma\succ0$.  Conditional on the
design, the noise satisfies
\[
 \E(\varepsilon\mid X)=0,
 \qquad
 \E(\varepsilon\varepsilon^\top\mid X)=\sigma^2I_n.
\]
For the whitened covariate $z_i=\Sigma^{-1/2}x_i$, assume
$\E\norm{z_i}^{16}<\infty$ and, for some $C\geq1$ and
$\alpha\in(0,1]$,
\begin{equation}
 \sup_{\norm u=1}\Pr\{|u^\top z_i|\leq t\}
 \leq (Ct)^\alpha,
 \qquad t>0.
 \label{eq:small-ball}
\end{equation}
\end{assumption}

The sixteenth moment controls fluctuations of the sample covariance and its
diagonal. The small-ball condition bounds the probability that the sample
covariance has a very small eigenvalue, giving moment bounds for its inverse
for all sufficiently large $n$ \citep{mourtada2022exact}.
Lemma~\ref{lem:inverse-stability} records the bounds used in the proof.
Neither the exponent sixteen nor the polynomial form of \eqref{eq:small-ball}
is claimed to be necessary.

For a penalty matrix $G_n$, we use the risks
$R_n(\lambda;G_n)$ and $R_n^\star(G_n)$ from Section~\ref{sec:generalized-ridge}.
The quantity $\kappa_z=\E\norm{z_i}^4-d$ determines the second-order
term in the excess prediction risk of least squares.

\begin{theorem}[Eventual monotonicity under a stable penalty matrix]
\label{thm:stable-penalty}
Suppose Assumption~\ref{ass:stable-penalty-regime} holds. Let the penalty
matrix $G_n$ be a measurable function of the training covariates and
positive definite almost surely. Suppose its whitened form
$Q_n=\Sigma^{-1/2}G_n\Sigma^{-1/2}$ satisfies, for a fixed
deterministic matrix $Q\succ0$,
\begin{equation}
 \E\norm{Q_n-Q}_{\op}^8\to0.
 \label{eq:penalty-stability}
\end{equation}
Let $G=\Sigma^{1/2}Q\Sigma^{1/2}$ be the limiting penalty matrix in the
original coordinates, with $\lambda_\infty^\star(G)$ as in
\eqref{eq:fixed-matrix-penalty-limit}. For all sufficiently large $n$,
$R_n(\lambda;G_n)$ attains its minimum over $\lambda\in[0,\infty]$.
\begin{enumerate}
\renewcommand{\labelenumi}{(\roman{enumi})}
\item \emph{Oracle tuning.} For each such $n$, let $\lambda_n^\star$
be any minimizing penalty. Every such sequence satisfies
\begin{equation}
 \lambda_n^\star\to
 \lambda_\infty^\star(G)=
 \frac{\sigma^2\tr(Q)}{\norm{Q\theta}^2},
 \qquad \theta=\Sigma^{1/2}\beta.
 \label{eq:stable-penalty-limit}
\end{equation}
\item \emph{Optimized risk.} The expected oracle risk satisfies
\begin{equation}
 R_n^\star(G_n)
 =\frac{\sigma^2d}{n}
 +\frac{
 \sigma^2\kappa_z
 -\sigma^4\tr(Q)^2/\norm{Q\theta}^2}
 {n^2}
 +o(n^{-2}),
 \label{eq:stable-risk-expansion}
\end{equation}
\item \emph{Adjacent improvement.} The exact oracle risks satisfy
\begin{equation}
 R_n^\star(G_n)-R_{n+1}^\star(G_{n+1})
 =\frac{\sigma^2d}{n^2}+o(n^{-2})>0
 \label{eq:stable-adjacent-gap}
\end{equation}
for every sufficiently large $n$.
\end{enumerate}
\end{theorem}

For the same covariance, signal, noise variance, and limiting penalty
matrix $Q$, only the least squares term in \eqref{eq:stable-risk-expansion}
changes from the Gaussian case: $\kappa_z$ replaces $d(d+1)$. This
term does not depend on the scalar penalty, so it does not change the
limiting optimizer. Within each fixed model, the entire coefficient of
$n^{-2}$ is constant in $n$. Its contribution to the adjacent
difference is therefore $O(n^{-3})$, leaving the leading decrease
$\sigma^2d/n^2$ unchanged. For Gaussian covariates and constant $Q_n$,
the expansion recovers Theorem~\ref{thm:deterministic-tail}.

\paragraph{Proof idea.}
We condition on the design to average over the noise, then bound the
penalty matrix and the inverse sample covariance jointly. No independence
between them is required. The positive definite limit $Q$ penalizes every
nonzero signal direction. The $L^8$ convergence in
\eqref{eq:penalty-stability} suffices for the joint moment bounds; no rate
of convergence is required. On each bounded tuning interval, the part of
the second-order coefficient that depends on the multiplier is the same
quadratic as for the fixed matrix $Q$. A separate lower bound on the
bias confines all global optimizers to one such interval, where the
expansion holds uniformly. The complete
argument is in Appendix~\ref{app:stable-penalty}.

\begin{corollary}[Optimally tuned dropout with non-Gaussian covariates]
\label{cor:nongaussian-dropout}
Under Assumption~\ref{ass:stable-penalty-regime}, the tuning law and eventual
monotonicity in Corollary~\ref{cor:dropout} continue to hold. Its risk expansion
holds with $d(d+1)$ replaced by $\kappa_z=\E\norm{z_i}^4-d$.
\end{corollary}

\begin{proof}
Averaging the dropout loss over the masks gives generalized ridge with
$G_n=\operatorname{diag}(X^\top X/n)$. For $n\geq d$, varying the
retention probability traces the same path of fits as varying the scalar
ridge penalty (Section~\ref{subapp:dropout-representation}), so the two oracle
risks are equal. Lemma~\ref{lem:dropout-stability} gives $G_n\succ0$
almost surely and verifies \eqref{eq:penalty-stability} with whitened
limit $Q=\Sigma^{-1/2}\operatorname{diag}(\Sigma)\Sigma^{-1/2}\succ0$.
The eventual decrease in \eqref{eq:stable-adjacent-gap} therefore applies
to optimally tuned dropout.
\end{proof}
\subsubsection{Proof of Theorem~\ref*{thm:stable-penalty}}
\label{app:stable-penalty}
Lemmas~\ref{lem:inverse-stability}--\ref{lem:stable-expansion} give a
uniform risk expansion on each fixed bounded penalty interval.
Lemma~\ref{lem:stable-localization} shows that one such interval
contains every oracle penalty for all sufficiently large $n$.

Let
\[
 S_n=\frac1n\sum_{i=1}^n z_iz_i^\top,
 \qquad W=nS_n,
 \qquad P=W^{-1},
 \qquad \theta=\Sigma^{1/2}\beta.
\]
For brevity, write $R_n(\lambda)=R_n(\lambda;G_n)$ throughout this
proof. All statements about the inverse sample covariance concern
sufficiently large sample sizes.

\begin{lemma}[Moment bounds and convergence for the inverse sample covariance]
\label{lem:inverse-stability}
Suppose the covariates satisfy the design conditions of
Assumption~\ref{ass:stable-penalty-regime}. For $2\leq k\leq8$,
\[
 \E\norm{S_n-I}_{\op}^k=O(n^{-k/2}).
\]
For every fixed $0<p<8$,
\[
 S_n^{-1}\to I
\]
in $L^p$ with respect to the operator norm, and for some $n_0$,
\[
 \sup_{n\geq n_0}\E\norm{S_n^{-1}}_{\op}^8<\infty.
\]
Consequently, for every fixed $0<p\leq8$,
$\E\norm P_{\op}^p=O(n^{-p})$.
\end{lemma}

\begin{proof}
Put $Y_i=z_iz_i^\top-I$. The matrices $Y_i$ are independent, centered,
and have a finite eighth moment in operator norm. Since the dimension is
fixed, applying Rosenthal's inequality to their entries gives the first display.

Since $\E(z_iz_i^\top)=I$ and \eqref{eq:small-ball} holds,
Theorem~4 and Corollary~4 of \citet{mourtada2022exact} give a uniform
bound on the $L^q$ norm of
$\norm{S_n^{-1}}_{\op}=\lambda_{\min}(S_n)^{-1}$ for
$n>\max\{6d/\alpha,12/\alpha\}$ and $1\leq q\leq\alpha n/12$.
Taking $q=8$, we may therefore choose any
$n_0>\max\{6d/\alpha,96/\alpha\}$.
Since $S_n\to I$ in probability, continuity of inversion and uniform
integrability give $S_n^{-1}\to I$ in $L^p$ for $0<p<8$.
The assertion for $P=n^{-1}S_n^{-1}$ follows.
\end{proof}

The next lemma shows how the distribution of the covariates enters the
second-order expansion of the unregularized variance. Only the fourth moment
appears in the coefficient; higher moments control the remainder.

\begin{lemma}[Second-order OLS trace]
\label{lem:non-gaussian-ols}
Under the design conditions of Assumption~\ref{ass:stable-penalty-regime},
\[
 \E\tr P
 =\frac dn+\frac{\kappa_z}{n^2}+O(n^{-5/2}),
 \qquad
 \kappa_z=\E\norm{z_i}^4-d.
\]
\end{lemma}

\begin{proof}
Write $H_n=S_n-I$.  The exact identity
\[
 S_n^{-1}=I-H_n+H_n^2-H_n^3S_n^{-1}
\]
and $\E H_n=0$ give
\[
 \E\tr(S_n^{-1})
 =d+\E\tr(H_n^2)-\E\tr(H_n^3S_n^{-1}).
\]
Independence and centering give
\[
 \E\tr(H_n^2)
 =\frac1n\E\tr\{(z_iz_i^\top-I)^2\}
 =\frac{\E\norm{z_i}^4-d}{n}.
\]
By Cauchy--Schwarz and Lemma~\ref{lem:inverse-stability},
\[
 \bigl|\E\tr(H_n^3S_n^{-1})\bigr|
 \leq d\{\E\norm{H_n}_{\op}^6\}^{1/2}
          \{\E\norm{S_n^{-1}}_{\op}^2\}^{1/2}
 =O(n^{-3/2}).
\]
Multiplication by $n^{-1}$ proves the result.
\end{proof}

We next expand the bias and variance jointly with the random penalty.
The expectation limits require uniform integrability of products of
$Q_n$ and $S_n^{-1}$; convergence in probability alone would not
justify them under the present proof.

\begin{lemma}[Uniform risk expansion for stable penalty matrices]
\label{lem:stable-expansion}
Under the model and penalty assumptions of Theorem~\ref{thm:stable-penalty},
for every fixed $0\leq L<\infty$,
\[
 \sup_{0\leq\lambda\leq L}
 \left|
 R_n(\lambda)
 -\frac{\sigma^2d}{n}
 -\frac{
 \sigma^2\kappa_z-2\sigma^2b\lambda+a\lambda^2}
 {n^2}
 \right|
 =o(n^{-2}),
\]
where $a=\norm{Q\theta}^2$ and $b=\tr Q$.
\end{lemma}

\begin{proof}
Put
\[
 A_\lambda=(W+\lambda Q_n)^{-1},
 \qquad
 v_n=Q_n\theta.
\]
The resolvent identity gives
\[
 \norm{A_\lambda^2-P^2}_{\op}
 \leq2\lambda\norm{Q_n}_{\op}\norm P_{\op}^3.
\]
Uniformly for $0\leq\lambda\leq L$, the resulting bias error is bounded by
\[
 2L^3\norm\theta^2
 \E\{\norm{Q_n}_{\op}^3\norm P_{\op}^3\}
 =O(n^{-3})
\]
by Cauchy--Schwarz: the two factors require only the sixth moments of
$\norm{Q_n}_{\op}$ and $\norm P_{\op}$. These are controlled by
$L^8$ stability and Lemma~\ref{lem:inverse-stability}, respectively.
For the leading bias coefficient,
\[
 n^2\E(v_n^\top P^2v_n)
 =\E\{\theta^\top Q_n(nP)^2Q_n\theta\}
 \to\theta^\top Q^2\theta=a
\]
by convergence in probability and uniform integrability. Indeed, both
$Q_n$ and $nP=S_n^{-1}$ converge in probability to their deterministic
limits, and the integrand is uniformly bounded in $L^2$:
its squared magnitude is at most
$\norm\theta^4\norm{Q_n}_{\op}^4\norm{nP}_{\op}^4$, whose expectation
is uniformly bounded by Cauchy--Schwarz and the bounds on the eighth moments.
This proves uniform integrability and justifies the displayed limit.
Thus sixth moments suffice to control the cubic remainder, while eighth
moments ensure uniform integrability of the product in the leading bias term.
We do not assume that the factors are independent.

Put $T_n=P^{1/2}Q_nP^{1/2}$. Then
\[
 \tr(A_\lambda W A_\lambda)
 =\tr\{P(I+\lambda T_n)^{-2}\}.
\]
Functional calculus applied to
$0\leq(1+x)^{-2}-1+2x\leq3x^2$ gives
\[
 \tr(A_\lambda W A_\lambda)
 =\tr P-2\lambda\tr(PQ_nP)+\mathrm{Rem}_{n,\lambda},
\]
where
\[
 0\leq\mathrm{Rem}_{n,\lambda}
 \leq3\lambda^2\tr(PT_n^2)
 \leq3d\lambda^2\norm{Q_n}_{\op}^2\norm P_{\op}^3.
\]
Its expectation is $O(n^{-3})$, uniformly on $[0,L]$, by
Cauchy--Schwarz using the fourth moment of $\norm{Q_n}_{\op}$ and
the sixth moment of $\norm P_{\op}$. The leading variance coefficient
satisfies
\[
 n^2\E\tr(PQ_nP)
 =\E\tr\{(nP)Q_n(nP)\}\to\tr Q=b.
\]
As for the bias term, convergence in probability and uniform integrability
justify taking expectations. Finally, Lemma~\ref{lem:non-gaussian-ols} expands $\E\tr P$.
Combining these bounds proves the lemma.
\end{proof}

To use the expansion, we must find a fixed bounded interval that eventually
contains every oracle penalty. A lower bound on the bias rules out penalties
of order $n$ or larger. Comparing the bias with the possible reduction in
variance rules out penalties between a sufficiently large constant and $n$.

\begin{lemma}[Global optimizer localization]
\label{lem:stable-localization}
Under the model and penalty assumptions of Theorem~\ref{thm:stable-penalty},
there is a finite deterministic $M$ such that every global minimizer of
$R_n$ belongs to $[0,M]$ for all sufficiently large $n$.
\end{lemma}

\begin{proof}
Since $Q\succ0$ and $\theta\ne0$, we have $Q\theta\ne0$.
Convergence of $Q_n$ and $W/n$ therefore supplies constants $K,c_0>0$ such that
the event
\[
 \mathcal E_n=
 \{\norm W_{\op}\leq Kn,
   \norm{Q_n}_{\op}\leq K,
   \norm{Q_n\theta}\geq c_0\}
\]
has probability at least $1/2$ eventually. On this event,
\[
 \lambda^2\norm{(W+\lambda Q_n)^{-1}Q_n\theta}^2
 \geq\frac{c_0^2\lambda^2}{K^2(n+\lambda)^2}.
\]
Thus the expected bias is at least $c\lambda^2/(n+\lambda)^2$ for a
constant $c>0$.

Let $V_n(\lambda)$ be the variance contribution to $R_n(\lambda)$,
divided by $\sigma^2$. The scalar variance inequality gives
\[
 0\leq V_n(0)-V_n(\lambda)
 \leq2\lambda\E\tr(PQ_nP).
\]
Lemma~\ref{lem:inverse-stability} and H\"older's inequality imply
$\E\tr(PQ_nP)\leq Bn^{-2}$. Consequently,
\[
 R_n(\lambda)-R_n(0)
 \geq
 \frac{c\lambda^2}{(n+\lambda)^2}
 -\frac{2\sigma^2B\lambda}{n^2}.
\]
This is positive on $M\leq\lambda\leq n$ once
$M>8\sigma^2B/c$. For $\lambda\geq n$, the bias is at least $c/4$,
whereas Lemma~\ref{lem:non-gaussian-ols} gives $R_n(0)=O(n^{-1})\to0$.
At $\lambda=\infty$ the fit is zero, so its risk is $\norm\theta^2>0$.

On every fixed compact interval, the risk integrands are continuous in
$\lambda$ and dominated by integrable products of $\norm{Q_n}_{\op}$
and $\norm P_{\op}$. Hence $R_n$ is continuous there. Its infimum is
attained in $[0,M]$, and every global minimizer lies in that interval.
\end{proof}

\begin{proof}[Proof of Theorem~\ref{thm:stable-penalty}]
Lemma~\ref{lem:inverse-stability} controls the sample covariance and its
inverse, and Lemma~\ref{lem:non-gaussian-ols} gives the least squares risk
to second order. Using these bounds and the stability of $Q_n$,
Lemma~\ref{lem:stable-expansion} expands $R_n(\lambda)$ uniformly on
every fixed bounded interval. To apply the expansion at an oracle penalty,
we must first rule out larger penalties. Lemma~\ref{lem:stable-localization}
does so by comparison with $R_n(0)$: for $M\leq\lambda\leq n$, the
expected squared bias exceeds the possible reduction in variance, while
for $\lambda\geq n$, the expected squared bias is bounded away from
zero and $R_n(0)\to0$. Thus, for all sufficiently large $n$, the
minimum is attained on $[0,M]$, and every global minimizer lies there.

Enlarge $M$, if necessary, to include $\lambda_\infty^\star(G)$.
Subtracting $R_n(0)$ removes the terms common to all penalties,
including the contribution of the fourth moment. By Lemma~\ref{lem:stable-expansion},
$n^2\{R_n(\lambda)-R_n(0)\}$ therefore converges uniformly on $[0,M]$ to
\[
 a\lambda^2-2\sigma^2b\lambda.
\]
This quadratic has the unique minimizer
$\lambda_\infty^\star(G)=\sigma^2b/a$. Any minimizing penalty
$\lambda_n^\star$ has risk no greater than the risk at
$\lambda_\infty^\star(G)$. Since the same remainder bound applies at
both penalties, completing the square gives
\[
 a\{\lambda_n^\star-\lambda_\infty^\star(G)\}^2=o(1),
\]
uniformly over the choice of oracle penalty. This proves
\eqref{eq:stable-penalty-limit} without requiring the minimizer to be
unique at any finite sample size.

At its minimum, the quadratic equals $-\sigma^4b^2/a$. Restoring the
least squares risk from Lemma~\ref{lem:non-gaussian-ols} gives
\eqref{eq:stable-risk-expansion}. Although the oracle penalties at $n$
and $n+1$ may differ, the optimized expansion has the same second-order
coefficient at both sample sizes. Since
\[
 \frac1n-\frac1{n+1}=\frac1{n^2}+O(n^{-3}),
 \qquad
 \frac1{n^2}-\frac1{(n+1)^2}=O(n^{-3}),
\]
that second-order term contributes only $O(n^{-3})$ to the difference,
and the difference of the two remainders is $o(n^{-2})$. The leading
decrease is therefore $\sigma^2d/n^2$, proving
\eqref{eq:stable-adjacent-gap} and strict decrease for all sufficiently
large $n$.
\end{proof}
\subsection{Monotonicity at every sample size in scalar regression}
\label{app:scalar}

In one dimension, we return to a fixed penalty matrix. For a fixed nonzero
signal, the model and conditional noise assumptions of
Assumption~\ref{ass:regression-model} suffice for the oracle risk to
decrease strictly at every sample size. The same scalar penalty minimizes the conditional risk
for every realized design, so it also minimizes the risk averaged over
designs. We can therefore compare consecutive sample sizes at this common
penalty without an asymptotic expansion. Here
$\theta=\Sigma^{1/2}\beta$ and $z_i=\Sigma^{-1/2}x_i$ are scalar.

\begin{proposition}[Strict risk decrease at every sample size in one dimension]
\label{prop:exact-scalar}
Let $d=1$, $\theta\neq0$, and let the fixed penalty in whitened coordinates be $q=\Sigma^{-1}G>0$.  Under the model and conditional noise
assumptions of Assumption~\ref{ass:regression-model}, put
$W_n=\sum_{i=1}^n z_i^2$.  For every $n\geq1$, the raw penalty
\begin{equation}
 \lambda^\star=\frac{\sigma^2}{q\theta^2}
 \label{eq:scalar-optimal-penalty}
\end{equation}
is oracle optimal and the optimized risk is
\begin{equation}
 R_n^\star(q)=\sigma^2\E\Bigl(W_n+\frac{\sigma^2}{\theta^2}\Bigr)^{-1}.
 \label{eq:scalar-optimized-risk}
\end{equation}
If the two samples share their first $n$ observations,
\begin{equation}
 R_n^\star(q)-R_{n+1}^\star(q)
 =\sigma^2\E\left[
 \frac{z_{n+1}^2}
 {(W_n+\sigma^2/\theta^2)
  (W_{n+1}+\sigma^2/\theta^2)}
 \right]>0.
 \label{eq:scalar-exact-gap}
\end{equation}
Consequently, the oracle learning curve is strictly decreasing at every
sample size, without the higher-moment or small-ball conditions in
Assumption~\ref{ass:stable-penalty-regime}.
\end{proposition}

\begin{proof}
When $W_n>0$, the conditional excess risk at a finite penalty $\lambda$ is
\[
 \frac{\lambda^2q^2\theta^2+\sigma^2W_n}
      {(W_n+\lambda q)^2}.
\]
The derivative has the sign of $\lambda q\theta^2-\sigma^2$: the factor
$W_n$ is positive and does not affect the sign. Thus the risk decreases
up to $\lambda^\star=\sigma^2/(q\theta^2)$ and increases thereafter,
regardless of the value of $W_n>0$. If $W_n=0$, every fit is zero,
including the minimum-norm fit at $\lambda=0$, so every penalty has
conditional risk $\theta^2$. Hence $\lambda^\star$ minimizes
conditional risk in both cases. Averaging its conditional risk gives
\eqref{eq:scalar-optimized-risk}.

Adding one observation to the original sample gives $W_{n+1}=W_n+z_{n+1}^2$. Subtracting
the two conditional risks at $\lambda^\star$ gives the decrement in
\eqref{eq:scalar-exact-gap}. It lies between $0$ and $\theta^2$ and
is strictly positive exactly when $z_{n+1}\ne0$. Since
$\E z_{n+1}^2=1$, that event has positive probability. The expected
decrease is therefore finite and strictly positive for every $n\geq1$.
\end{proof}

The argument uses a fixed $q$. For feature dropout the penalty matrix
depends on the realized design, so \eqref{eq:scalar-optimal-penalty} does
not identify the optimal dropout rate. Proposition~\ref{prop:dropout-risk-moments}
instead determines when the conditional risk of dropout has finite first
and second moments.
\subsection{Signal averaging and the cost of a misspecified penalty matrix}
\label{sec:matching}

In Section~\ref{app:scalar}, we held the signal fixed and allowed the
optimal penalty to depend on it. We now ask how to choose a single penalty
strength at each sample size when the signal varies across a population.
For each fixed penalty matrix, we therefore average prediction risk over
signals at each penalty strength and then minimize. Reversing the order
would allow a different penalty for each signal.

We return to Gaussian covariates in fixed dimension. Write $C=\E(\beta\beta^\top)$ for the signal's second moment matrix; we do not assume that the signal is centered.
For a fixed penalty matrix $G\succ0$, let
\[
 \overline R_n(\lambda;G)=\E_\beta R_n(\lambda\mid\beta,G),
 \qquad
 \overline R_n^\star(G)=\inf_{\lambda\in[0,\infty]}\overline R_n(\lambda;G).
\]
At $\lambda=\infty$ the fit is zero, so
$\overline R_n(\infty;G)=\tr(\Sigma C)$.
The risk calculation uses only the second moment of the signal.

Of the two quantities in \eqref{eq:geometry-summaries}, only the signal
energy $A_G$ depends on $\beta$; the variance term still uses
$B_G=\tr(\Sigma^{-1}G)$. After averaging over signals, the second-order
reduction in risk depends on $G$ through $J(G)$, where
\[
 a_C(G)=\E_\beta A_G=\tr(G\Sigma^{-1}GC),
 \qquad
 J(G)=\frac{B_G^2}{a_C(G)}.
\]

\begin{proposition}[Second-order misspecification efficiency]
\label{prop:matching}
Suppose $y=X\beta+\varepsilon$, the covariates are independent
$N(0,\Sigma)$ vectors with $\Sigma\succ0$, and the noise has the
conditional moments specified in Assumption~\ref{ass:regression-model}.
Let the signal $\beta$ be independent of $(X,\varepsilon)$, with finite second moment matrix $C=\E(\beta\beta^\top)\succ0$.
Hold $d,\Sigma,C,\sigma^2$ fixed as $n$ varies. For each fixed
penalty matrix $G\succ0$, average the risk over $\beta$ before taking
the infimum over $\lambda\in[0,\infty]$. Then
\[
 \overline R_n^\star(G)
 =\frac{\sigma^2d}{n}
 +\frac{\sigma^2d(d+1)-\sigma^4J(G)}{n^2}
 +o(n^{-2}),
\]
and
\[
 J(G)\leq\tr(\Sigma^{-1}C^{-1}),
\]
with equality if and only if $G=tC^{-1}$ for some $t>0$.
\end{proposition}

\begin{proof}
The whitened signal satisfies $\E_\beta(\theta\theta^\top)=\Sigma^{1/2}C\Sigma^{1/2}$.
Its mean energy in the bias is therefore
\[
 \E_\beta\norm{Q\theta}^2
 =\tr(Q\Sigma^{1/2}C\Sigma^{1/2}Q)=a_C(G)>0.
\]
At each fixed finite $\lambda$, both bounds in Proposition~\ref{prop:risk-sandwich} are affine in $A_G=\norm{Q\theta}^2$: the bias terms are proportional to $A_G$, and the variance terms do not depend on the signal. Averaging the bounds therefore replaces $A_G$ by $a_C(G)$, including in the remainder bounds, before any minimization over $\lambda$. On every fixed compact
penalty interval it gives
\begin{equation}
 \overline R_n(\lambda;G)
 =\frac{\sigma^2d}{n}
 +\frac{\sigma^2d(d+1)-2\sigma^2B_G\lambda
                         +a_C(G)\lambda^2}{n^2}
 +O(n^{-3}),
 \label{eq:averaged-compact-risk}
\end{equation}
uniformly in $\lambda$.

We must bound every minimizer of the averaged risk rather than average
the bounds obtained for individual signals. The endpoint
domination used for \eqref{eq:whitened-risk} still applies after averaging:
the squared bias is bounded by a constant times $\norm\theta^2$,
which is integrable, and the variance by the integrable OLS variance.
Thus for $n>d+5$ the averaged risk is continuous on the compactified
path and attains its minimum.

For the localization, put $K=2d$. Since $\E\tr W=nd$, Markov's
inequality gives $\Pr(\norm W_{\op}\leq Kn)\geq1/2$.
The smallest singular value of $(W+\lambda Q)^{-1}$ is at least
$(\norm W_{\op}+\lambda q_G)^{-1}$. Independence of the signal and
design therefore bounds the averaged squared bias below by
$a_C(G)\lambda^2/\{2(Kn+\lambda q_G)^2\}$.
The scalar variance inequality \eqref{eq:scalar-variance-enclosure}
bounds the variance reduction from OLS above by
$2\sigma^2B_G c_n\lambda$. For all sufficiently large $n$,
$c_n\leq2/n^2$, so, whenever $0\leq\lambda\leq n$,
\[
 \overline R_n(\lambda;G)-\overline R_n(0;G)
 \geq\frac1{n^2}\left\{
 \frac{a_C(G)\lambda^2}{2(K+q_G)^2}
 -4\sigma^2B_G\lambda\right\}.
\]
Choose a fixed $M>8\sigma^2B_G(K+q_G)^2/a_C(G)$. The last bound
excludes $M\leq\lambda\leq n$ from the oracle set. For
$\lambda\geq n$, the bias alone is at least
$a_C(G)/\{2(K+q_G)^2\}>0$, whereas the OLS risk tends to zero;
the same exclusion holds at infinity by continuity. Thus every global
optimizer is in $[0,M]$ eventually. Minimizing
\eqref{eq:averaged-compact-risk}, whose
quadratic is minimized at $\sigma^2B_G/a_C(G)$, proves the risk
expansion.

For the inequality, set
\[
 A=C^{1/2}G\Sigma^{-1/2},
 \qquad
 B=C^{-1/2}\Sigma^{-1/2}.
\]
Then
\[
 \ip AB_F=\tr(\Sigma^{-1}G),
 \quad
 \norm A_F^2=\tr(G\Sigma^{-1}GC),
 \quad
 \norm B_F^2=\tr(\Sigma^{-1}C^{-1}).
\]
Frobenius Cauchy--Schwarz proves the bound. Equality holds precisely when
$A=tB$, equivalently $G=tC^{-1}$; the scalar $t$ must be
positive because $B_G>0$.
\end{proof}

Proposition~\ref{prop:matching} shows that $\sigma^4J(G)$ is the
coefficient of the reduction in risk relative to least squares at order
$n^{-2}$, after tuning the multiplier of $G$. Since the matched
matrix gives $J(C^{-1})=\tr(\Sigma^{-1}C^{-1})$, the fraction of
its reduction achieved by $G$ is
\[
 \operatorname{Eff}(G;C,\Sigma)=\frac{J(G)}{J(C^{-1})}\in(0,1].
\]
The leading cost of misspecification is therefore
\[
 \overline R_n^\star(G)-\overline R_n^\star(C^{-1})
 =
 \frac{
 \sigma^4 J(C^{-1})
 \{1-\operatorname{Eff}(G;C,\Sigma)\}}
 {n^2}
 +o(n^{-2}).
\]

\begin{remark}[Classical Bayes benchmark]
The choice $G\propto C^{-1}$ also follows from a classical argument. Conditional on $X$, the estimator with minimum mean squared error among estimators of the form $L(X)y$ is
\[
 CX^\top(XCX^\top+\sigma^2I)^{-1}y
 =(X^\top X+\sigma^2C^{-1})^{-1}X^\top y.
\]
This optimality holds at every sample size under the stated second moment assumptions. For a centered Gaussian signal and independent Gaussian noise, the displayed estimator is also the posterior mean. For a noncentered Gaussian signal the posterior mean is generally affine in $y$, rather than linear. Thus the
benchmark already identifies $C^{-1}$ up to a positive scalar:
rescaling the matrix can be undone by rescaling its multiplier.
Proposition~\ref{prop:matching} gives the comparison when rescaling is
not enough. For each fixed $G$ not proportional to $C^{-1}$, it gives
the positive coefficient of $n^{-2}$ in the excess risk relative to the
matched matrix, with each multiplier tuned separately.
\end{remark}

\end{document}